\documentclass[11pt]{amsart} 
\usepackage[english]{babel}
\usepackage[T1]{fontenc}

\usepackage{amsmath, amssymb, latexsym, amsfonts, amscd, amsthm, extarrows, mathtools, enumerate, lmodern, graphicx, tikz-cd, fancyhdr, stackengine, upgreek, enumitem, mathrsfs}

\usepackage{hyperref}
\hypersetup{
    pdftoolbar = true, 
    pdftitle={Eisenstein measure for $P$-ordinary representations on unitary groups}, 
    pdffitwindow=true, 
    colorlinks=true, 
    citecolor=blue, 
    filecolor=black, 
    linkcolor=red, 
    urlcolor=red, 
    hypertexnames=false
}

\newtheoremstyle{thmlike}
{8pt}
{3pt}
{\slshape}
{}
{\bfseries}
{.}
{1em}
{}

\newtheoremstyle{deflike}
{8pt}
{3pt}
{}
{}
{\bfseries}
{.}
{1em}
{}

\theoremstyle{thmlike}
\newtheorem{theorem}{Theorem}[section]
\newtheorem{proposition}[theorem]{Proposition}
\newtheorem{lemma}[theorem]{Lemma}
\newtheorem{corollary}[theorem]{Corollary}
\newtheorem{conjecture}[theorem]{Conjecture}

\theoremstyle{deflike}
\newtheorem{definition}[theorem]{Definition}
\newtheorem{remark}[theorem]{Remark}

\newtheorem{hypothesis}[theorem]{HYPOTHESIS}

\newtheorem{manualtheoreminner}{Theorem}
\newenvironment{manualtheorem}[1]{%
  \renewcommand\themanualtheoreminner{#1}%
  \manualtheoreminner
}{\endmanualtheoreminner}

\newcommand{\can}{\mathrm{can}}
\newcommand{\Hodge}{\mathrm{Hodge}}
\newcommand{\inv}{\mathrm{inv}}
\newcommand{\nil}{\mathrm{nil}}
\newcommand{\norm}{\mathrm{norm}}
\newcommand{\opp}{\mathrm{op}}
\newcommand{\ord}{\mathrm{ord}}
\newcommand{\Pord}{\text{$P$-ord}}
\newcommand{\Pword}{\text{$P_w$-ord}}
\newcommand{\sgl}{\mathrm{Sgl}}
\newcommand{\tor}{\mathrm{tor}}
\newcommand{\tp}[1]{\prescript{t}{}{#1}} 

\newcommand{\diag}{\operatorname{diag}}
\newcommand{\ehom}{\operatorname{End}}

\renewcommand{\ker}{\operatorname{ker}}
\renewcommand{\hom}{\operatorname{Hom}}
\newcommand{\isom}{\operatorname{Isom}}
\newcommand{\incl}{\operatorname{incl}}

\newcommand{\Ig}{\operatorname{Ig}}
\newcommand{\Sh}{\operatorname{Sh}}
\newcommand{\Sord}{\mathscr{S}}
\newcommand{\supp}{\operatorname{supp}}

\newcommand{\Gm}{\operatorname{\mathbb{G}_{m}}}
\newcommand{\Gal}{\operatorname{Gal}}
\newcommand{\GL}{\operatorname{GL}}
\newcommand{\Her}{\operatorname{Her}}
\newcommand{\Lie}{\operatorname{Lie}}
\newcommand{\U}{\operatorname{U}} 
\newcommand{\GU}{\operatorname{GU}}

\newcommand{\Char}{\operatorname{char}}
\newcommand{\cond}{\operatorname{cond}}
\renewcommand{\det}{\operatorname{det}}
\newcommand{\nm}{\operatorname{Nm}}
\newcommand{\rk}{\operatorname{rank}}
\newcommand{\tr}{\operatorname{tr}}
\renewcommand{\v}{\operatorname{\nu}} 
\newcommand{\vol}{\operatorname{Vol}}

\newcommand{\ad}{\operatorname{ad}}
\newcommand{\ind}[2]{\operatorname{\iota}_{#1}^{#2}}
\newcommand{\Ind}{\operatorname{Ind}}
\newcommand{\Rep}{\operatorname{Rep}}
\renewcommand{\r}[2]{\operatorname{r}_{#1}^{#2}}
\newcommand{\pr}{\operatorname{pr}} 

\renewcommand{\AA}{\mathbb{A}}
\newcommand{\CC}{\mathbb{C}}
\newcommand{\DD}{\mathbb{D}}
\newcommand{\GGcal}{\mathcal{G}}
\newcommand{\KK}{\mathcal{K}}
\newcommand{\HH}{\mathbb{H}}
\newcommand{\LL}{\mathcal{L}}
\newcommand{\OO}{\mathcal{O}}
\newcommand{\PP}{\mathcal{P}}
\newcommand{\QQ}{\mathbb{Q}}
\newcommand{\bQQ}{\overline{\QQ}}
\newcommand{\RR}{\mathbb{R}}
\newcommand{\RRcal}{\mathcal{R}}

\newcommand{\VV}{\mathbb{V}}
\newcommand{\WWcal}{\mathcal{W}}
\newcommand{\ZZ}{\mathbb{Z}}
\newcommand{\bZZ}{\overline{\ZZ}}

\newcommand{\bb}{\mathfrak{b}} 
\newcommand{\g}{\mathfrak{g}}
\newcommand{\p}{\mathfrak{p}} 
\newcommand{\X}{\mathfrak{X}}
\renewcommand{\k}{\mathfrak{k}}
\newcommand{\GG}{\mathfrak{G}}

\renewcommand{\i}{\iota}

\renewcommand{\d}{\operatorname{\mathbf{d}}} 
\newcommand{\dEis}{d\mathrm{Eis}}

\newcommand{\la}{\langle} 
\newcommand{\ra}{\rangle}
\newcommand{\brkt}[2]{\la #1, #2 \ra}
\newcommand{\brktdotdot}{\brkt{\cdot}{\cdot}}
\newcommand{\absv}[1]{\left|#1\right|}

\newcommand {\ol}[1] {\overline{#1}}
\newcommand {\ul}[1] {\underline{#1}}
\newcommand {\wt}[1] {\widetilde{#1}}
\newcommand {\wh}[1] {\widehat{#1}}

\newcommand{\at}{\makeatletter @\makeatother}

\title{Eisenstein measure for $P$-ordinary representations on unitary groups}

\author[D. Marcil]{David Marcil}
\address{David Marcil, Department of Mathematics, University of Oregon, Fenton Hall, Eugene, OR 97403, USA}
\email{dmarcil\at uoregon.edu}

\date{\today}
\subjclass[2010]{Primary: 11F33, 11F70, 11R23. Secondary: 11F11, 11F30, 11F55}
\keywords{Types, $P$-ordinary representations, Eisenstein series, $p$-adic measures.}

\usepackage{comment}

\begin{document}

\begin{abstract}
    This paper's goal is twofold. Firstly, we use the theory of Schneider--Zink types to analyze the structure of cuspidal $P$-ordinary automorphic representations on an arbitrary unitary group. Secondly, we construct a family of Eisenstein series on a quasi-split unitary group that can be $p$-adically interpolated into an Eisenstein measure. The datum required to construct such Eisenstein series comes from the structure of $P$-ordinary representations.
\end{abstract}

\maketitle

\setcounter{tocdepth}{2}
\tableofcontents

\section{Introduction}
In this paper, we first aim to study the structure of a cuspidal automorphic representation $\pi$ on an arbitrary similitude unitary group $G$ that is $P$-ordinary at some prime $p$. Here, $G$ is associated to an $n$-dimensional Hermitian vector space over a CM field $\KK$, and $P$ is some parabolic subgroup of $G(\QQ_p)$ satisfying a natural Hodge condition related to the signature of $G$. Furthermore, the fact that $\pi$ is $P$-ordinary signifies that $\pi$ contains a simultaneous eigenvector for certain (normalized) $U_p$ Hecke operators (associated to $P$) whose eigenvalues are all $p$-adic units. For non-experts, this generalizes the notion that a normalized Hecke eigenform $f$ on the complex upper-half plan is ordinary (at $p$) if the $p$-th coefficient of its $q$-expansion is a $p$-adic unit. Furthermore, when $P$ is minimal (namely, $P$ corresponds to the Borel subgroup $B$ of $G(\QQ_p)$), it follows from the work of Hida that the space of such simultaneous eigenvectors (namely, \emph{$B$-ordinary vectors}) is 1-dimensional and uniquely determined by a certain \emph{$B$-ordinary} character $\psi$ of the maximal torus of $G(\QQ_p)$.

Our first main result generalizes this assertion. In the process, it replaces $\psi$ by representations of the Levi $L_P$ of $P$. More precisely, we describe the space of such simultaneous eigenvectors with respect to $P$ (namely, \emph{$P$-ordinary vectors}) in $\pi$ in terms of irreducible representations of $L_P(\ZZ_p)$. In fact, if $\tau$ is such a representation, we construct an embedding, over $L_P(\ZZ_p)$, of $\tau$ into the space $\pi^{\Pord}$ of $P$-ordinary vector. Furthermore, the $U_p$-eigenvalues uniquely determine the action of the center $Z(L_P)$ of $L(\QQ_p)$ on $\pi^{\Pord}$. Together, those two facts do not determine the full action of $L(\QQ_p)$ on the image of this embedding but for certain applications, the action of $Z(L_P)L(\ZZ_p)$ on this image suffices. 

Then, our second objective is to construct Eisenstein series from the automorphic datum of such $P$-ordinary cuspidal automorphic representations. In other words, the novelty in the current paper is the construction of Siegel Eisenstein series $E_{\tau}$ associated to an irreducible representation $\tau$ of $L(\ZZ_p)$ as above. These Eisenstein series $E_{\tau} = E_{\chi, \tau}$ technically also depend on a Hecke character $\chi$ of $\KK$ but we briefly omit these details as such parameters are already well-understood in the literature, see \cite{Kat78, Eis15}.

Our key result about the present Eisenstein series $E_\tau$ is the calculation of its Fourier coefficient in terms of (matrix coefficients of) $\tau$. This allows us to $p$-adically interpolate the family of such Eisenstein series, as the automorphic parameters vary, using Katz's generalized Kummer congruences (\cite[Section 4.0]{Kat78}, \cite[Lemma 5.1.2]{EHLS}). Lastly, using $p$-adic differential operators from \cite{EFMV18}, we can enlarge this family into a $p$-adic measure $\dEis$ over a weight space $\WWcal$ associated to $Z(L_P)$. 

For the author, an important application for $\dEis$ is to show, in \cite{Mar26b}, that this $p$-adic Eisenstein measure is dual to a $P$-ordinary Hida family (constructed in \cite{Mar26a}) of cuspidal automorphic representations on $G$. Both of these objects live over $\WWcal$ and \cite{Mar26b} shows that their pairing $p$-adically interpolates special values of $L$-functions for Hida families of $P$-ordinary automorphic representations on unitary groups. In other words, $\dEis$ and its pairing with $P$-ordinary automorphic representations corresponds to the construction of a $p$-adic $L$-function for $P$-ordinary Hida families on $G$.

\subsubsection*{First objective -- Structure of $P$-ordinary representations}

Automorphic representations that are $P$-ordinary (at some prime $p$) have been extensively studied in the literature \cite{Hid98, Hid02, EHLS, Pil12, LiuRos20}, particularly when $P = B$ is the upper triangular Borel of $G(\QQ_p)$ or when $G$ is a symplectic group instead of a unitary group.

When $P = B$, one of the main results about the structure of a $B$-ordinary automorphic representation $\pi$ is that its $p$-component $\pi_p$ must lie in a principal series $\Ind_{B(\QQ_p)}^{G(\QQ_p)} \psi$. We say that $\psi$ is the \emph{$B$-ordinary character} of $\pi$ and it holds much of the relevant information about $\pi_p$. In particular, $\pi_p$ contains a unique (up to scaling) $B$-ordinary vector and the maximal torus $T(\QQ_p)$ of $G(\QQ_p)$ acts on this vector via $\psi$, see \cite[Lemma 8.3.2]{EHLS}. A similar result holds for a general parabolic $P$ when $G$ is a symplectic group, see \cite[Proposition 3.3.2]{LiuRos20}. This plays a key role in the construction of a $p$-adic $L$-function for $B$-ordinary representations on a unitary group in \cite{EHLS}, and a $p$-adic $L$-function for $P$-ordinary representations on a symplectic group in \cite{LiuRos20}.

However, this is no longer true for a $P$-ordinary representations on a unitary group $G$. More precisely, let $P^u$ denote the unipotent radical of $P$ and $L_P = P/P^u$ denote its Levi factor. The first main theorem of this paper is the following.

\begin{manualtheorem}{A}[Summary of Theorem \ref{thm:Pord type tau structure thm}]
    	Let $\pi$ denote a cuspidal $P$-ordinary automorphic representation of $G$ whose weight $\kappa$ is sufficiently large, see Inequality \eqref{eq:ineq kappa sigma}. Then, the following holds:
	\begin{enumerate}
		\item There exists an admissible irreducible representation $\sigma$ of $L_P(\QQ_p)$ such that 
    	\[
        		\pi_p \hookrightarrow \ind{P(\QQ_p)}{G(\QQ_p)} \sigma,
    	\]
    	where $\ind{}{}$ stands for normalized parabolic induction. The central character of $\sigma$ is uniquely determined by $\pi_p$.
		\item Let $X$ denote the vector space associated to $\sigma$ and view elements of $\ind{P(\QQ_p)}{G(\QQ_p)} \sigma$ as functions $G(\QQ_p) \to X$. Then, the natural map $ \ind{P(\QQ_p)}{G(\QQ_p)} \sigma \to X$ via $F \mapsto F(1)$ induces an isomorphism
	\[
		\pi_p^{\Pord} \xrightarrow{\sim} \sigma
	\]
	as representations of $L_P(\ZZ_p)$. 
	\end{enumerate}
\end{manualtheorem}

In other words, the space of $P$-ordinary vectors is infinite dimensional when $P$ is strictly larger than $B$. To obtain finite-dimensional pieces, we consider irreducible subrepresentations of $\sigma|_{L_P(\ZZ_p)}$. Since $\sigma$ is admissible, we know each such subrepresentation has finite multiplicity in $\sigma$. In fact, the theory of Schneider--Zink types implies that there exists at least one smooth irreducible (finite-dimensional) representation $\tau$ of $L_P(\ZZ_p)$ with multiplicity 1 in $\sigma$. The theorem above implies that the $\tau$-isotypic component $(\pi_p^\Pord)[\tau]$ of $\pi_p^{\Pord}$ is isomorphic to $\tau$.

The proof of Theorem \ref{thm:Pord type tau structure thm} relies on a comparison between $\pi_p^{\Pord}$ and the $P$-Jacquet module of $\pi_p$, as well as explicit computations of the action of certain Hecke operators at $p$ on each $L_P(\QQ_p)$-constituents of this $P$-Jacquet module. We understand these $L_P(\QQ_p)$-constituent using the Bernstein--Zelevinsky geometric lemma.

In upcoming work of the author on $p$-adic $L$-functions \cite{Mar26b}, the uniqueness of the embedding $\tau \hookrightarrow \pi_p^{\Pord}$ is exactly what is needed to overcome the fact that the space of $P$-ordinary vectors is no longer 1-dimensional.

In fact, this $p$-adic $L$-function is essentially equivalent to an Eisenstein measure whose pairing with a fixed Hida family of $P$-ordinary automorphic representations interpolates special values of $L$-functions. We study this pairing and prove the existence of this $p$-adic $L$-function in \cite{Mar26b} while the construction of this Eisenstein measure is exactly the second goal of this current paper. 

\subsubsection*{Second objective --- Eisenstein measure for $P$-ordinary representations}
An Eisenstein measure is a measure, over some weight space, valued in a space of ($p$-adic) Eisenstein series (i.e. a linear map from the space of continuous functions on a profinite abelian group to $p$-adic modular forms). We obtain such an Eisenstein measure by $p$-adically interpolating the $q$-expansion coefficients of Siegel Eisenstein series on a quasi-split unitary group $H$ related to $G$ (in some sence, $H$ is the ``doubling group'' of $G$). 

Such a Siegel Eisenstein series is constructed from a Siegel-Weil section $f$ which lies in a degenerate principal series $\Ind_{Q(\AA)}^{H(\AA)} \chi$ and factors as $f = \otimes_{l} f_l$, where the tensor product is over all places $l$ of $\QQ$. Here, $\AA$ is the ring of adeles of $\QQ$ and $Q$ is the Siegel parabolic subgroup of $H$.

Much of this paper is concerned with the construction of each local section $f_l$. The choice of the archimedean factor $f_\infty$ at $l = \infty$ is standard in the literature and relies on the explicit construction of canonical automorphy factors, as in \cite[Section 4.4]{EHLS}. Similarly, the factors $f_l$ for finite places $l \neq p$ rely on work of \cite{Li92}. 

However, the novelty and core of this paper is the construction of a local Siegel-Weil section $f_p$ at $p$ associated to a type $\tau$ as above. The idea is to construct a Schwartz function from locally constant functions extending matrix coefficients of $\tau$ and obtain $f_p$ from partial integrals of this Schwartz function. The underlying strategy is related to the Siegel-Weil formula to obtain an Eisenstein series from a Schwartz function, although we do not emphasize this point of view. Ultimately, we obtain a method to associate an Eisenstein series to datum coming from a $P$-ordinary cuspidal automorphic representation $\pi$. 

The motivation for those choices is that those local factors satisfy two key properties : their contribution to certain local zeta integrals yields local Euler factors of $L$-functions, and their contribution to local Fourier coefficients of Eisenstein series can be $p$-adically interpolated. As mentioned above, this paper focuses on the second property.

More precisely, we obtain our Eisenstein measure by adapting the approach of \cite{Eis15} to the current $P$-ordinary setting. Considering the dependence of these choices on $\chi$ and $\tau$, let us denote the global Siegel-Weil section resulting from our choices above by $f_{\chi, \tau}$. We first compute the local Fourier coefficient of the Eisenstein series $E_{\chi, \tau}$ associated to $f_{\chi, \tau}$ at places away from $p$ using results of \cite{Eis15, Shi97}. However, as one might expect, most of the computations in this paper deal with the local $p$-adic Fourier coefficient $E_{\chi, \tau}$. Our results generalize the work of \cite[Section 2.2.8]{Eis15}, and our main obstacle is to replace the role of the $B$-ordinary character by (matrix coefficients of) $\tau$. Although this idea is straightforward, the construction requires many adjustments.

Our calculation yields the following conclusion about the global Fourier coefficients of the Eisenstein series $E_{\chi, \tau}$.

\begin{manualtheorem}{B}[Summary of Proposition \ref{prop:global Fourier coeff formula}]
    Assume $k > n$. For $\beta \in \Her_n(\KK)$, the Fourier coefficient $c(\beta, 1; f_{\chi,\tau})$ of the Eisenstein series associated to $f_{\chi, \tau}$ is given by
    \begin{equation} \label{eq:intro fourier coeff formula}
        D(n, \KK, \bb, p, k)
        \alpha(\beta, \chi)
        \nu_p(-\beta_p; \tau)
        \prod_{\sigma \in \Sigma}
            (\det \beta_\sigma)^{k-n}
        e^{i \tr^{\KK^+}_{\QQ}(\beta)},
    \end{equation}
    where 
    \[
        \nu_p(-\beta_p; \tau)
            :=
        \prod_{w \in \Sigma_p}
            \nu_w(-\beta_w; \tau_w).
    \]

    Here
    \[
        \nu_w(\bullet; \tau_w) 
            =
        \chi_{w,1}^{-1}\chi_{w,2}\mu_w(\bullet; \tau_w),
    \]
    where $\mu_w(\bullet; \tau_w)$ is the product of matrix coefficients constructed in \eqref{eq:def ext mu w} with respect to $\tau_w$.
\end{manualtheorem}

Most of the constants appearing above are defined precisely in Section \ref{sec:Pord Eisenstein measure}. Note that Proposition \ref{prop:global Fourier coeff formula} is actually stated with respect to $\tau \otimes \psi$, where $\psi$ is a finite-order character of the Levi $L_P(\ZZ_p)$ of $P(\ZZ_p)$, hence some of the notation differs from the above statement. Most importantly, the factor $\nu_p$ is linear with respect to $\tau$, hence the twist by $\psi$ factors out of \eqref{eq:intro fourier coeff formula} as a scalar multiple. 

In other words, the (Fourier coefficients of the) Eisenstein series $E_{\chi, \tau}$ are well-behaved under variation by finite-order characters of $L_P(\ZZ_p)$. As such characters factor through the ``block-by-block'' determinant map of $L_P(\ZZ_p)$, we identify them with characters of the center $Z(L_P)$ (or equivalently, cocenter) of $L_P(\ZZ_p)$.

Lastly, we enlarge our family of Eisenstein series by using certain differential operators associated to the weight $\kappa$ of the archimedean factor $\pi_\infty$ of $\pi$. To do so, first note that by construction, the Eisenstein series $E_{\chi, \tau}$ above is a classical holomorphic Eisenstein series of scalar weight over the Shimura variety associated to $H$. Up to a standard normalization, it can be viewed as a $p$-adic modular form $G_{\chi, \tau}$ over the Igusa variety associated to $H$.

Given an algebraic weight $\kappa$, the work of \cite{Eis12, EFMV18} yields a $p$-adic differential operator $\Theta(\kappa)$ that acts on $q$-expansions via multiplication by a polynomial. In other words, there exists a polynomial $\phi_{\kappa}$ such that the $\beta$-th coefficient is multiplied by $\phi_{\kappa}(\beta)$. 

In this paper, we often replace $\kappa$ by its $p$-adic analogue, some algebraic character $\kappa_p$ of the maximal torus $T(\ZZ_p)$, and allow variation in the ``$P$-parallel'' direction. In other words, we translate $\kappa_p$ to $\kappa_p + \theta_p$, for some algebraic character $\theta_p$ of $Z(L_P)$. For this to make sense, we implicitly identify $\theta_p$ with a character of $L_P(\ZZ_p)$ that factors through the ``block-by-block'' determinant map, as above.

It follows from the definition of the polynomials $\phi_{\bullet}$ above that given two weights $\theta$ and $\theta'$ of $Z(L_P)$ that are congruent modulo $p^{r-1}(p-1)$, then $\phi_{\kappa + \theta}$ and $\phi_{\kappa + \theta'}$ are congruent modulo $p^r$.

Using all of the above and the explicit formula in Proposition \ref{prop:global Fourier coeff formula}, we conclude that the Fourier coefficients of $G^{\tau, \kappa}_{\chi, \psi, \theta} = \Theta(\kappa + \theta)G_{\chi, \tau \otimes \psi}$ satisfy the usual ``Kummer congruences'' as $(\chi, \psi, \theta)$ vary (thinking of $\tau$ and $\kappa$ as fixed). This gives us the main result of this paper.

\begin{manualtheorem}{C}[Summary of Theorem \ref{thm:existence of Eis measure on V3}]
    There exists a $p$-adic Eisenstein measure whose value at ``classical'' points $(\chi, \psi, \theta)$ is $G^{\tau, \kappa}_{\chi, \psi, \theta}$.
\end{manualtheorem}

\subsubsection*{Structure of this paper.}
In Section \ref{sec:P-Iwa level, aut reps and Eis series}, we describe the structure of our similitude unitary group $G$ at $\QQ_p$ and introduce the parabolic $P \subset G(\QQ_p)$ needed to discuss $P$-ordinary theory. Similarly, we describe its structure at $\infty$ to discuss weights of a cuspidal automorphic representation $\pi$.

In particular, we introduce (pro-$p$) \emph{$P$-Iwahori} congruence subgroups $I_{P, r} \subset G(\ZZ_p)$ which play the role of (the local factor at $p$ of) level subgroups. These levels induce a $P$-ordinary operator $e_{P,r}$ and one says that $\pi$ is $P$-ordinary (of level $r$) if its local $p$-factor $\pi_p^{I_{P,r}}$ contains a vector fixed by $e_P$. We discuss the (lack of) dependence on $r$ of the above later in Theorem \ref{thm:Pord type tau structure thm}.

Lastly, this section ends by reviewing some aspects of the doubling method of Garrett \cite{Gar84} and Piatetski-Shapiro--Rallis \cite{GPSR87} and introducing the relevant Siegel Eisenstein measure on the ''doubling'' similitude unitary group $H$ of $G$.

In Section \ref{sec:structure at p of P(a-)ord aut reps}, we briefly review some of the theory of Schneider--Zink types to study the category of admissible irreducible representations of $G(\QQ_p)$. We then use this theory in Theorems \ref{thm:canonical Pword vec of type tau w for G1} and \ref{thm:Pord type tau structure thm} to analyze the structure of $\pi_p^\Pord$ via its summands as a representation of $L_P(\ZZ_p)$. At least one of its summands $\tau$ has multiplicity 1 and it plays a crucial role to construct various objects in the final two sections of this paper.

In Section \ref{sec:explicit local SW sections}, we initiate the construction of our family of Eisenstein series by choosing specific Siegel-Weil sections on $H(\AA)$. Such a section $f$ factors as $f = \otimes_{l} f_l$, over all places $l$ of $\QQ$, and we choose each $f_l$ separately. More precisely, the choice of $f_\infty$ and $f_l$, for $l \neq p$, are relatively standard in the literature and we make choices parallel to the ones in \cite{Eis15}. At $p$ however, we generalize the complicated procedure described in \cite[Section 4.3]{EHLS} to construct $f_p$ out of the fixed type $\tau$ from the previous section. The work of \emph{loc. cit.} covers the case where $\tau$ is a $1$-dimensional character while we deal with any finite-dimensional $\tau$.

In Section \ref{sec:Pord Eisenstein measure}, we compute the Fourier coefficients of the Eisenstein series $E_f$ associated to the Siegel-Weil section $f = \otimes_l f_l$ chosen in the previous section. Then, we use the $p$-adic differential operators of \cite{EFMV18} to interpolate a large family of ($p$-adic) Eisenstein series into an Eisenstein measure.

\subsubsection*{Acknowledgments} The results of this paper represent the first main accomplishment of the author's thesis, supervised by Michael Harris. None of this work would have been possible without his countless insights and constant support.

Furthermore, I thank Ellen Eischen for describing many aspects of her work on Eisenstein series and $p$-adic measures in great detail to me. I also wish to thank Christopher Skinner, Eric Urban and Zheng Liu for their time and careful explanation of the many subtleties of Hida theory that lie underneath much of the content of this paper.

\subsection{Notation and conventions.} \label{subsec:notation and conventions}
Let $\bQQ \subset \CC$ be the algebraic closure of $\QQ$ in $\CC$. For any number field $F \subset \bQQ$, let $\Sigma_F = \hom(F, \CC) = \hom(F, \bQQ)$ denote its set of complex embeddings. We denote the corresponding ring of adeles by $\AA_F$ and write $\absv{\cdot}_F$ for the standard absolute value on $\AA^\times_F$ (instead of $\absv{\cdot}_{\AA_F}$). For $F = \QQ$, we omit the subscript and write $\AA$ (resp. $\absv{\cdot}$) for $\AA_{\QQ}$ (resp. $\absv{\cdot}_\QQ$).

Throughout this article, we fix a CM field $\KK \subset \bQQ$ with ring of integers $\OO = \OO_{\KK}$. Let $\KK^+$ be the maximal real subfield of $\KK$ and denote its ring of integers as $\OO^+ = \OO_{\KK^+}$. Let $c \in \Gal(\KK/\KK^+)$ denote complex conjugation, the unique nontrivial automorphism. Given a place $w$ of $\KK$, we write $\bar{w}$ for its complex conjugate $c(w)$.

Given a representation $\rho$ of some group $G$, we always denote its contragredient representation by $\rho^\vee$. We write $\brktdotdot_\rho$ for the tautological pairing between $\rho$ and $\rho^\vee$.

We denote the kernel $\ZZ(2\pi i) \subset \CC$ of the exponential map $\exp : \CC \to \CC^\times$ by $\ZZ(1)$. Given any commutative ring $R$, we set $R(1) := R \otimes \ZZ(1)$.

Given a map $R \to R'$ of commutative rings and an $R$-module $M$, we write $M_{R'}$ for the base change $M \otimes_R R'$ of $M$ to $R'$. 

Let $M$ be an $R$-module endowed with an action of some group $G$. For any representation $\tau$ of $G$, we denote the $\tau$-isotypic component of $M$ by $M[\tau]$. We say that $\tau$ occurs in $M$ if $M[\tau] \neq 0$.

Fix an integer prime $p$ that is unramified in $\KK$. Throughout this paper, we assume the following :

\begin{hypothesis}\label{hyp:above p split}
	Each place $v^+$ of $\KK^+$ above $p$ splits as $v^+ = w \bar{w}$ in $\KK$, for some place $w$ of $\KK$.
\end{hypothesis}

Fix an algebraic closure $\bQQ_p$ of $\QQ_p$ and an embedding $\incl_p : \bQQ \hookrightarrow \bQQ_p$. Define
\[
	\bZZ_{(p)} = \{z \in \bQQ : \v_p(\incl_p(z)) \geq 0 \} \ ,
\]
where $\v_p$ is the canonical extension to $\bQQ_p$ of the normalized $p$-adic valuation on $\QQ_p$. 

Let $\CC_p$ be the completion of $\bQQ_p$. The map $\incl_p$ yields an isomorphism between its valuation ring $\OO_{\CC_p}$ and the completion of $\bZZ_{(p)}$ which extends to an isomorphism $\i : \CC \xrightarrow{\sim} \CC_p$. In particular, $\CC$ is viewed as an algebra over $\ZZ_p$ (or even $\bZZ_{(p)}$) via $\i$.

Fix an embedding $\i_\infty : \bQQ \hookrightarrow \CC$ such that $\incl_p = \i \circ \i_\infty$. Identify $\bQQ$ with its images $\i_\infty(\bQQ) \subset \CC$ and $\incl_p(\bQQ) \subset \CC_p$.

Given $\sigma \in \Sigma_{\KK}$, the embedding $\incl_p \circ \sigma$ determines a prime ideal $\p_\sigma$ of $\OO_\KK$. There may be several embeddings inducing the same prime ideal. Similarly, given a place $w$ of $\KK$, let $\p_w$ denote the corresponding prime ideal of $\OO$.

Under Hypothesis \ref{hyp:above p split}, for each place $v^+$ of $\KK^+$ above $p$, there are exactly two primes of $\OO$ above $v^+$. Fix a set $\Sigma_p$ containing exactly one of these prime ideals for each place $v^+ \mid p$. Moreover, let 
\begin{equation} \label{eq:def of Sigma wrt Sigma p}
    \Sigma = \{\sigma \in \Sigma_\KK \mid \p_\sigma \in \Sigma_p\},
\end{equation}
a CM type of $\KK$, see \cite[p.202]{Kat78}. In particular, $\Sigma$ and $c \Sigma$ are disjoint, and $\Sigma_\KK = \Sigma \cup c\Sigma$. We often identify $\Sigma$ with $\Sigma_{\KK^+}$ via restriction from $\KK$ to $\KK^+$.


\section{$P$-Iwahori level subgroups, $P$-ordinary automorphic representations and Eisenstein series} \label{sec:P-Iwa level, aut reps and Eis series}

\subsection{Unitary groups} \label{subsec:unitary groups}

Let $V$ be an $n$-dimensional $\KK$-vector space, equipped with a non-degenerate Hermitian pairing $\brktdotdot_{V}$ with respect to the quadratic imaginary extension $\KK/\KK^+$ fixed in the previous section.

\subsubsection{Unitary PEL datum.} \label{subsec:unitary pel datum}
Let $\delta \in \OO$ be totally imaginary and prime to $p$. Define $\brktdotdot = \tr_{\KK / \QQ}(\delta \brktdotdot_{V})$. This choice of $\delta$ and Hypothesis \ref{hyp:above p split} ensure the existence of an $\OO$-lattice $\VV \subset V$ such that the restriction of $\brktdotdot$ to $\VV$ is integral and yields a perfect pairing on $\VV\otimes \ZZ_p$.

For each $\sigma \in \Sigma_{\KK}$, set $V_{\sigma} := V \otimes_{\KK, \sigma} \CC$ and fix a $\CC$-basis of $V_\sigma$ diagonalizing the pairing $\brktdotdot_V$. We assume that the basis is chosen so that the corresponding diagonal matrix is $\diag(1, \ldots, 1, -1, \ldots, -1)$ with $a_\sigma$ entries equal to $1$ and $b_\sigma = n - a_\sigma$ entries equal to $-1$. Fixing such a basis, let $h_{\sigma} : \CC \to \ehom_{\RR}(V_{\sigma})$ be $h_{\sigma} = \diag(z 1_{a_{\sigma}}, \bar{z} 1_{b_{\sigma}})$.

Let $h = \prod_{\sigma \in \Sigma} h_{\sigma} : \CC \to \ehom_{\KK^+ \otimes \RR}(V \otimes \RR)$, using the canonical identification
\[
    \prod_{\sigma \in \Sigma}
        \ehom_{\RR}(V_{\sigma}) 
    = 
        \ehom_{\KK^+ \otimes \RR}(V \otimes \RR)
\]
provided by our fixed choice of CM type $\Sigma$ of $\KK$. The \emph{signature} of $h$ is defined as the collection of pairs $\{(a_\sigma, b_\sigma)\}_{\sigma \in \Sigma_K}$.

The signature of $h$ is naturally related to the pure Hodge structure of weight $-1$ on $V_\CC = V \otimes \CC$ determined by $h$. Namely, we have $V_\CC = V^{-1, 0} \oplus V^{0,-1}$ where $h(z)$ acts as $z$ on $V^{-1,0}$ and as $\bar{z}$ on $V^{0,-1}$. By definition, the complex dimension of $V^{-1,0} \otimes_{\OO \otimes \CC, \sigma} \CC$ is equal to $a_\sigma$ if $\sigma \in \Sigma$ and $b_{\sigma}$ if $\sigma \in \Sigma_K \setminus \Sigma$. 

\begin{hypothesis}[Ordinary hypothesis] \label{hyp:ordinary hypothesis}
	For all embeddings $\sigma, \sigma' \in \Sigma_{\KK}$, if $\p_{\sigma} = \p_{\sigma'}$, then $a_{\sigma} = a_{\sigma'}$.
\end{hypothesis}

Using this hypothesis, given a place $w$ of $\KK$ above $p$, we can define $(a_{w}, b_{w}) := (a_{\sigma}, b_{\sigma})$, where $\sigma \in \Sigma_\KK$ is any embedding such that $\p_\sigma = \p_w$.

The tuple 
\begin{equation} \label{eq:def PEL datum P}
    \PP = 
        (
            \KK, c, \OO, \VV, 
            2\pi\sqrt{-1}\brktdotdot, h
        )
\end{equation}
is a PEL datum of unitary type, as defined in \cite[Section 2.1-2.2]{EHLS}. We denote the reflex field of $\PP$, as defined in \cite[Section 1.2.5.4]{Lan13}, by $F_\PP$. 

\begin{remark} \label{rmk:p splits in reflex field}
	As discussed in \cite[Section 2.3]{EHLS}, it is known that $F_\PP$ is contained in the algebraic closure of $\KK$. Furthermore, Hypothesis \ref{hyp:ordinary hypothesis} implies that $p$ totally splits in $F_\PP$.
\end{remark}

One can associate a group scheme $G = G_\PP$ over $\ZZ$ to $\PP$ whose $R$-points are
\begin{equation} \label{eq:def sim uni gp}
	G(R) = \{ (g, \nu) \in \GL_{\OO \otimes R}(\VV \otimes R) \times R^\times \mid \brkt{gx}{gy} = \nu \brkt{x}{y}, \forall x, y \in \VV \otimes R \},
\end{equation}
for any commutative ring $R$. We define the signature of $G$ as the signature of the underlying homomorphism $h$.

Note that $G_{/\QQ}$ is a reductive group. Moreover, our assumptions on $p$ imply that $G_{/\ZZ_p}$ is smooth and $G(\ZZ_p)$ is a hyperspecial maximal compact of $G(\QQ_p)$.

\subsection{Structure of $G$ over $\ZZ_p$}\label{subsec:structure of G over Zp}
\subsubsection{Comparison to general linear groups.} \label{subsubsec:comp to gen linear groups}
For each prime $w$ of $\OO_\KK$ above $p$, denote the localization of $\KK$ at $w$ by $\KK_w$ and its ring of integers by $\OO_w$. Consider Hypothesis \ref{hyp:above p split}, we fix identifications $\KK_w = \KK_{\bar w}$ and $\OO_w = \OO_{\bar w}$.

The factorization $\OO \otimes \ZZ_p = \prod_{w \mid p} \OO_{w}$, over such primes $w$, yields a decomposition $\VV \otimes \ZZ_p = \prod_{w \mid p} \VV_w$. We consider both $\VV_w$ and $\VV_{\bar{w}}$ as $\OO_w$-lattices. 

The above factorization of $\VV \otimes \ZZ_p$ corresponds to 
\begin{equation} \label{eq:prod GL(L otimes Zp)}
    \GL_{
        \OO \otimes \ZZ_p
    }(\VV \otimes \ZZ_p) 
        \xrightarrow{\sim} 
    \prod_{w \mid p} 
        \GL_{\OO_w}(\VV_w), 
            \ \ \ \ g \mapsto (g_{w})_{w \mid p} ,
\end{equation}
a canonical $\ZZ_p$-isomorphism. From the above, we see that $G$ splits at $p$ and obtain the identification
\begin{equation} \label{eq:prod G over Zp}
    G_{/\ZZ_p} 
        \xrightarrow{\sim} 
    \Gm \times 
    \prod_{w \in \Sigma_p} 
        \GL_{\OO_w}(\VV_w), 
            \ \ \ \ (g, \nu) \mapsto (\nu, (g_{w})_{w \in \Sigma_p}) .
\end{equation}

Furthermore, our assumption above on the pairing $\brkt{\cdot}{\cdot}$ implies that for each $w \mid p$, there is an $\OO_w$-decomposition of $\VV_w = \VV_w^+ \oplus \VV_w^-$ such that 
\begin{enumerate}
	\item $\rk_{\OO_w}{\VV_w^+} = a_{w}$ and $\rk_{\OO_w}{\VV_w^-} = b_{w}$;
	\item Upon restricting $\brkt{\cdot}{\cdot}$ to $\VV_w \times \VV_{\ol{w}}$, the annihilator of $\VV_w^\pm$ is $\VV_{\ol{w}}^{\pm}$. Hence, one has a perfect pairing $\VV_w^+ \oplus \VV_{\ol{w}}^- \to \ZZ_p(1)$, again denoted $\brktdotdot$.
\end{enumerate}

Fix dual $\OO_w$-bases (with respect to the perfect pairing above) for $\VV_w^+$ and $\VV_{\ol{w}}^-$. They yield isomorphisms
\begin{equation} \label{eq:GL(Lw pm) basis}
    \begin{tikzcd}
            \GL_{a_w}(\OO_w) 
                \arrow[r, "\sim"] 
        &
            \GL_{\OO_w}(\VV_w^+) 
                \arrow[r, "dual"] 
        &
            \GL_{\OO_w}(\VV_{\ol{w}}^-) 
                \arrow[r, "\sim"] 
        &
            \GL_{b_{\ol{w}}}(\OO_{w})
    \end{tikzcd}
\end{equation}
such that the composition is the adjoint map $A \mapsto A^* = \tp{\ol{A}}$ on $\GL_{a_w}(\OO_w) = \GL_{b_{\ol{w}}}(\OO_w)$. Furthermore, this induces an identification $\GL_{\OO_w}(\VV_w) = \GL_{n}(\OO_w)$ such that the obvious map
\begin{equation}\label{eq:GL(Lw) basis}
    \GL_{\OO_w}(\VV_w^+) 
        \times 
    \GL_{\OO_w}(\VV_w^-) 
        \hookrightarrow 
    \GL_{\OO_w}(\VV_w)
\end{equation}
is simply the diagonal embedding of block matrices.

Let $\VV^\pm = \prod_{w \mid p} \VV_w^\pm$ and let $H := \GL_{\OO \otimes \ZZ_p}(\VV^+)$. The identification \eqref{eq:GL(Lw pm) basis} above induces a canonical isomorphism
\begin{equation} \label{eq:def H}
    H \cong
    \prod_{w \mid p}
        \GL_{a_{w}}(\OO_w) = 
    \prod_{w \in \Sigma_p}
        \GL_{a_{w}}(\OO_w) \times 
        \GL_{b_{w}}(\OO_w).
\end{equation}

\begin{remark} \label{rmk:notation conv for algebraic groups}
    Here, we view $H$ as an algebraic group over $\OO \otimes \ZZ_p$. Namely, for any algebra $S$ over $\OO \otimes \ZZ_p$, we have $H(S) = \GL_S(\VV^+ \otimes_{\OO \otimes \ZZ_p} S)$. This technically leads to the confusion in notation since $H(\OO \otimes \ZZ_p)$ is equal to the set $\GL_{\OO \otimes \ZZ_p}(\VV^+)$ (also denoted $H$ above). However, we keep this convention of denoting an algebraic group by its set of points over its base ring, ignoring this minor abuse in notation.

    For instance, the algebraic group denoted $\GL_{a_w}(\OO_w)$ above technically stands for $\GL(a_w)_{/\OO_w}$. We use such a convention in many instances without comments.
\end{remark}

\subsubsection{Parabolic subgroups of $G$ over $\ZZ_p$.} \label{subsubsec:para subgp of G over Zp}
For $w \mid p$, let 
\begin{equation} \label{eq:def partitions dw}
	\d_{w} = \left( n_{w,1}, \ldots, n_{w, t_{w}} \right)
\end{equation}
be a partition of $a_{w} = b_{\ol{w}}$. Let $P_{\d_{w}} \subset \GL_{a_{w}}(\OO_w)$ denote the standard parabolic subgroup
\[
    P_{\d_{w}}
        =
    \left\{
        \begin{pmatrix}
            M_{t_w} & & * &  & * \\
              & \ddots & & & \\
            0 & &  M_i &  &* \\
              & & & \ddots &  \\
            0 & &  0 & & M_1 \\
        \end{pmatrix} \in \GL_{a_w}(\OO_w) 
            \;\Bigg\vert\;
        M_i \in \GL_{n_{w,i}}(\OO_w)
    \right\}
\]
corresponding to $\d_{w}$. Denote its unipotent radical subgroup by $P_{\d_w}^u$, its Levi by $L_{\d_w}$ and maximal subtorus by $T_w$. Note that $L_{\d_w} \simeq \GL_{n_{w,t_w}}(\OO_w) \times \ldots \GL_{n_{w,1}}(\OO_w)$.

Define the parabolic $P_H \subset H$ as the $\ZZ_p$-parabolic that corresponds to the products of all the $P_{\d_{w}}$ via the isomorphism \eqref{eq:def H}. Its unipotent radical $P_H^u$, Levi factor $L_H$ and maximal subtorus by $T_H$ are obtained similarly.

Let $P^+ \subset G_{/\ZZ_p}$ be the parabolic subgroup that stabilizes $\VV^+$ and such that
\begin{equation} \label{eq:def P+}
    P^+ 
        \twoheadrightarrow 
    \Gm \times P_H \subset \Gm \times H
\end{equation}
is surjective, where the map to the first factor is the similitude character $\nu$ and the map to the second factor is projection to $H$. 

For $w \in \Sigma_p$, let $P_{w}$ be the parabolic subgroup of $\GL_{\OO_w}(\VV_w)$ given by
\begin{equation} \label{eq:def of local parabolic Pw}
    P_w = 
    \left\{
        \begin{pmatrix}
		A & B \\
		0 & D
        \end{pmatrix} 
            \in \GL_{n}(\OO_w) \mid
                A \in P_{\d_w}, 
                D \in P^{\opp}_{\d_{\ol{w}}}
    \right\} \ ,
\end{equation}
via the isomorphisms \eqref{eq:GL(Lw pm) basis} and \eqref{eq:GL(Lw) basis}.

We identify $P = \prod_{w \in \Sigma_p} P_{w}$ as a subgroup of $G_{/\ZZ_p}$ via \eqref{eq:prod G over Zp}. Our choices of bases above imply that under the isomorphisms \eqref{eq:prod G over Zp} and \eqref{eq:GL(Lw pm) basis}, $P^+$ corresponds to
\begin{equation} \label{eq:iso P+ with Gm x P}
	P^+ \xlongrightarrow{\sim} \Gm \times P.
\end{equation}

This induces an isomorphism $L_H \cong L_P := P/P^u$, where $P^u$ is the unipotent radical of $P$. We again identify $L_P$ as the subgroup of $P$ consisting of collections of block-diagonal matrices (the sizes of the blocks are determined by the partitions $(\d_w)_{w \mid p}$). 

\begin{remark} \label{rmk:trivial partition}
    The trivial partition of $a_{w}$ is $(1, \ldots, 1)$ (of length $t_{w} = a_{w}$). If the partitions fixed above are all trivial, we write $B_w$, $B$ and $B^+$ instead of $P_w$, $P$ and $P^+$. In this case, $L_B = B/B^u$ is equal to $Z_{L_B}$ and identified with the maximal torus subgroup of $\prod_{w \in \Sigma_p} \GL_n(\OO_w)$
\end{remark}

\begin{remark} \label{rmk:Hodge partition}
    The Hodge partition of $a_{w}$ (equivalently, the \emph{other} trivial partition) is $a_w$ itself (of length $t_{w} = 1$). If all the partitions above are such we write $P_{a_w, b_w}$, $P_{\Hodge}$ and $P_{\Hodge}^+$ instead of $P_w$, $P$ and $P^+$. In this case, $L_{\Hodge} = P_{\Hodge}/P_{\Hodge}^u$ is simply $H$ as defined in \eqref{eq:def H}.
\end{remark}

\begin{definition} \label{def:def of PIwahori of level r}
    We define the $P$-Iwahori subgroup of $G$ of level $r \geq 0$ as
    \[
        I_r^0 = I_{P,r}^0 :=
        \left\{
            g \in G(\ZZ_p) \mid 
                g \text{ mod } p^r 
                \in P^+(\ZZ_p/p^r \ZZ_p)
        \right\}
    \]
    and the pro-$p$ $P$-Iwahori subgroup $I_r = I_{P,r}$ of $G$ of level $r$ as 
    \[
        I_r = I_{P,r} :=
        \left\{
            g \in G(\ZZ_p) \mid 
                g \text{ mod } p^r 
                \in (\ZZ_p/p^r\ZZ_p)^\times 
                \times P^u(\ZZ_p/p^r \ZZ_p)
        \right\}.
    \]
\end{definition}

\begin{remark} \label{rmk:not parahoric}
    We refrain from referring to $I_r^0$ as a \emph{parahoric} subgroup of $G$. This terminology is usually reserved for stabilizers of points in the Bruhat-Tits building. We make no attempt here to introduce our construction from the point of view of these combinatorial and geometric structures.
\end{remark}

The inclusion of $L_P(\ZZ_p)$ in $I_r^0$ yields a canonical isomorphism 
\begin{equation} \label{eq:iso LP mod pr with Ir0 mod Ir}
    L_P(\ZZ_p/p^r\ZZ_p) \xrightarrow{\sim} I_r^0/I_r \ .
\end{equation}

We later consider (vector-valued) modular forms that are fixed under the action of $I_r$, for some $r \gg 0$, such that $I_r^0/I_r$ acts via an irreducible representation $\tau$. Considering the isomorphism above, such $\tau$ is simply a smooth irreducible representation of $L_P(\ZZ_p)$ and we refer to such representations as \emph{$P$-nebentypus} of level $r \gg 0$.

For each $w \in \Sigma_p$, one similarly defines $I_{w, r}^0$ and $I_{w, r}$ by replacing $P^+$ by $P_{w}$ and working in $\GL_{n}(\OO_w)$ instead of $G(\ZZ_p)$. Let
\begin{equation} \label{eq:facto PIwahori over Sigma p}
    I_r^{\GL} = 
    \prod_{w \in \Sigma_p}
        I_{w, r} 
        \ \ \ \text{and} \ \ \ 
    I_r^{0,\GL} = 
    \prod_{w \in \Sigma_p} 
        I_{w, r}^0 ,
\end{equation}
so that $I_{r}$ and $I_{r}^0$ correspond to $\ZZ_p^\times \times I_{r}^{\GL}$ and $\ZZ_p^\times \times I_{r}^{0, \GL}$ respectively, via the isomorphisms \eqref{eq:prod G over Zp} and \eqref{eq:GL(Lw pm) basis}.

Lastly, using the identifications \eqref{eq:def H}, set 
\begin{equation} \label{eq:def of PIwahori in H}
    I^H_r = I_r^{\GL} \cap H
        \ \ \ \text{and} \ \ \ 
    I^H_{w,r} = I_{w,r} \cap (\GL_{a_w}(\OO_w) \times \GL_{b_w}(\OO_w)),
\end{equation}
and define both $I^{0,H}_r$ and $I^{0,H}_{w,r}$ similarly.

\subsubsection{Certain matrices at $p$} \label{subsubsec:certain matrices at p}
In subsequent sections, we study certain $P$-ordinary Hecke operators at $p$ associated to the parabolic subgroups introduced above. Therefore, let us define the following matrices :

Given $w \in \Sigma_p$ and $1 \leq i \leq n$, let $\beta_{w,j} \in \GL_{n}(\KK_w)$ denote the diagonal matrix
\begin{equation} \label{eq:def beta w i}
    \beta_{w,i} = 
    \begin{cases}
        \diag(1_{a_w - i}, p1_i, 1_{b_w}),
            & 
        \text{if } i \leq a_w 
            \\
        \diag(p1_i, 1_{n-i}), 
            & 
        \text{if } i > a_w
    \end{cases}
\end{equation}

It corresponds to an element of $G(\QQ_p)$ under \eqref{eq:prod G over Zp} and \eqref{eq:GL(Lw) basis} (namely, all its other components are equal to 1), which we denote by $\beta_{w,i}$ again by abuse of notation.

Furthermore, let $s_w = t_w + t_{\ol{w}}$ and consider
\begin{equation} \label{eq:def partitions tilde dw}
    \widetilde{\d}_w = 
    \left( 
        \widetilde{\d}_{w,1}, 
        \ldots,
        \widetilde{\d}_{w, t_w};
        \widetilde{\d}_{w,t_w+1}, 
        \ldots,
        \widetilde{\d}_{w, s_w}
    \right) :=
    \left( 
        n_{w, 1}, 
        \ldots, 
        n_{w, t_w} ; 
        n_{\ol{w}, t_{\ol{w}}}, 
        \ldots, 
        n_{\ol{w}, 1} 
    \right),
\end{equation}
a partition of $n = a_w + b_w$. For $j=1, \ldots, s_w$, let $D_w(j)$ be the partial sum $\sum_{i=1}^j \widetilde{\d}_{w,i}$. We define
\begin{equation} \label{eq:definition of beta P}
    \beta_{P, p} =
    \prod_{w \in \Sigma_p}
    \prod_{j = 1}^{s_w-1}
        \beta_{w,D_w(j)}
\end{equation}

By construction, $\beta_{P,p}$ lies in the center $Z(L_P)$ of $L_P(\QQ_p)$. More generally, we let $\HH_P \subset Z(L_P)$ denote the submonoid generated by $\{\beta_{w, D_w(j)} : w \in \Sigma_p, 1 \leq j < s_w\}$.

\subsection{Structure of $G$ over $\CC$.} \label{subsec:structure of G over C}
Consider the pure Hodge decomposition $V_\CC = \VV \otimes \CC = V^{-1, 0} \oplus V^{0, -1}$ of weight $-1$, as in Section \ref{subsec:unitary pel datum}, for the $\OO$-lattice $\VV$ associated to $\PP$. By definition of the reflex field $F = F_\PP$ of $\PP$, the graded piece $W = V/V^{0,-1}$ of the corresponding Hodge filtration is defined over $F$.

Let $S_p = \OO_F \otimes \ZZ_{(p)}$ and recall that $\OO$ denotes the ring of integers of $\KK$. Fix an $S_p$-submodule $\Lambda_0$ of $W$ that is stable under the $\OO$-action (induced by the action of $\OO$ on $\VV$) and such that $\Lambda_0 \otimes_{S_p} \CC = W$. The module $\Lambda_0^\vee = \hom_{\ZZ_{(p)}}(\Lambda_0, \ZZ_{(p)}(1))$ has a natural $\OO \otimes S_p$-action via
\[
    (b \otimes s)f(x) = f(\ol{b}sx),
\]
for all $b \in \OO$ and $s \in S_p$.

Define $\Lambda = \Lambda_0 \oplus \Lambda_0^\vee$ and
\begin{align*}
    \brkt{\cdot}{\cdot}_{can} : \Lambda \times \Lambda &\to \ZZ_{(p)}(1) \\
    \brkt{(f_1,x_1)}{(f_2,x_2)}_{can} &= f_2(x_1) - f_1(x_2)
\end{align*}
so both $\Lambda_0$ and $\Lambda_0^\vee$ are isotropic submodules of $\Lambda$. Given any $b \in \OO$, we see that $\brkt{bx}{y}_{can} = \brkt{x}{\ol{b}y}_{can}$.

The pair $(\Lambda, \brkt{\cdot}{\cdot}_{can})$ induces an $S_p$-group scheme $G_0$ whose $R$-points are given by
\[
    G_0(R) = 
    \left\{ 
        (g, \nu) \in \GL_{R}(\Lambda \otimes_{S_p} R) \times R^\times \mid \brkt{gx}{gy}_{can} = \nu \brkt{x}{y}_{can}, x, y \in \Lambda \otimes R
    \right\} \ ,
\]
for any $S_p$-algebra $R$. Let $P_{h, 0} \subset G_0$ denote the parabolic subgroup that stabilizes $\Lambda_0$.

One readily checks that there is an isomorphism $V \cong \Lambda \otimes_{S_p} \CC$ of $\CC$-vector spaces that identifies $V^{-1,0}$ (resp. $V^{0, -1}$) with $\Lambda_0 \otimes_{S_p} \CC$ (resp. $\Lambda^\vee_0 \otimes_{S_p} \CC$) and the pairing $\brktdotdot$ with $\brktdotdot_{can}$. In other words, it yields an identification between $G_{/\CC}$ and $G_{0/\CC}$. Clearly, it identifies $P_{h, 0}(\CC)$ with $P_h(\CC)$, where $P_h$ is the stabilizer of the Hodge filtration on $L \otimes \RR$.

\begin{remark} \label{rmk:Lambda0 vs V -1 0}
    The advantage of introducing $\Lambda_0$ is that it is well-defined over $S_p$, as opposed to $V^{-1,0}$, allowing us to view classical algebraic weights $p$-adically, see Section \ref{subsubsec:padic weights}.
\end{remark}

Let $H_0 \subset G_0$ be the stabilizer of the polarization $\Lambda = \Lambda_0 \oplus \Lambda_0^\vee$. The natural projection
\begin{equation} \label{eq:iso H0 with Gm x GL(Lambda0vee)}
    H_0 \to \Gm \times \GL_{S_p} (\Lambda_0^\vee)
\end{equation}
is an isomorphism, and the isomorphism between $G_{/\CC}$ and $G_{0/\CC}$ above identifies $H_0(\CC)$ with $C(\CC)$, where $C_{/\RR}$ is the centralizer of $h$ under the conjugation action of $G_{/\RR}$. In what follows, we introduce an explicit relation between $H(\ZZ_p)$ and $H_0(S_p)$ over a common base ring. 
 
\subsubsection{Algebraic weights.} \label{subsubsec:alg weights}
Let $\KK'$ be the Galois closure of $\KK$ and $\p' \subset \OO_{\KK'}$ be the prime above $p$ determined by $\incl_p$. From \cite[Corollary 1.2.5.6]{Lan13}, $\KK'$ contains $F$. Therefore, we can view $S_0 := \OO_{\KK', (\p')}$ as an algebra over $S_p = \OO_{F, (p)}$.

By definition of $\KK'$, we have $\OO \otimes S_0 = \prod_{\sigma \in \Sigma_\KK} S_0$. This naturally induces decompositions $\Lambda_0 \otimes S_0 = \prod_{\sigma \in \Sigma_\KK} \Lambda_{0, \sigma}$ and $\Lambda_0^\vee \otimes S_0 = \prod_{\sigma \in \Sigma_\KK} \Lambda^\vee_{0, \sigma}$. Moreover, the identification \eqref{eq:iso H0 with Gm x GL(Lambda0vee)} yields an isomorphism
\begin{equation} \label{eq:prod H0 over S0}
    H_{0 /S_0} 
        \xrightarrow{\sim} 
    \Gm
        \times 
    \prod_{\sigma \in \Sigma_\KK}
        \GL_{\OO \otimes_{\OO, \sigma} S_0}(
            \Lambda_{0,\sigma}^\vee
        )
    .
\end{equation}

Since $S_0$ is a PID, one readily sees that $\Lambda_{0, \sigma}$ (resp. $\Lambda_{0,\sigma}^\vee$) is a free $S_0$-module of rank $a_\sigma$ (resp. $b_\sigma$). Furthermore, for each $\sigma \in \Sigma_\KK$, the pairing $\brktdotdot_{can}$ identifies $\Lambda^\vee_{0, \sigma c}$ with $\hom_{\ZZ_{(p)}}(\Lambda_{0, \sigma} ,\ZZ_{(p)}(1))$. Fix dual bases for $\Lambda_{0, \sigma}$ and $\Lambda^\vee_{0, \sigma c}$, so that \eqref{eq:prod H0 over S0} induces an identification
\begin{equation} \label{eq:H0 basis}
    H_{0\,/S_0} \xrightarrow{\sim} 
    \Gm \times 
    \prod_{\sigma \in \Sigma_\KK}
        \GL_{b_\sigma}(S_0) \ .
\end{equation}

Let $B_{H_0} \subset H_{0\,/S_0}$ be the Borel subgroup that corresponds to the product of the lower-triangular Borel subgroups via the isomorphism \eqref{eq:H0 basis}. In other words, $B_0$ is the (minimal) parabolic described at the end of Section \ref{subsec:structure of G over C} corresponding to the trivial partitions, see Remark \ref{rmk:trivial partition}. Let $T_{H_0} \subset B_{H_0}$ denote its maximal subtorus and let $B^u_{H_0}$ denote its unipotent radical subgroup.

Given an $S_0$-algebra $R$, a weight is a character $\kappa$ of $T_{H_0}$ over $R$ is identified via the isomorphism \eqref{eq:H0 basis} with a tuple
\[
    \kappa = 
        (
            \kappa_0, 
            (
                \kappa_{\sigma}
            )_{
                \sigma \in \Sigma_\KK 
            }
        ) ,
\]
where $\kappa_0 \in \ZZ$ and $\kappa_{\sigma} = (\kappa_{\sigma, j}) \in \ZZ^{b_{\sigma}}$. For 
\[
    t = 
        (
            t_0, 
            ( 
                \diag(
                    t_{\sigma, b_{\sigma}}, 
                    \ldots, 
                    t_{\sigma, 1}
                )
            )_{
                \sigma \in \Sigma_\KK
            }
        ) \in T_{H_0},
\]
one has
\begin{equation} \label{eq:def kappa(t) formula}
    \kappa(t) = 
    t_0^{\kappa_0} 
    \prod_{\sigma \in \Sigma_\KK} 
    \prod_{i=1}^{b_{\sigma}}
        t_{\sigma, i}^{\kappa_{\sigma, i}}
\end{equation}
and we refer to $\kappa$ as a \emph{weight}.

We say that $\kappa$ is dominant if $\kappa_{\sigma, i-1} \geq \kappa_{\sigma, i}$ for all $\sigma \in \Sigma_\KK$, $1 < i \leq b_{\sigma}$, or equivalently if it is dominant with respect to the opposite Borel $B_{H_0}^\opp$ (of upper-triangular matrices). We say that $\kappa$ is regular if $\kappa_{\sigma, i-1} > \kappa_{\sigma, i}$ for all $\sigma \in \Sigma_\KK$, $1 < i \leq b_{\sigma}$.

\subsubsection{$P$-parallel weights.} \label{subsubsec:P parallel weights}
Given $\sigma \in \Sigma_\KK$, let $w$ be the place of $\KK$ above $p$ such that $\p_\sigma = \p_w$. In this section, we write $\d_\sigma$ for the partition $\d_w = (n_{w, 1}, \ldots, n_{w, t_w})$ of $a_\sigma = a_w$ introduced in Section \ref{subsubsec:para subgp of G over Zp}, $t_\sigma$ for $t_w$ and $n_{\sigma, j}$ for $n_{w,j}$.

We denote the standard lower-triangular parabolic subgroup of $\GL_{b_\sigma}(S_0)$ corresponding to $\d_{\sigma c}$ by $P_{0, \d_{\sigma c}}$. Define $P_{H_0} \subset H_0$ as the $S_0$-parabolic subgroup corresponding to the product $\prod_{\sigma \in \Sigma_\KK} P_{0, \d_{\sigma c}}$ via \eqref{eq:H0 basis}. We denote its unipotent radical by $P_{H_0}^u$ and its Levi factor by $L_{H_0}$.

We identify $L_{H_0}$ with
\begin{equation} \label{eq:prod L H0 over S0}
    \Gm 
        \times 
    \prod_{\sigma \in \Sigma_\KK} 
    \prod_{j=1}^{t_\sigma} 
        \GL_{S_0}(n_{\sigma,j})
\end{equation}
via \eqref{eq:prod H0 over S0} and the obvious block-diagonal embeddings (for each $\sigma \in \Sigma_\KK$).

We say that a weight $\theta = (\theta_0, (\theta_\sigma)_{\sigma \in \Sigma_\KK})$ of $T_{H_0}$ is \emph{$P$-parallel} if $\theta$ extends to a character of $L_{H_0}$. In particular, using the same notation as in Remark \ref{rmk:trivial partition}, we see that every weight is $B$-parallel.

For $1 \leq j \leq t_{\sigma c}$, let $N_{\sigma, j}$ denote the partial sum $\sum_{k=1}^j n_{\sigma c, k}$ and define $N_{\sigma, 0} = 0$. By identifying each $\theta_\sigma$ with a tuple in $\ZZ^{b_\sigma}$ as above, $\theta$ is $P$-parallel if and only if
\begin{equation}\label{eq:P parallel weights equalities}
    \theta_{\sigma, 1+N_{\sigma, j}} = \theta_{\sigma, 2+N_{\sigma, j}} = \ldots = \theta_{\sigma, N_{\sigma, j+1}},
\end{equation}
for all $\sigma \in \Sigma_\KK$ and $0 \leq j < t_{\sigma c}$.

In other words, $\theta$ is $P$-parallel if and only if there exists a character $\hat\theta$ of the center $Z(L_{H_0})$ of $L_{H_0}$ such that $\theta = \hat{\theta} \circ \det_{\mathrm{block}}$, where $\det_{\mathrm{block}}$ is the ``block-by-block'' determinant map. Clearly, $\hat{\theta}_0 = \theta_0$ and $\hat{\theta}_\sigma = (\theta_{N_{\sigma,1}}, \ldots, \theta_{N_{\sigma, t_{\sigma c}}})$.

\begin{remark} \label{rmk:center vs cocenter}
    Some might prefer to view $\hat\theta$ as a character of the cocenter of $L_{H_0}$ (i.e. the quotient $L_{H_0}$ by matrices whose blocks all have determinant 1). As the cocenter is canonically isomorphic to $Z(L_{H_0})$, we prefer to view $\hat\theta$ as a character of $Z(L_{H_0})$ to avoid introducing additional notation.
\end{remark}

\begin{remark} \label{rmk:identification of P parallel weights}
    In Section \ref{subsec:Eis measure}, given a $P$-parallel weight $\theta$ we identify it with the character $\hat\theta$ of $Z(L_{H_0})$ without comment. However, the reader should keep in mind that $\hat\theta$ is not the restriction of $\theta$. 
\end{remark}

\subsubsection{$p$-adic weights} \label{subsubsec:padic weights}
Let $\OO'$ be the ring of integers of the smallest field $\LL' \subset \bQQ_p$ containing the image of all embeddings $\KK \hookrightarrow \bQQ_p$. In particular, $\LL'$ contains $\incl_p(\KK')$, hence $\incl_p$ identifies $\OO'$ as an $S_0$-algebra (and as an $S_p$-algebra).

Consider the factorization $\OO_{(p)} = \prod_{w \mid p} \OO_w$. Then, we have
\[
    \OO_{(p)} \otimes \OO' 
        = 
    \prod_{w \mid p} \OO_w \otimes \OO' 
        \xrightarrow{\sim}
    \prod_{w \mid p} 
        \prod_{
            \substack{
                \sigma \in \Sigma_\KK \\ 
                \p_\sigma = \p_w
            }
        } 
    \OO' 
        = 
    \prod_{\sigma \in \Sigma_\KK} \OO',
\]
by definition of $\OO'$. This identification, together with the choice of basis for $\VV^+$ in Section \ref{subsubsec:comp to gen linear groups}, yields a decomposition
\[
    \VV^+ \otimes \OO' 
        = 
    \prod_{w \mid p} \VV_w \otimes \OO' 
        = 
    \prod_{\sigma \in \Sigma_\KK} (\OO')^{a_w}.
\]

Similarly, the choice of basis for $\Lambda_0$ in Section \ref{subsubsec:alg weights} induces
\[
    \Lambda_0 \otimes_{S_p} \OO' 
        = 
    \prod_{\sigma \in \Sigma_\KK} \Lambda_{0, \sigma} \otimes_{S_0} \OO'
        =
    \prod_{\sigma \in \Sigma_\KK} (\OO')^{a_\sigma}.
\]

From the above, we obtain an identification $\VV^+ \otimes \OO' = \Lambda_0 \otimes_{S_p} \OO'$ over $\OO \otimes \OO' = \OO_{(p)} \otimes \OO'$. Therefore, using the duality between $\Lambda_0$ and $\Lambda_0^\vee$, we have an isomorphism $H_{0 /\OO'} \xrightarrow{\sim} \Gm \times H_{/\OO'}$ given by
\begin{equation} \label{eq:iso H0 with Gm x H}
    (
        \nu, 
        (g_\sigma)_{\sigma \in \Sigma_\KK}
    ) 
        \mapsto
    \left(
        \nu, 
        (
            \prod_{
                \substack{
                    \sigma \in \Sigma_\KK \\
                    \p_\sigma = \p_w
                }
            }
                \nu \cdot
                \tp{g}_{\sigma c}^{-1}
        )_{w \mid p}
    \right)
\end{equation}
using the isomorphisms \eqref{eq:def H} and \eqref{eq:H0 basis}. Let $P_{H_0}$ denote the parabolic subgroup of $H_0$ corresponding to $\Gm \times P_H$ via \eqref{eq:iso H0 with Gm x H}. In other words, $P_{H_0}$ is the standard lower triangular parabolic subgroup of $H_{0 / \OO'}$ corresponding to the partitions $\{\d_\sigma\}_{\sigma \in \Sigma_\KK}$, where
\begin{equation} \label{eq:def partition d sigma}
	\d_\sigma = (n_{\sigma, 1}, \ldots, n_{\sigma, t_\sigma}) := (n_{\bar{w}, 1}, \ldots, n_{\bar{w}, t_{\bar w}}) = \d_{\bar w}
\end{equation}
is the partition of $b_\sigma = a_{\bar w}$ corresponding to the conjugate of the unique place $w$ of $\KK$ above $p$ such that $\p_\sigma = \p_w$.

In particular, it induces an embedding $T_H(\ZZ_p) \hookrightarrow T_{H_0}(\OO')$. Given 
\[
    	t = (\diag(t_{w, a_w}, \ldots, t_{w, 1})_{w \mid p}) \in T_H(\ZZ_p),
\]
its image in $T_{H_0}(\OO')$ is naturally identified with $x = (1, t^{-1})$ and we have
\begin{equation} \label{eq:relation kappa kappa p}
    \kappa(x) = \kappa_p(t),
\end{equation}
where
\[
    	\kappa_p(t) 
        		= 
    	\prod_{w \mid p}
    	\prod_{
        		\substack{
            		\sigma \in \Sigma_\KK \\
            		\p_\sigma = \p_w
        		}
    	}
    	\prod_{i=1}^{a_\sigma}
        		\sigma(t_{w,i})^{\kappa_{\sigma c, j}}.   
\]

We sometimes write
\begin{equation} \label{eq:tuple definition of kappa p}
    \kappa_p 
        = 
    (\kappa_{\sigma c})_{\sigma \in \Sigma_\KK} 
        \in 
    \prod_{\sigma \in \Sigma_\KK} \ZZ^{a_\sigma},
\end{equation}
for convenience and refer to $\kappa_p$ as a \emph{$p$-adic weight} or as the \emph{$p$-adic weight associated to} $\kappa$. We say that $\kappa_p$ is dominant (resp. regular) if $\kappa$ is dominant (resp. regular).  

We say that $\kappa_p$ is \emph{$P$-parallel} if $\kappa$ is $P$-parallel. Clearly, $P$-parallel $p$-adic weights extend to characters of $L_H(\ZZ_p)$.

\begin{remark}
    Following the same logic as in discussion above Remark \ref{rmk:identification of P parallel weights}, a $p$-adic $P$-parallel weight $\theta_p$ naturally corresponds to a character of the center $Z(L_H)$ of $L_H(\ZZ_p)$. In Section \ref{subsec:Eis measure}, we use this identification without comment.
\end{remark}

\subsection{Conventions for automorphic representations}
Let $\kappa$ denote a dominant algebraic weight of $G$. Let $\pi$ be a holomorphic irreducible cuspidal automorphic representation of $G(\AA)$ of weight $\kappa$, as in \cite[Section 6.5]{EHLS}. Using the notation of Section \ref{subsec:structure of G over C}, let $\g = \Lie(G(\RR))_\CC$ and $U_\infty = C(\RR)$. Then, $\pi = \pi_\infty \otimes \pi_f$, where $\pi_\infty$ is an irreducible $(\g, U_\infty)$-module and $\pi_f$ is an irreducible $G(\AA_f)$ admissible representation.

\subsubsection{Ramified places away from $p$} \label{subsubsec:ramified places away from p}
Let $K \subset G(\AA_f)$ be any open compact subgroup such that $\pi_f^K \neq 0$. We say that $\pi$ has level $K$ in this case.

Let $l \neq p$ be any prime of $\QQ$ and consider the set $\PP_l$ of all primes of $\KK^+$ above $l$. Write $\PP_l = \PP_{l,1} \coprod \PP_{l,2}$, where $\PP_{l,1}$ is the subset of such primes that split in $\KK$ and $\PP_{l,2}$ is the complement. Therefore, one naturally has an identification
\[
    G(\QQ_l) = \prod_{v \in \PP_{l,1}} \GL_n(\KK_v^+) \times G_{l,2} \ ,
\]
where $G_{l,2}$ is the subgroup of elements $((x_w), t) \in \prod_{w \in \PP_{l,2}} \GL_n(\KK_w) \times \QQ_l^\times$ such that each $x_w$ preserve the Hermitian form on $V \times_{\KK} \KK_w$ with the same similitude factor $t$.

Let $S_l = S_l(K_l)$ be the subset of $\PP_l$ consisting of all places at which $K_l$ does not contain a hyperspecial subgroup. Let $S_{l, i} = S_l \cap \PP_{l, i}$ and define
\[
    G(\QQ_l)^{S_l} = 
    \begin{cases}
        \prod_{
            v \in 
                \PP_{l, 1} \backslash S_{l,1}
        } 
            \GL_n(\KK_v^+) \times G_{l, 2} , 
        & 
            \text{if } S_{l, 2} = \emptyset \\
        \prod_{
            v \in 
                \PP_{l, 1} \backslash S_{l,1}
        } 
            \GL_n(\KK_v^+) , 
        & 
            \text{otherwise.}
    \end{cases}
\]

In particular, we simply have $G(\QQ_l)^{S_l} = G(\QQ_l)$ if $S_l$ is empty. Then, let $S = S(K^p)$ be the set of primes $l \neq p$ such that $S_l$ is nonempty, commonly known as the set of \emph{bad primes} of $\pi$.

\subsubsection{Spherical vectors} \label{subsubsec:Spherical vectors}
By definition, for each $l \notin S(K^p) \cup \{p\}$, $\pi$ contains a $K_l$-spherical vector. We fix such a choice $0 \neq \varphi_{l,0} \in \pi_f^{K_l}$ and consider the corresponding factorization
\begin{equation} \label{eq:facto pi f}
    \pi_f \xrightarrow{\sim} \wh{\bigotimes}_{l}\, \pi_l,
\end{equation}
where the restricted tensor product is with respect to our choice of $\varphi_{l,0}$ for each $l \notin S(K^p) \cup \{p\}$. In particular, $\pi_f^{K}$ is identified with
\begin{equation} \label{eq:facto pi f K fixed}
    \pi_p^{K_p} \otimes \pi_S^{K_S}.
\end{equation}

\subsection{$P$-ordinary automorphic representations.} \label{subsec:Pord automorphic representations}

The identifications \eqref{eq:prod G over Zp}, \eqref{eq:GL(Lw pm) basis} and \eqref{eq:GL(Lw) basis} induce an isomorphism
\begin{equation} \label{eq:facto G(Qp)}
    G(\QQ_p) \xrightarrow{\sim} \QQ_p^\times \times \prod_{w \in \Sigma_p} G_w \ ,
\end{equation}
where $G_w = \GL_n(\KK_w)$. Consequently, given any automorphic representation $\pi$, its $p$-factor $\pi_p$ decomposes as
\begin{equation} \label{eq:facto pi p}
    \pi_p 
        \cong 
    \mu_p 
        \otimes 
    \left(
        \bigotimes_{w \in \Sigma_p} 
            \pi_w
    \right),
\end{equation}
where $\mu_p$ is a character of $\QQ_p^\times$ and $\pi_w$ is an irreducible admissible representation of $G_w$.

Consider the groups
\begin{align*}
    P \xrightarrow{\sim} 
        \prod_{w \in \Sigma_p} P_w 
    \ \ \ ; \ \ \
    I^0_r \xrightarrow{\sim} 
        \ZZ_p^\times 
        \times \prod_{w \in \Sigma_p} I_{w, r}^0 
    \ \ \ ; \ \ \
    I_r \xrightarrow{\sim} 
        \ZZ_p^\times \times 
        \prod_{w \in \Sigma_p} I_{w, r}
\end{align*}
constructed in Section \ref{subsubsec:para subgp of G over Zp}.

Fix a compact open subgroup $K_r = I_rK^p \subset G(\AA_f)$ such that $\pi_f^{K_r} \neq 0$, i.e. $\pi_f$ has level $K_r$. Then, $\pi_p^{I_r} \neq 0$ and in particular, $\mu_p$ is unramified. 

\subsubsection{$P$-ordinary subspace}\label{subsubsec:Pord rep cases}
Assume that $\pi$ is holomorphic of weight $\kappa$. Recall that $\kappa$ is a character of $T_{H_0}$ identified with a tuple $(\kappa_0, (\kappa_\sigma)_{\sigma \in \Sigma_\KK})$ such that $\kappa_0 \in \ZZ$ and $\kappa_\sigma \in \ZZ^{b_\sigma}$.

Let
\begin{equation} \label{eq:def kappa norm sigma}
    \kappa_{\norm, \sigma} 
        = 
    (
        \kappa_{\sigma, 1} - b_{\sigma}, 
        \ldots, 
        \kappa_{\sigma, b_{\sigma}} - b_{\sigma}
    ) \in \ZZ^{b_\sigma},
\end{equation}
and define the normalization of $\kappa$ as $\kappa_{\norm} = (\kappa_0, (\kappa_{\norm, \sigma})_{\sigma \in \Sigma_\KK})$. Let $\kappa' = (\kappa_{\norm})_p$ denote the $p$-adic weight associated to $\kappa_{\norm}$ as in \eqref{eq:tuple definition of kappa p}. 


For $w \in \Sigma_p$, $1 \leq j \leq s_w$, let $U_{w, D_w(j)}$ denote the double coset $[K_r \beta_{w, D_w(j)} K_r]$. We define the $j$-th normalized Hecke operators at $p$ of weight $\kappa$ as
\begin{equation} \label{definition u w j}
    	u_{w, D_w(j)} = u_{w, D_w(j), \kappa}
        		:= 
    	\kappa'(\beta_{w, D_w(j)})
    	U_{w, D_w(j)},
\end{equation}
and the Hecke operators at $p$ of weight $\kappa$ with respect to $P$ as
\begin{equation} \label{definition uP}
    	u_{P, p} = u_{P, p, \kappa}
        		:=
    	\prod_{w \in \Sigma_p}
    	\prod_{j = 1}^{s_w}
        		u_{w, D_w(j), \kappa}.
\end{equation}

It is well-known that $u_{w, D_w(j)}$ acts $p$-adically integrally on $\pi_p^{I_r}$. In other words, its generalized eigenvalues all have nonnegative $p$-adic valuations. Therefore, the limit
\[
    e_P = e_{P,p,\kappa} = \varinjlim_{n}
    \left(
        \prod_{w \in \Sigma_p}
        \prod_{j=1}^{s_w}
            u_{w, D_w(j)}
    \right)^{n!}
\]
is a well-defined operator on $\pi_p^{I_r}$, called the \textit{$P$-ordinary projection}. It projects $\pi_p^{I_r}$ onto its subspace spanned by generalized eigenspaces associated to generalized eigenvalues that are $p$-adic units.

\begin{definition} \label{def:pi is Pord of level r}
    We say that $\pi$ as above is \emph{$P$-ordinary of level $r$} if 
    \[
        \pi_p^{(\Pord, r)} := e_{P, \kappa} (\pi_p^{I_r}) \neq 0.
    \]
\end{definition}

\begin{remark} \label{rmk:Hida thm of unique ordinary vectors}
    When $P = B$, a result of Hida (see \cite[Corollary 8.3]{Hid98} or \cite[Theorem 6.6.9]{EHLS}) implies that the space of $B$-ordinary vectors (or simply \emph{ordinary} vectors) is at most 1-dimensional and does not depend on $r \gg 0$. This is no longer true for general parabolic subgroups $P$. However, Theorem \ref{thm:Pord type tau structure thm} yields an analogous result for $P$-ordinary subspaces.
\end{remark}

The above can be rephrased locally at any fixed $w \in \Sigma_p$. Indeed, note that $u_{w, D_w(j)}$ naturally acts on $\pi_f^{K_r}$ via the action of $\kappa'(\beta_{w, D_w(j)}) [I_r \beta_{w, D_w(j)} I_r]$ on $\pi_p^{I_r}$. In fact, the factorization in \eqref{eq:facto pi p} indicates that this corresponds to the action of $u_{w, D_w(j)}^{\GL} := \kappa'(\beta_{w, D_w(j)}) U_{w, D_w(j)}^{\GL}$ on $\pi_w^{I_{w,r}}$, where $U_{w, D_w(j)}^{\GL} = [I_{w,r} \beta_{w, D_w(j)} I_{w,r}]$.

Therefore, the limit
\begin{equation} \label{eq:def e P w kappa}
    e_{P, w, \kappa} = e_{P,w}
        := 
    \varinjlim \limits_{n} 
        \left(
            \prod_{j = 1}^{s_w}
                u^{\GL}_{w,D_w(j),\kappa}
        \right)^{n!}.
\end{equation}
defines an operator on $\pi_w^{I_{w,r}}$. We refer to $e_{P_w}$ as the \emph{$P_w$-ordinary projection} operator. 

We see that $\pi$ is $P$-ordinary if and only if there exists some $r \gg 0$ such that, for all $w \in \Sigma_p$, there exists $0 \neq \phi_w \in \pi_w^{I_{w,r}}$ satisfying $e_{P, w} \phi_w = \phi_w$. Such a vector $\phi_w$ must then also satisfy $u^{\GL}_{w, D_w(j)} \phi_w = c_{w, D_w(j)} \phi_w$ for some $p$-adic unit $c_{w, D_w(j)}$. 

In that case, we say that $\pi_w$ is \emph{$P_w$-ordinary of level $r$} and that $\phi_w$ is a $P_w$-ordinary vector of level $r$. We let 
\[
    \pi_w^{(\Pword, r)} := e_{P, w, \kappa} (\pi_w^{I_{w,r}})
\]
denote the space of all $P_w$-ordinary vectors of level $r$.

By definition, $\pi$ is $P$-ordinary of level $r$ if and only if $\mu_p$ is unramified and $\pi_w$ is $P_w$-ordinary of level $r$ for all $w \in \Sigma_p$.

\begin{remark}
	We sometimes refer to the collection $\{u_{w,D_w(j)} : w \in \Sigma_p, 1 \leq j \leq s_w\}$ (resp. $\{u^{\GL}_{w,D_w(j)} : 1 \leq j \leq s_w\}$) as the set of \emph{$u_p$-operators} associated to $P$ (resp. $P_w$).
\end{remark}

\subsubsection{$P$-weight-level-type} \label{subsubsec:P-WLT}
Let $\pi$ be any cuspidal automorphic representation of $G$, holomorphic of weight $\kappa$ and $P$-ordinary of level $r$. 

Since $I_r$ is normal in the $P$-Iwahori subgroup $I_r^0 = I^0_{P,r} \subset G(\ZZ_p)$ of level $r$ and the matrix $\beta_{w, D_w(j)}$, for $w \in \Sigma_p$ and $1 \leq j \leq s_w$, commutes with $I_r^0 / I_r = L_P(\ZZ_p/p^r\ZZ_p)$, we see that the action of $I_r^0$ on $\pi_p$ stabilizes $\pi_p^{(\Pord, r)}$.

In particular, we can decompose $\pi_p^{(\Pord, r)}$ as a direct sum of isotypic components over the (finite-dimensional) irreducible representations of $L_P(\ZZ_p/p^r\ZZ_p)$.

\begin{definition} \label{def:pi has P-(anti-)WLT}
    Let $\pi$ be any cuspidal automorphic representation of $G$ such that $\pi_f^{K_r} \neq 0$, for some $r \gg 0$. Let $\tau$ be some smooth irreducible representation of $L_P(\ZZ_p)$ factoring through $L_P(\ZZ_p/p^r\ZZ_p)$. Let $\kappa$ be some dominant weight of $T_{H_0}$.
    
    We say that $\pi$ has \emph{$P$-weight-level-type} $(\kappa, K_r, \tau)$ if $\pi$ is holomorphic of weight $\kappa$, $\pi_f$ has level $K_r$ and is $P$-ordinary, and the $\tau$-isotypic component $\pi_p^{(\Pord, r)}[\tau]$ of $\pi_p^{(\Pord, r)}$ is nonzero. We often shorten the notation and say that $\pi$ has \emph{$P$-WLT} $(\kappa, K_r, \tau)$.
\end{definition}

\begin{remark} \label{rmk:I P r vs I SP r}
    In Definition \ref{def:def of PIwahori of level r}, one could replace $I_{P,r}$ with the collection of $g \in G(\ZZ_p)$ such that $g \mod p^r$ is in $(\ZZ_p/p^r\ZZ_p)^\times \times SP(\ZZ_p/p^r\ZZ_p)$. Here, $SP$ is the derived subgroup of $P$ as introduced above Definition \ref{def:def of PIwahori of level r}. Let us write the corresponding group by $I_{SP, r}$ momentarily, so that we have $I_{P, r} \subset I_{SP, r} \subset I_{P,r}^0$.
    
    Then, one can define $P$-ordinary representations of $G$ using $I_{SP, r}$ instead of $I_{P,r}$. This is the $P$-ordinary notion that appears in many papers (see \cite{Pil12, LiuRos20} for examples on symplectic groups) and suffices in many applications. By doing so, the space of $P$-ordinary vectors decomposes a direct sum over all $P$-nebentypus of $\tau$ that factor through $\det : L_P(\ZZ_p) \to \ZZ_p^\times$. In particular, only characters of $L_P(\ZZ_p)$ occur as types of $P$-ordinary vectors. We develop the theory with $P^u$ instead of $SP$ to introduce finite-dimensional types in the study $P$-ordinary Hida theory (see \cite{Mar26a}) and allow more general $P$-ordinary families in future applications with $p$-adic $L$-functions (see \cite{Mar26b}).
\end{remark}

\subsection{Siegel Eisenstein series.} \label{subsec:Sgl Eis series}
In what follows, we recall much of the notation needed to work with the doubling method of Piatetski-Shapiro--Rallis and Garrett \cite{GPSR87, Gar84}. In particular, we work with different unitary groups, hence we now denote the PEL datum in \eqref{eq:def PEL datum P} by $\PP_1 = (\KK, c, \OO, \VV_1, 2\pi\brktdotdot_1, h_1)$ instead of $\PP$. 

Consider the Hermitian $\KK$-vector space $V = V_1 = \VV_1 \otimes \QQ$. When the datum is clear from context, we simply write $G = G_1 = \GU(V_1, \brktdotdot_1)$. Similarly, replacing the Hermitian vector space $(V_1, \brktdotdot_1)$ in Section \ref{subsec:unitary groups} with $(V_2, \brktdotdot_2) = (V_1, -\brktdotdot_1)$, we obtain the unitary group $G_2 = \GU(V_2, \brktdotdot_2)$. Proceeding identically with $(V_4, \brktdotdot_4) = (V_1 \oplus V_2, \brktdotdot_1 \oplus \brktdotdot_2)$, we obtain the unitary group $G_4 = \GU(V_4, \brktdotdot_4)$. To be more precise, in the construction of $G_2$ and $G_4$, we replace $\VV_1$ by $\VV_2 := \VV_1$ and $\VV_4 := \VV_1 \oplus \VV_2$ respectively.

Lastly, let $\nu_i$ denotes the similitude character of $G_i$ and define 
\[
    G_3 := \ker(\nu_1 \nu_2^{-1}) \subset G_1 \times G_2.
\]

Note that $G_3$ naturally embeds into $G_4$ and one has a diagonal embedding of $G_1(\AA)$ into $G_3(\AA) \subset G_4(\AA)$.

Similarly, for $i = 1, \ldots, 4$, let $U_i$ denote the unitary subgroup of $G_i$, namely the kernel of the corresponding similitude character. Note that $U_i$ is the restriction of scalar of a reductive group from $\KK^+$ to $\QQ$.

\subsubsection{Siegel parabolic.} \label{subsubsec:def sgl parabolic}
In what follows, we write $W$ for $V_4$ and resume writing $V$ for $V_1$. Consider the subspaces $V^d = \{(x,x) \in W : x \in V\}$ and $V_d = \{(x,-x) \in W : x \in V\}$. We identify both with $V$ via projection on their first factor. The direct sum $W = V_d \oplus V^d$ is a polarization of $\brkt{\cdot}{\cdot}_W$.

Let $P_\sgl \subset G_4$ denote the stabilizer of $V^d$ under the right-action of $G_4$, a maximal $\QQ$-parabolic subgroup. Let $M \subset P_\sgl$ denote the Levi subgroup that also stabilizes $V_d$. The unipotent radical of $P_\sgl$ is the subgroup $N$ that fixes both $V^d$ and $W/V^d$ and clearly, $P_{\sgl}/N \cong M$. Furthermore, there is a canonical identification $M \xrightarrow{\sim} \GL_{\KK}(V) \times \Gm$ via $m \mapsto (\Delta(m), \nu(m))$, where $\Delta$ is the projection
\[
     P_\sgl \to \GL_\KK(V^d) = \GL_\KK(V) \ ,
\]
whose inverse is given by 
$
    (A, \lambda) 
        \mapsto 
    \diag(\lambda (A^*)^{-1}, A)
$, where $A^* = \tp{A}^c$. 

\subsubsection{Induced Representations.} \label{subsubsec:Induced representations}
Let $\chi : \KK^\times \backslash \AA_{\KK}^\times \to \CC^\times$ be a unitary Hecke character. It factors as $\chi = \bigotimes \limits_{w} \chi_w$, where $w$ runs over all places of $\KK$. In later section, we assume that $\chi$ is of type $A_0$, i.e. we impose certain conditions on $\chi_\infty = \bigotimes \limits_{w \mid \infty} \chi_w$.

For convenience, define the character $\nabla$ of $P_\sgl(\AA)$ as
\[
    \nabla(-) = 
    \absv{ 
        \nm_{\KK/\KK^+} \circ 
        \det \circ 
        \Delta(-)
    }_{\KK^+} \cdot
    \absv{
        \nu(-)
    }_{\KK^+}^{-n} = 
    \absv{ 
        \det \circ 
        \Delta(-)
    }_\KK \cdot
    \absv{
        \nu(-)
    }_\KK^{-n/2} \ ,
\]
where $\nm_{\KK/E}$ is the usual norm homomorphism $\AA_{\KK} \to \AA_E$. One readily checks that $G_1(\AA)$, via its natural diagonal inclusion in $G_4(\AA)$, lies in the kernel of $\nabla$. Moreover, the modulus character $\delta_{\sgl}$ of $P_\sgl(\AA_\QQ)$ equals $\nabla^{n}$.

Let $s \in \CC$, and define the smooth and normalized induction
\begin{equation} \label{eq:definition I chi s normalized}
    I(\chi, s) 
    = 
    \ind{P_\sgl(\AA)}{G_4(\AA)}
        \left(
            \chi
            \left(
                \det \circ \Delta(-)
            \right)
                \cdot
            \nabla(-)^{-s}
        \right).
\end{equation}

This degenerate principal series is identical to the one in \cite[Section 4.1.2]{EHLS}. It is also equal to the smooth, unnormalized parabolic induction
\begin{equation} \label{eq:definition I chi s unnormalized}
    I(\chi, s) =
    \Ind_{P_\sgl(\AA)}^{G_4(\AA)}
        \left(
            \chi
            \left(
                \det \circ \Delta(-)
            \right) 
                \cdot
            \nabla(-)^{-s - \frac{n}{2}}
        \right),
\end{equation}
and factors as a restricted tensor product of local induced representations
\[
    I(\chi, s) = \bigotimes_{v} I_v(\chi_v, s),
\]
where $v$ runs over all places of $\QQ$ and $\chi_v = \bigotimes \limits_{w | v} \chi_w$. The definition of $I_v(\chi_v, s)$ is given by the obvious local analogue of \eqref{eq:definition I chi s unnormalized} at $v$.

\begin{remark} \label{rmk:comp s sE and sEL}
    To compare with results in \cite{Eis15} and \cite{EisLiu24}, let us write $s_E$ and $s_{EL}$ for the variable $s$ appearing in the unnormalized parabolic induction functor for these articles respectively. Then, the relations with our variable $s$ are $s_E = s + \frac{n}{2}$ and $s_{EL} = -s$.
\end{remark}

\subsubsection{Siegel-Weil sections and Eisenstein series.} \label{subsubsec:SW sections and Eis series}
Given a Siegel-Weil section $f = f_{\chi, s}$ of $I(\chi, s)$, one constructs the \emph{standard (nonnormalized)} Eisenstein series
\begin{equation} \label{def Eis series}
    E_f(g) = 
        \sum_{
            \gamma \in P_\sgl(\QQ) \backslash G_W(\QQ)
        } 
        f(\gamma g)
\end{equation}
as a function on $G(\AA)$. It converges on the half-plane Re$(s) > n/2$ and if $f$ is right-$K$-finite, for some maximal compact open subgroup $K \subset G_W$, it admits a meromorphic continuation on $\CC$.

\begin{remark} \label{rmk:local SW sections and comparison to EHLS}
    In Section \ref{sec:explicit local SW sections}, we choose explicit $f_v \in I_v(\chi_v, s)$, for each place $v$ of $\QQ$, so that the Eisenstein series associated to $f = \otimes_v f_v$ can be interpolated into a $p$-adic Eisenstein measure and pairs well with $P$-ordinary representations to interpolate special $L$-values. Establishing this first fact is the main goal of this paper, while the second fact is the subject of the author's upcoming work \cite{Mar26b}.
    
    As foreshadowed in the introduction, the main novelty here is the several adjustments required for our choice of section at $p$, and the role of types, to construct a Siegel Eisenstein series that interpolates properly $p$-adically along a $P$-ordinary family. 

    The main difference from the similar construction in \cite[Section 4.3.1]{EHLS} is that the locally constant function $\mu$ in \emph{loc. cit.}, which is essentially the nebentypus of an ordinary cuspidal automorphic representation, is replaced by a (matrix coefficient of a) type of a $P$-ordinary cuspidal automorphic representations.
\end{remark}

\section{Structure at $p$ of $P$-ordinary automorphic representations.} \label{sec:structure at p of P(a-)ord aut reps}

The main results of this section are Theorem \ref{thm:canonical Pword vec of type tau w for G1} and \ref{thm:Pord type tau structure thm}.

\subsection{Local theory of types for smooth representations.} \label{subsec:local theory of types for smooth reps}
For the remainder of this section, fix a place $w \in \Sigma_p$. In all that follows, we remove $w$ from our notation. 

Let $F = \KK_w$, $\OO = \OO_w$. Recall that by assumption, $F$ is the unique unramified extension of $\QQ_p$ of degree $f$. Fix a valuation $v$ on $F$ normalized so that $v(p) = 1$. Let $P = P_w$ denote the parabolic subgroup of $G = \GL_n(\OO)$ from \eqref{eq:def of local parabolic Pw}. 

In this section, we review some facts about the category $\Rep(G)$ of smooth complex representations of $G$. All of what follows remains true if we replace $G$ by a finite product of general linear groups.

\subsubsection{Parabolic inductions and Jacquet modules.} \label{subsubsec:Parabolic inductions}
Let $\delta_P : P \to \CC^\times$ denote the modulus character of $P$. Recall that $\delta_P$ factors through $L = P/P^u$ and, using the same notation as in Section \ref{subsubsec:para subgp of G over Zp}, we have
\[
	\delta_P(t_{D(j)})^{-1} 
		= 
	[P^u(\OO) : t_{D(j)}^{-1} P^u(\OO) t_{D(j)}] 
\]
for any $1 \leq j \leq s$. Or more explicitly,
\[
	v(\delta_P(t_{D(j)}))
		=
	\begin{cases}
		f D(j)b, & \text{if } D(j) \leq a \\
		f a(n-D(j)), & \text{if } D(j) > a. \\
	\end{cases}
\]

\begin{remark}
	If $B \subset Q \subset P$ is a refinement of $P$ constructed as in Section \ref{subsubsec:para subgp of G over Zp}, then $\delta_P = \delta_Q |_P$. In particular, the modulus character of any refinement of $P$ is a restriction of $\delta_B$. Therefore, in what follows, we simply write $\delta$ for any restriction of $\delta_B$ without risk of confusion.
\end{remark}

Given a smooth representation $\sigma$ of $L$, we often consider $\sigma$ as a representation of $P$ by letting $N := P^u$ act trivially without comments. Let $\Ind_P^{G} \sigma $ denote the classical (non-normalized) parabolic induction functor from $P$ to $G$. Similarly, we let
\[
    \ind{P}{G} \sigma = \Ind_P^G (\sigma \otimes \delta^{1/2})
\]
denote the \emph{normalized} parabolic induction functor.

In what follows, we prefer to work with the normalized version but everything can be written with non-normalized parabolic induction as well.

The left adjoint of parabolic induction is given by the $P$-Jacquet functor sending a representation $\pi$ of $G$ to its $P$-Jacquet module
\[
    \pi_{P^u} := \pi / \{n v - v \colon n \in P^u, v \in \pi\},
\]
which is an $L$-representation since $L$ normalizes $P^u$.

Using the modulus character, this can be normalized into the \emph{normalized $P$-Jacquet module} functor $\r{P}{G} : \Rep(G) \to \Rep(L)$ as
\[
    \r{P}{G}(\pi) = \pi_{P^u} \otimes \delta^{-1/2}
\]

The above is the left adjoint of $\ind{P}{G}$. In other words, Frobenius reciprocity \cite[Theorem 2.4.1]{Cas95} can be stated without normalization as
\[
    \hom_G(
        \pi, \Ind_P^G \sigma
    )
        \cong
    \hom_L(
        \pi_{P^u}, \sigma
    ),
\]
or with normalization as
\[
    \hom_G(
        \pi, \ind{P}{G} \sigma
    )
        \cong
    \hom_L(
        \r{P}{G} \pi, \sigma
    ).
\]

It is well-known that these functors are all exact.

\subsubsection{Schneider--Zink types} \label{subsubsec:SZ types}
In \cite{SchZin99}, Schneider and Zink used types $(K, \tau)$, where $K$ is a maximal compact open subgroup of $G$ and $\tau$ is a smooth irreducible representation of $K$, to study the structure of $\Rep(G)$, refining the approach Bushnell and Kutzko from \cite{BusKut98, BusKut99}. Up to conjugation, we can always assume that $K = \GGcal$. 

\begin{remark}
    For our purposes, the main advantage of these \emph{Schneider--Zink} types $(K, \tau)$ is that $K$ is always a maximal compact open subgroup of $G$, as opposed to \emph{Bushnell-Kutzo} types $(J, \tau)$ where $J$ is allowed to be any compact open of $G$.
\end{remark}

Via the local Langlands correspondence, these Schneider--Zink types essentially refine the ones of Bushnell-Kutzko by also carrying information about the monodromy operator on the associated Weil-Deligne representation of a given smooth representation of $G$, see \cite[Proposition 6.2]{SchZin99}, \cite[Theorem 6.5.3]{BC09} or \cite[Theorem 2.5.4]{HLLM23}. 

Although we do not need the all the properties of these types provided by these three results, we use \cite[Theorem 6.5.3 (i)]{BC09} which implies that for each admissible irreducible representation $\sigma$ of $G$, there exists a smooth irreducible representation $\tau$ of $\GGcal$ such that $\tau$ has multiplicity one in $\sigma|_{\GGcal}$.

Note that the above does not mention anything about the uniqueness of such a representation $\tau$ of $\GGcal$. Therefore, for later purposes, we fix a choice of such a representation $\tau = \tau_\sigma$ for each $\sigma$ and refer to it as our \emph{fixed choice of Schneider--Zink type for $\sigma$}. We also say that $\tau$ is the (chosen) \emph{SZ-type} of $\sigma$.

\begin{remark} \label{rmk:SZ types of twists and contragredient}
    We choose them compatibly so that, given an unramified character $\psi$ of $G$, the SZ-types of $\sigma$ and $\sigma \otimes \psi$ satisfy $\tau_{\sigma \otimes \psi} = \tau_{\sigma} \otimes \psi$. We also choose them so that the SZ-type of the contragradient $\sigma^\vee$ is $\tau_{\sigma^\vee} = (\tau_\sigma)^\vee$.
\end{remark}


\subsection{Structure theorem for $P$-ordinary automorphic representations.} \label{subsec:Pord theory on G}
In what follows, we solely work with $G = G_1 = \GU(V)$ and use the notation of Section \ref{subsec:Pord automorphic representations} freely. In particular, we work with a cuspidal automorphic representation $\pi$ for $G$ and write $\pi_p = \mu_p \otimes \left( \otimes_{w \in \Sigma_p} \pi_w \right)$ for its $p$-component.

Assume that $\pi$ is holomorphic and that its weight $\kappa$ satisfies
\begin{equation} \label{eq:ineq kappa sigma}
    	\kappa_{\sigma, b_\sigma} + \kappa_{\sigma c, a_\sigma} \geq n, \forall \sigma \in \Sigma_\KK.
\end{equation}

\subsubsection{Action of $u_p$-operators locally} \label{subsubsec: up operators locally}
Fix a place $w \in \Sigma_p$. Recall that the parabolic $P_w$ of $G_w = G(\KK_w)$ has $s_w$ blocks along its diagonal. Consider the double coset operator $U_{w, D_w(j)}^{\GL} = [I_{w, r} t_{w, D_w(j)} I_{w, r}]$ acting on $\pi_w^{I_{w, r}}$, as in Section \ref{subsubsec:Pord rep cases}, for $1 \leq j \leq s_w$. This action is independent of $r \geq 1$ so we can consider the action on $\pi_w^N = \bigcup_r \pi_w^{I_{w, r}}$.

As explained in \cite[Section 5.2]{Hid98}, the space $\pi_w^{N_w}$ admits a decomposition as $\pi^{N_w}_{w, \inv} \oplus \pi^{N_w}_{w, \nil}$ such that, for $1 \leq j \leq s_w$, $u_{w, D_w(j)}^{\GL}$ is invertible on $\pi^{w, D_w(j)}_{\inv}$ and nilpotent on $\pi^{N_w}_{w, \nil}$. Here, $N_w = P_w^u(\OO_w)$.
    
    Moreover, \cite[Proposition 5.1]{Hid98} shows that the natural projection from $\pi_w$ to its $P_w$-Jacquet module $(\pi_w)_{P_w^u}$ induces an isomorphism $\pi_{w, \inv}^{N_w} \cong (\pi_w)_{P_w^u}$ that is equivariant for the action of all the $U^{\GL}_{w, D_w(j)}$ operators.

In particular, the space of $P_w$-ordinary vectors $(\pi_w)^{\Pword} \subset \pi_{w, \inv}^{N_w}$ embeds in the $P_w$-Jacquet module $(\pi_w)_{P_w^u}$ and
\[
	U_{w, D_w(j)}^{\GL} = I_{w, r} t_{w, D_w(j)} I_{w, r} = \bigsqcup_{u \in I_{w, r} /t_{w, D_w(j)}^{-1} I_{w, r} t_{w, D_w(j)}} u t_{w, D_w(j)} I_{w, r}
\]
acts via multiplication by $\delta(t_{w, D_{w, j}})^{-1} t_{w, D_w{j}}$. Here, we use the fact that
\[
	[I_{w, r} : t_{w, D_w(j)}^{-1} I_{w, r} t_{w, D_w(j)}] = [N : t_{w, D_w(j)}^{-1} N t_{w, D_w(j)}]
\]
for all $r \geq 1$.

\begin{lemma}\label{lma:Pw support}
 	Let $\pi_w$ be a $P_w$-ordinary representation of $G_w$. There exists an $L_w$-representation $\sigma_w$ such that $\pi_w \hookrightarrow \ind{P_w}{G_w} \sigma_w$ and 
	\begin{equation} \label{eq:padic units on Z Lw}
		|\kappa'(t) \delta^{-1/2}(t)\omega_{\sigma_w}(t)|_p = 1
	\end{equation}
	for all $t \in Z(L_w)$. Here, $\omega_{\sigma_w}$ denotes the central character of $\sigma_w$.
\end{lemma}

\begin{proof}
 	As explained above, since $\pi_w$ is $P_w$-ordinary, then its $P_w$-Jacquet module $(\pi_w)_{P_w^u}$ is nonzero. Therefore, its normalized $P_w$-Jacquet module $\r{P_w}{G_w} \pi$ is also nonzero. By \cite[Theorem 3.3.1]{Cas95}, the latter is both admissible and finitely generated so it admits an irreducible admissible quotient $\sigma_w$ as a representation of $L_w$. By Frobenius reciprocity and the irreducibility of $\pi_w$, it follows that $\pi_w \hookrightarrow \ind{P_w}{G_w} \sigma_w$. 

	Lastly, from our discussion, we know $u_{w, D_w(j)}$ acts on $(\pi_w)^{\Pword}$ via multiplication by $\kappa'(t_{w, D_w(j)})\delta^{-1}(t_{w, D_w(j)}) t_{w, D_w(j)}$. It embeds in $(\ind{P_w}{G_w} \sigma_w)^{\Pword}$. On the other hands, $t_{w, D_w(j)}$ acts on $\ind{P_w}{G_w} \sigma_w$ via the character $\delta^{1/2} \omega_{\sigma_w}$.
	
	Combining these two facts, we find that
	\[
		\kappa'(t_{w, D_w(j)})
		\delta^{-1/2}(t_{w, D_w(j)})
		\omega_{\sigma_w}(t_{w, D_w(j)})
	\]
	is a $p$-adic unit for all $1 \leq j \leq s_w$. This immediately implies the last claim.
 \end{proof}

In all that follows, we fix an embedding $\pi_w \hookrightarrow \ind{P_w}{G_w} \sigma_w$ as in Lemma \ref{lma:Pw support}. Our goal in the next section is to understand the image of the $P_w$-ordinary subspace in $\ind{P_w}{G_w} \sigma_w$.

\begin{remark} \label{rmk:central char determines eigenvalues}
	It follows from the proof above that the $p$-adic unit in \eqref{eq:padic units on Z Lw}, for $t = t_{w, D_w(j)}$, is exactly the $u_{w, D_w(j)}^{\GL}$-eigenvalues of \emph{any} $P_w$-ordinary eigenvector in $\pi_w$. In particular, all $u_{w, D_w(j)}^{\GL}$-eigenvactors in $\pi_w^{\Pword}$ share the same eigenvalue and the central character of $\sigma_w$ is uniquely determined by these eigenvalues.
\end{remark}

\subsubsection{Structure theorem for $P$-ordinary representations.} \label{subsubsec:strucutre thm for Pord rep of G1}
In this section, we prove a structure theorem for $P_w$-ordinary representations on $G_w$ using Lemma \ref{lma:Pw support}. Then, we formulate its immediate consequence for all global $P$-ordinary representations of $G$. 

Before doing so, we briefly the Bernstein--Zelevinsky geometric lemma, see \cite[Section VI.5.1]{Ren10} or \cite[Theorem 6.3.5]{Cas95}. It follows from our discussion above, and exactness of Jacquet module functors, that to understand $P_w$-ordinary vectors in $\ind{P_w}{G_w} \sigma_w$, it suffices to understand simultaneous eigenspaces of the matrices $t_{w, D_w(j)} \in G_w$, for $1 \leq j \leq s_w$, on the $P_w$-Jacquet module
\begin{equation} \label{eq:unnorm jacquet module of induced rep}
	(\ind{P_w}{G_w} \sigma_w)_{P_w^u} = (\r{P_w}{G_w} \ind{P_w}{G_w} \sigma_w) \otimes \delta^{1/2}
\end{equation}

Let $B_w$ denote the Borel subgroup of $G_w$ corresponding to the trivial partitions, as in Remark \ref{rmk:trivial partition}. Let $T_w$ denote the Levi factor of $B_w$. In particular, $T_w$ is the maximal torus of $G_w$.

Let $W_{G_w}$ be the Weyl group of $G_w$ with respect to $(B_w, T_w)$ and consider
\[
    	W(P_w) 
		= 
        	\{x \in W \mid 
            	x^{-1}(L_w \cap B_w)x
                		\subset 
		P_w, 
            	x(L_w \cap B_w)x^{-1}  
                		\subset 
		P_w
        	\}.
\]

Furthermore, the minimal length property of any $x \in W(P_w)$ implies that $xP_wx^{-1} \cap L_w$ is a \emph{standard} parabolic subgroup of $L_w$ with Levi factor equal to $xL_wx^{-1} \cap L_w$. Similarly, $L_w \cap x^{-1}P_w x$ is a standard parabolic subgroup of $L_w$ with Levi $L_w \cap x^{-1}L_w x$.

Denote the natural \emph{conjugation-by-$x$} functor as 
\[
    (-)^x :\Rep(xLx^{-1} \cap L_w) \to \Rep(L_w \cap x^{-1} L_w x).
\]
induced by the map $L_w \cap x^{-1} L_w x \to xLx^{-1} \cap L_w$ defined as $t \mapsto xtx^{-1}$ .

The following is a special case of the Bernstein--Zelevinsky geometric lemma (\cite[Section VI.5.1]{Ren10}).

\begin{lemma} \label{lma:P-Jacquet filtration}
    	Let $\sigma_w$ be an irreducible, admissible representation of $P_w$. There exists a filtration, indexed by $W(P_w)$, of $\r{P_w}{G_w} \ind{P_w}{G_w} \sigma_w$ as a representation of $L_w$ such that the subquotient corresponding to $x \in W(P_w)$ is isomorphic to 
    	\[
    		\ind{L_w \cap x^{-1} P_w x}{L_w} 
		\left( 
			\r{x P_w x^{-1} \cap L_w}{L_w} \sigma_w 
		\right)^x .
    	\]
	
\end{lemma}

We now prove the local version of our first main result. It generalizes \cite[Lemma 8.3.2]{EHLS} to the $P$-ordinary setting.
\begin{theorem} \label{thm:canonical Pword vec of type tau w for G1}
    	Let $\pi$ be a holomorphic $P$-ordinary representation as above such that its weight $\kappa$ satisfies Inequality \eqref{eq:ineq kappa sigma}. Let $\pi_w \hookrightarrow \ind{P_w}{G_w} \sigma_w$ be its component at $w \in \Sigma_p$ as above, a $P_w$-ordinary representation, with $\sigma_w$ as in Lemma \ref{lma:Pw support}. Given $\phi \in \pi_w$, denote its image in $\ind{P_w}{G_w} \sigma_w$ by $F_\phi : G_w \to X_w$, where $X_w$ is the vector space associated to $\sigma_w$.
    
    	The map 
	\begin{equation} \label{eq:iso pi Pord sigma}
    	\begin{aligned}
    		\pi_w^{\Pword} &\to \sigma_w \otimes \delta^{1/2} \\
		\phi &\mapsto F_{\phi}(1)
	\end{aligned}
	\end{equation}
	is an isomorphism of $L_w(\OO_w)$-representations. It is equivariant under the action of all $u_{w, D_w(j)}^{\GL}$-operators.
\end{theorem}

\begin{remark}
	Note that the modulus character $\delta$ is trivial on $L_w(\OO_w)$, hence the target of the map in $\eqref{eq:iso pi Pord sigma}$ is $\sigma_w = \sigma_w \otimes \delta^{1/2}$ over $L_w(\OO_w)$. However, the factor $\delta^{1/2}$ is crucial when considering the action of the $u_{w, D_w(j)}^{\GL}$-operators.
\end{remark}

\begin{proof}
	By abuse of notation, we write $L$ for $L(\KK_w)$. However, we still write $L(\OO_w)$ when referring to its maximal compact subgroup. To lighten the notation, we omit the subscript $w$ everywhere in this proof.
	
	Let $0 \neq \phi \in \pi^{\Pord}$ and denote the projection $F_\phi$ in the \emph{unnormalized} $P$-Jacquet module $(\ind{P}{G} \sigma)_{P^u}$ by $\bar \phi$. Translating the statement of Lemma \ref{lma:P-Jacquet filtration} as a filtration indexed by $W(P)$ of $(\ind{P}{G} \sigma)_{P^u}$, we know $\bar \phi$ contributes nontrivially to a subquotient
	\[
		\rho_x
			:=
		\ind{L \cap x^{-1} P x}{L} 
		\left( 
			\r{x P x^{-1} \cap L}{L} \sigma 
		\right)^x
			\otimes
		\delta^{1/2}
	\]
	for exactly one $x \in W(P)$.

	For all $1 \leq j \leq s$, we know $u_{D(j)}^{\GL}$ acts on $\pi^{\Pord}$, hence on $\rho_x$, via mutliplication by 
	\[
		\kappa'(t_{D(j)}) \delta^{-1}(t_{D(j)}) t_{D(j)}.
	\]
	
	Therefore, $\bar \phi \in \rho_x$ is an eigenvector for $\beta_j := t_{D(j)}$ with eigenvalue $\gamma^x_j$, such that
	\begin{equation} \label{eq:u j eigenvalues in rho x}
		\kappa'(\beta_j) \delta^{-1/2}(\beta_j) \gamma_j^x,
	\end{equation}
	is a $p$-adic unit.
	
	\textbf{CLAIM 1:} The values $\kappa'(\beta_j) \delta^{-1/2}(\beta_j) \gamma_j^x$ are $p$-adic units, for all $1 \leq j \leq s$, if and only if $x$ = 1 in $W(P)$.
	
	Let us first show how Claim 1 proves our result : We know the space of $P$-ordinary vectors in $\pi^{\Pord}$ is contained in $\pi^N_{\inv}$ and $\pr_P : \pi \to \pi_{P^u}$ induces an isomorphism on $\pi^N_{\inv} \xrightarrow{\sim} \pi_{P^u}$ which is equivariant for the action of $L(\OO)$ and all $u^{\GL}_{D(j)}$-operators. Consider the natural inclusion $\pi \hookrightarrow \ind{P}{G} \sigma$ and the corresponding embedding $\pi_{P^u} \hookrightarrow (\ind{P}{G} \sigma)_{P^u}$. 
	
	Then, Claim 1 establishes that the image of $\pi^{\Pord}$ under the map
	\[
		\pi^N_{\inv} \hookrightarrow \pi \xrightarrow{\pr_P} \pi_{P^u} \hookrightarrow (\ind{P}{G} \sigma)_{P^u}
	\]
	embeds in the subquotient $\sigma \delta^{1/2}$ corresponding to $x=1$ in the Bernstein-Zelevinski filtration.

    	This map is exactly the composition of $\pi_{\inv}^N \xrightarrow{\sim} \pi_{P^u}$ with the map $i : \pi_{P^u} \to \sigma \delta_P^{1/2}$ corresponding under the Frobenius reciprocity to the inclusion $\phi \mapsto F_\phi$ of $\pi$ into $\ind{P}{G} \sigma$. In other words, this map is $\phi \mapsto F_\phi(1)$, which establishes injectivity of \eqref{eq:iso pi Pord sigma}. 

    	On the other hand, let $s_P : \pi_{P^u} \xrightarrow{\sim} \pi^N_{\inv}$ denote the inverse of the natural isomorphism $\pi_P : \pi^N_{\inv} \xrightarrow{\sim} \pi_{P^u}$. In particular, $s_P$ is equivariant under the action of $L(\OO_w)$ and all $u_{D(j)}^{\GL}$-operators. It follows from Claim 1 and \eqref{eq:padic units on Z Lw} that $s_P$ induces an embedding $\sigma \delta^{1/2} \hookrightarrow \pi^{\Pord}$. In other words, the map in \eqref{eq:iso pi Pord sigma} is surjective, concluding our proof.

	We now prove Claim 1. Considering \eqref{eq:padic units on Z Lw}, it suffices to prove the ``only if'' part of the claim. Namely, given any $x \neq 1$ in $W(P)$, we show there exists some $1 \leq j \leq s$, such that the value in \eqref{eq:u j eigenvalues in rho x} is not a $p$-adic unit.
	
	To see this, let $Q^x := x P x^{-1} \cap L$ and let $V$ denote the vector space associated to $\r{Q^x}{L} \sigma$. View $\bar \phi \in \rho_x$ as a function $\bar \phi : L \to V$ and let $v = \bar \phi(1) \in V$. 
	
	Using that $\beta_j \in Z(L_P)$, a direct computation shows that $\beta_j$ acts on $v$ via multiplication by $(\r{Q^x}{L} \sigma)(\beta_j^x)$ and $v$ is an eigenvector of $\beta_j^x := x \beta_j x^{-1}$, for all $1 \leq j \leq s$. The $\beta_j^x$-eigenvalue of $v$ is again $\gamma_j^x$. 
	
	\textbf{CLAIM 2:} Let $\theta =  \kappa' \delta^{-1/2}$, a character of the maximal torus of $G$. Then, the values $\theta(\beta_j^x) \gamma_j^x$ are all $p$-adically integral. Namely,
	\[
		\nu_p( \theta(\beta_j^x) ) + \nu_p(\gamma_j^x) \geq 0.
	\]
	for all $1 \leq j \leq s$ and $x \in W(P)$. 
	
	Most importantly, Claim 2 proves Claim 1, hence our result, using the following logic: The fact that $\kappa'$ satisfies \eqref{eq:ineq kappa sigma} exactly implies that $\theta =  \kappa' \delta^{-1/2}$ is a regular character of the maximal torus of $G$ (with respect to the standard Borel $B$). This can be seen from \cite[p.137]{EHLS}. This exactly means that
	\begin{equation} \label{eq:padic integral values claim}
		\nu_p(\theta(\beta_j)) \geq \nu_p(\theta(\beta_j^x))
	\end{equation}
	for all $1 \leq j \leq s$ and $x \in W(P)$, with equality if and only if $\beta_j = \beta_j^x$. 
	
	Given any $x \neq 1$, there exists some $j$ such that $\beta_j \neq \beta_j^x$. Hence, combining this with \eqref{eq:padic integral values claim} implies that
	\begin{align*}
		\nu_p(\theta(\beta_j)) + \nu_p(\gamma_j^x) > 0.
	\end{align*}
	
	This exactly means that given any $x \neq 1$, there exists some $j$ for which the value in \eqref{eq:u j eigenvalues in rho x} cannot be a $p$-adic unit, as desired.

	We now prove Claim 2. To do so, we describe $\beta_j^x$ and $Q^x$ one ``block'' at a time. In other words, let us label the blocks of $L$ from $i=1$ to $i=s$ as
	\[
		L =
		\left(
		\begin{array}{cccc|ccc}
			\boxed{t\text{-th}} & & & & & & \\
			& \ddots & & & & & \\
			& & \boxed{2\text{nd}} & & & & \\
			& & & \boxed{1\text{st}} & & & \\ \hline
			& & & & \boxed{(t+1)\text{-th}} & & \\
			& & & & & \ddots & \\
			& & & & & & \boxed{s\text{-th}}
		\end{array}
		\right).
	\]
	where the first $t$ blocks fit as diagonal blocks in $\GL(a)$ and the last $(s - t)$ blocks fit as diagonal blocks in $\GL(b)$ (in the opposite order). This ordering is consistent with the conventions of \eqref{eq:def beta w i}. In other words, $\beta_j$ is the matrix as the scalar $p$ in the first $j$ blocks and the scalar $1$ in the last $(s - j)$ blocks. Denote the $i$-th block of $L$ by $L_i = \GL(n_i)$. 
	
	Using this perspective, let $k_{i,j}^x$ denote the numbers of $p$'s of $\beta_j^x$ lying in the $i$-th block of $L$. Write $\beta_j^x = \diag(\alpha_{t, j}^x, \ldots, \alpha_{1, j}^x; \alpha_{t+1, j}^x, \ldots, \alpha_{s, j}^x)$ with $\alpha_{i, j}^x \in L_i$. 
	
	By construction of $W(P)$ (as the set of representatives of $W_{L} \backslash W_{P} / W_{L}$ of minimal lengths), it follows that
	\[
		\alpha_{i,j}^x
			=
		\begin{cases}
			\diag(1_{n_i - k_{i ,j}^x}, p 1_{k_{i, j}^x}), & \text{if } i \leq t \\
			\diag(p 1_{k_{i, j}^x}, 1_{n_i - k_{i, j}^x}), & \text{if } i > t
		\end{cases}
	\]
	
	In what follows, we view $\alpha_{i,j}^x$ both as a diagonal matrix in $L_i$ and in $L$, using the labeling above and letting all the entries in the other blocks be the identity matrix, depending on the context. It should always be clear which perspective is used for any given statement.
	
	Furthermore, let $Q_i^x$ denote the component of $Q^x$ in the $i$-th block $L_i$ of $L$. Then, again by construction of $W(P)$, $Q_i^x$ is a standard upper (resp. lower) triangular parabolic subgroup of $L_i$ if $i \leq t$ (resp. $i > t$).
	
	In particular, writing $\sigma = \bigotimes_{i=1}^{s} \sigma_i$, where $\sigma_i$ is an irreducible admissible representation of $L_i$, then
	\[
		\r{Q^x}{L} \sigma \simeq \bigotimes_{i=1}^{s} \r{Q_{i}^x}{L_{i}} \sigma_{i}
	\]
	and the eigenvalue $\gamma_j^x$ is equal to a product $\gamma_j^x = \prod_{i=1}^{s} \gamma_{i, j}^x$, where $\gamma_{i, j}^x$ is an eigenvalue of $\alpha_{i,j}^x$ on $\r{Q_{i}^x}{L_{i}} \sigma_{i}$.
	
	To describe the $p$-adic valuation of $\gamma_{i,j}^x$, we use $u_p$-eigenvectors associated to a refinement of $P$ in its $i$-th block. More precisely, recall that $P$ is the unique standard parabolic subgroup of $G$ constructed as in Section \ref{subsubsec:para subgp of G over Zp} corresponding to the partition
	\[ 
		\widetilde{\d}
			=
    		\left( 
        			\widetilde{\d}_{1}, 
        			\ldots,
        			\widetilde{\d}_{t};
        			\widetilde{\d}_{t+1}, 
        			\ldots,
        			\widetilde{\d}_{s}
   	 	\right)
	\]
	of $n$, see \eqref{eq:def partitions tilde dw}. 
	
	Let $R_{i}$ denote the unique refinement of $P$ constructed identically but replacing $\widetilde{\d}_{i}$ by $(n_{i} - k_{i, j}^x, k_{i, j}^x)$ if $i \leq t$ and $(k_{i, j}^x, n_{i} - k_{i, j}^x)$ otherwise. In other words, the standard parabolic $R_{i}^\circ = R_{i} \cap L_{i}$ of $L_{i}$ consists of 2 blocks that refine the $i$-th block of $P$. All other blocks agree. In particular, the $u_p$-operators associated to $R_{i}$ are exactly the ones associated to $P$ together with $u_{i, j}^x = \kappa'(T_{i,j}^x) [R_{i}^u(\OO) T_{i,j}^x R_{i}^u(\OO)]$, where
	\[
		T_{i,j}^x = t_{D(i-1)} \alpha_{i,j}^x = t_{D(i-1) + k_{i,j}^x}.
	\] 

	Since $Q_{i}^x$ is a refinement of $R_{i}^\circ$ in $L_{i}$, then 
	\[
		\r{Q_{i}^x}{L_{i}} \sigma_{i} = \r{Q_{i}^x}{R_{i}^\circ}(\r{R_{i}^\circ}{L_{i}} \sigma_{i})
	\]

	Furthermore, $\alpha_{i,j}^x$ is in the center of $R_{i}^\circ$, hence the modulus character of ${Q_{i}^x}$ relative to ${R_{i}^\circ}$ is trivial on $\alpha_{i,j}^x$. In other words, all eigenvalues of $\alpha_{i,j}^x$ on $\r{Q_{i}^x}{L_{i}} \sigma_{i}$ appear as eigenvalues on $\r{R_{i}^\circ}{L_{i}} \sigma_{i}$.

	To study $p$-adic valuations of such an eigenvalue, recall that $u_{i, j}^x$ acts integrally as
	\begin{align*}
		&\kappa'(T_{i,j}^x) \delta^{-1}(T_{i,j}^x) T_{i,j}^x \\
			= 
		&\kappa'(t_{ D(i-1)}) \delta^{-1}(t_{ D(i-1)}) t_{ D(i-1)}
			\cdot
		\kappa'(\alpha_{i,j}^x) \delta^{-1}(\alpha_{i,j}^x) \alpha_{i,j}^x
	\end{align*}
	on the ${R_{i}}$-Jacquet module $(\pi)_{R_{i}^u(\ZZ_p)}$ (as all $u_p$-operators do). Let $\tilde \gamma$ denote an eigenvalue of $T_{ i, j}^x$ on $\r{R_{i}}{G} \pi$, so that $\delta^{-1/2}(T_{i,j}^x) \tilde \gamma$ is an eigenvalue of $T_{ i, j}^x$ on $(\pi)_{R_{i}^u(\ZZ_p)}$.

	Considering the surjection
	\[
		\r{R_{i}}{G} \pi = \r{R_{i} \cap L}{L}( \r{P}{G} \pi) \twoheadrightarrow\r{R_{i} \cap L}{L} \sigma
	\]
	derived from the natural projection $\r{P}{G}(\pi) \twoheadrightarrow \sigma$ (coming from the definition of $\omega$ in the proof of Lemma \ref{lma:Pw support}), it follows that $\tilde \gamma$ can be written as a product
	\[
		\omega_{\sigma}(t_{ D(i-1)})
			\cdot
		\gamma'
	\]
	for some eigenvalue $\gamma'$ of $\alpha_{i,j}^x$ on $\r{R_{i}^\circ}{L_{i}} \sigma_{ i}$. Using \eqref{eq:padic units on Z Lw}, it follows that 
	\[
		\kappa'(\alpha_{i,j}^x) \delta^{-1/2}(\alpha_{i,j}^x) \gamma'
	\]
	is $p$-adically integral for any eigenvalue $\gamma'$ of $\r{R_{i}^\circ}{L_{i}}(\alpha_{i,j}^x)$. In particular, for $\gamma' = \gamma_{i,j}^x$,

	\[
		\nu_p(\gamma_{i,j}^x) \geq -\nu_p( \kappa'(\alpha_{i,j}^x) \delta^{-1/2}(\alpha_{i,j}^x) ) = -\nu_p( \theta(\alpha_{i,j}^x) )
	\]

	All of this implies
	\begin{align*}
		\nu_p(\gamma_j^x) 
			=  
		\sum_{i=1}^{s}
		\nu_p(\gamma_{i,j}^x)
			\geq
		-\sum_{i=1}^{s}	
		\nu_p( \theta(\alpha_{i,j}^x) )
			=
		-\nu_p( \theta(\beta_{j}^x) ),
	\end{align*}
	as claimed, which concludes our proof.
\end{proof}

\begin{corollary} \label{cor:Pord vectors of type tau}
	With notation as above, we have:
    	\begin{enumerate}
        		\item[(i)] Let $\phi \in \pi_w^{N_w}$ be a simultaneous eigenvector for all $u^{\GL}_{w, D_w(j)}$-operators. If $\phi$ is not $P_w$-ordinary, then $F_\phi(1) = 0$.
		
        		\item[(ii)] Let $\tau_w \hookrightarrow \sigma_w$ be a smooth irreducible subrepresentation over $L_w(\OO_w)$. Given $0 \neq \alpha \in \tau_w$, there exists some (necessarily unique) $P_w$-ordinary $\phi_{\alpha} \in \pi_w^{N_w}$ such that $F_{\alpha}(1) = \alpha$, where $F_\alpha = F_{\phi_\alpha}$.
				
		Furthermore, for all $r \gg 0$ such that $\tau_w$ factors through $L_w(\OO_w/\p_w^r\OO_w)$, then $\phi_\alpha \in \pi_w^{I_{w, r}}$ and the support of $F_{\alpha}$ contains $P_w I_{w,r}$.
		
		Lastly, the map $\alpha \mapsto \phi_{\alpha}$ yields an embedding 
        		\[
            		\tau_w \hookrightarrow \pi_{w}^{(\Pword, r)}
        		\]
		of $L_w(\OO_w)$-representations.
    	\end{enumerate}
\end{corollary}

\begin{proof}
	As in the proof above, we omit the subscript $w$ from our notation.
	
	For part (i), pick a simultaneous eigenvector $\phi \in \pi^N_{\inv}$ for the $u^{\GL}_{D(j)}$-operators that is not $P$-ordinary. Then, as in the proof above, the composition $\pi^N_{\inv} \xrightarrow{\sim} \pi_P \to \sigma \delta_P^{1/2}$ sends $\phi$ to $F_\phi(1)$. By equivariance of the action of the $u^{\GL}_{D(j)}$-operators on both sides, we must have $F_\phi(1) = 0$. This prove part (i).
	
	For part (ii), the first statement is simply an application of the surjectivity of the map in \eqref{eq:iso pi Pord sigma} to any irreducible subrepresentation $\tau$ of $\sigma|_{L(\OO)}$. The second statement follows from $L(\OO_w)$-equivariance of \eqref{eq:iso pi Pord sigma} and the fact that
	\[
		F_\alpha(pg) = \sigma(p)\delta^{1/2}(p) \alpha,
	\]
	for all $p \in P$ and $g \in I_r$. The third statement is obvious.
\end{proof}

\begin{remark} \label{rmk:covers of types to P-Iwahori}
    The content of Corollary \ref{cor:Pord vectors of type tau} (ii) shows that, for $r \gg 0$, there is a cover of $\tau_w$ from $L_w$ to $I_{w,r}^0$, in the sense of \cite{BusKut98, BusKut99}, in $\pi_w^{(\Pword, r)}[\tau_w]$.
\end{remark}

Recall that in Section \ref{subsubsec:SZ types}, we fixed an $L(\OO_w)$-representation $\tau_w$ to each such $L(\KK_w)$-representation $\sigma_w$: its (fixed choice of) SZ-type. We often refer to $\tau_w$ as the (fixed choice of) SZ-type of $\pi_w$. Let $\tau$ be the representation of $L_P(\ZZ_p)$ corresponding to $\otimes_{w \in \Sigma_p} \tau_w$ under the natural identification $L_P = \prod_{w \in \Sigma p} L_w$ induced by \eqref{eq:facto G(Qp)}. We similarly refer to $\tau$ as the (fixed choice of) SZ-type of $\pi_p$.

\begin{theorem} \label{thm:Pord type tau structure thm}
    Let $\pi$ be a holomorphic $P$-ordinary representation as above such that its weight $\kappa$ satisfies Inequality \eqref{eq:ineq kappa sigma}. Let $\tau$ be the SZ-type of $\pi_p$. Then,
    \[
        \hom_{L_P(\ZZ_p)}
        (
            \tau, 
            \pi_p^{(\Pord, r)}
        )
    \]
    is 1-dimensional for all $r \gg 0$. In other words, $\pi$ is of $P$-WLT $(\kappa, K_r, \tau)$ for all $r \gg 0$, the space $\pi_{p}^{(\Pord,\tau)} := \pi_{p}^{(\Pord, r)}[\tau]$ of $P$-ordinary vectors of type $\tau$ is independent of $r \gg 0$ and
    \[
        \dim 
        \left(
            \pi_p^{(\Pord, \tau)}
        \right) 
            = 
        \dim \tau.
    \]
\end{theorem}

\begin{proof}
    Fix $w \in \Sigma_p$ and consider $\pi_w^{(\Pword,r)} = e_w \pi_w^{I_{w,r}}$ for $r \gg 0$. By Corollary \ref{cor:Pord vectors of type tau} (ii), there is a natural isomorphism
    \[
        \hom_{L_w(\OO_w)}(
            \uptau_w, 
            \sigma_w
        ) 
            = 
        \hom_{L_w(\OO_w)}(
            \uptau_w, 
            \varinjlim \limits_r \pi_{w}^{(\Pword,r)}[\uptau_w]
        ) \ ,
    \]
    where $\uptau_w$ is any smooth irreducible representation of $L_w(\OO_w)$. The result follows by applying the above to $\uptau_w = \tau_w$. 
\end{proof}


\section{Explicit local Siegel-Weil sections} \label{sec:explicit local SW sections}
The goal of this section is to construct a Siegel-Weil section, hence an Eisenstein series, associated to the $P$-weight-level-type $(\kappa, K_r, \tau)$ of a fixed $P$-ordinary cuspidal automorphic representation $\pi$ of $G = G_1$.

\subsection{Choices at places above $p$.} \label{subsec:Local SW section at p}
For each places $w \in \Sigma_p$ of $\KK$, fix an identification $\KK_w = \KK_{\overline{w}}$. The isomorphism \eqref{eq:prod G over Zp} for $G_4$ identifies $P_\sgl(\QQ_p)$ with $\QQ_p^\times \times \prod_{w \in \Sigma_p} P_n(\KK_w)$, where $P_n \subset \GL_{\KK}(W)$ is the parabolic subgroup stabilizing $V^d$.

Let $\chi_p = \otimes_{w \mid p} \chi_w$ and, given $s \in \CC$, view $\chi_p \cdot \absv{-}_p^{-s}$ as a character of $P_\sgl(\QQ_p)$. One readily checks that its restriction to $\prod_{w \in \Sigma_p} P_n(\KK_w)$ corresponds to $\prod_{w \in \Sigma_p} \psi_{w,s}$ where
\[
    \psi_{w,s}
    \left( 
        \begin{pmatrix}
            A & B \\
            0 & D
        \end{pmatrix}
    \right)
        =
    \chi_w(\det D) \chi_{\ol{w}}(\det A^{-1}) \cdot \absv{\det A^{-1}D }_w^{-s},
\]
is a character of $P_n(\KK_w)$ and the above writes elements of $P_n$ according to the direct sum decomposition $W = V_d \oplus V^d$.

Let $W_w = W \otimes_{\KK} \KK_w$ and choose any $f_{w,s} \in \ind{P_n(\KK_w)}{\GL_{\KK_w}(W_w)} \psi_{w,s}$, for each $w \in \Sigma$. Then, it is clear that the section
\begin{equation} \label{eq:def SW f p}
    f_p(g) = f_{p, \chi, s}(g) := 
        \absv{\nu}_p^{(s + \frac{n}{2})\frac{n}{2}} 
        \prod_{w \in \Sigma_p} f_{w,s}(g_w) , \;\;\ g = (\nu, (g_w)_w) \in G(\QQ_p),
\end{equation}
is in $I_p(\chi_p, s)$.

\begin{remark} \label{rmk:f w s from Schwartz functions}
    The strategy below is to construct such $f_{w,s} = f_{w,s}^{\Phi_w}$, and hence $f_p = f_{p, \chi, s}$, from a specific Schwartz function $\Phi_w = \Phi_w^{\tau_w}$ that depends on the type $\tau_w$ (and $\chi_w$, $\chi_{\ol{w}}$), see \eqref{eq:def f phi w}. 
    
    This approach is already used in \cite[Section 2.2.8]{Eis15} and \cite[Section 4.3.1]{EHLS}. In fact, our argument owes a great deal to their work and the details they carefully provide. The novelty here is that we associate Schwartz functions to any given smooth finite dimensional representation (and not only the 1-dimensional characters).
\end{remark}

\subsubsection{Locally Constant Matrix Coefficients.} \label{subsubsec:Locally constant matrix coeff}
In what follows, we use the notation of Section \ref{subsubsec:para subgp of G over Zp} without comments. For $j=1, \ldots, s_w$, let $\GGcal_{w,j} = \GL_{n_{w,j}}(\OO_w)$. Considering the decomposition $L_w = \prod_{j=1}^{s_w} \GGcal_{w,j}$, there exists some smooth (finite-dimensional) irreducible representation $\tau_{w,j}$ of $\GGcal_{w,j}$, for each $1 \leq j \leq s_w$, such that $\tau_w = \otimes_{j=1}^{s_w} \tau_{w,j}$. Similarly, we have $\sigma_w = \otimes_{j=1}^{s_w} \sigma_{w,j}$, where $\sigma_{w,j}$ is an admissible irreducible representation of $\GL_{n_{w,j}}(\KK_w)$. We assume that $r$ is large enough so that $\tau_{w,j}$ factors through $\GL_{n_{w,j}}(\OO_w/\p_w^r\OO_w)$. 

As mentioned in Section \ref{subsubsec:SZ types}, there exists a unique embedding $\alpha_w : \tau_w \to \sigma_w$ over $L(\OO_w)$, up to scaling. For each $j = 1, \ldots, s_w$, fix an embedding $\alpha_{w,j} : \tau_{w,j} \to \sigma_{w,j}$ over $\GGcal_{w,j}$ (unique up to scaling) such that $\alpha_w = \otimes_{j=1}^{s_w} \alpha_{w,j}$.

Let $\alpha_{a_w} : \tau_{a_w} \to \sigma_{a_w}$ and $\alpha_{b_w} : \tau_{b_w} \to \sigma_{b_w}$ be the corresponding embeddings over $L_{a_w} = \prod_{j=1}^{t_w} \GGcal_{w,j}$ and $L_{b_w} = \prod_{j=t_w+1}^{s_w} \GGcal_{w,j}$ respectively, where
\begin{align*}
    \tau_{a_w} = 
        \boxtimes_{j=1}^{t_w}
            \tau_{w,j}, \ \ \ \ &\ \ \ \ \ \
    \tau_{b_w} = 
        \boxtimes_{j=t_w+1}^{s_w}
            \tau_{w,j}, \\
    \sigma_{a_w} = 
        \boxtimes_{j=1}^{t_w}
            \sigma_{w,j},  \ \ \ \ &\ \ \ \ \ \
    \sigma_{b_w} = 
        \boxtimes_{j=t_w+1}^{s_w}
            \sigma_{w,j}.
\end{align*}

Since $\sigma_{w,j}$ is admissible, we also have an embedding $\alpha^\vee_{w,j} : \tau^\vee_{w,j} \to \sigma^\vee_{w,j}$ of $\GGcal_{w,j}$-representations, unique up to scaling. We identify the natural contragredient pairing on $\tau_{w,j} \times \tau^\vee_{w,j}$ with the restriction of $\brkt{\cdot}{\cdot}_{\sigma_{w,j}}$ via their fixed embedding in $\sigma_{w,j} \times \sigma^\vee_{w,j}$. 

For each $j = 1, \ldots, s_w$, fix a vector $\phi_{w,j}$ in the image of $\alpha_{w,j}$ and consider
\begin{equation} \label{eq:def phi a w 0 and phi b w 0}
    \phi_{a_w}^0 := 
        \bigotimes \limits_{j=1}^{t_w}
            \phi_{w,j}
            \ \ \ \ \ \ \text{ and } \ \ \ \ \ \
    \phi_{b_w}^0 := 
        \bigotimes \limits_{j=t_w+1}^{s_w}
            \phi_{w,j},
\end{equation}
vectors in the image of $\alpha_{a_w}$ and $\alpha_{b_w}$ respectively.

Similarly, fix a vector $\phi^\vee_{w,j} \in \sigma^\vee_{w,j}$ in the image of $\alpha^\vee_{w,j}$ such that $\brkt{\phi_{w,j}}{\phi^\vee_{w,j}}_{\sigma_{w,j}} = 1$ and define
\begin{equation} \label{eq:def phi a w vee 0 and phi b w vee 0}
    \phi^{\vee,0}_{a_w} := 
        \bigotimes \limits_{j=1}^{t_w}
            \phi^\vee_{w,j}
            \ \ \ ; \ \ \
    \phi^{\vee,0}_{b_w} := 
        \bigotimes \limits_{j=t_w+1}^{s_w}
            \phi^\vee_{w,j}.
\end{equation}

\begin{remark} \label{rmk:twists of local vectors in local types}
    In Section \ref{sec:Pord Eisenstein measure}, given local representations $\tau_{w,j}$ and $\sigma_{w,j}$ as above, we work with such local vectors with respect to $\tau_{w,j} \otimes \psi_{w,j}$ and $\sigma_{w,j} \otimes \psi_{w,j}$, where $\psi_{w,j}$ is a finite-order character of $\GGcal_{w,j}$ (viewing $\tau_{w,j}$ as fixed and $\psi_{w,j}$ as varying). We always assume that the corresponding test vector in the image of $\alpha_{w,j} \otimes \mathrm{id}$ is $\phi_{w,j} \otimes 1$, i.e. the ``same'' local vector. Similarly, the corresponding choice of local vector in the image of $\alpha_{w,j}^\vee \otimes \mathrm{id}$ is $\phi_{w,j}^\vee \otimes 1$. See Remark \ref{rmk:SZ types of twists and contragredient}.
\end{remark}

Let $\chi_{w,1} := \chi_w$ and $\chi_{w,2} := \chi_{\ol{w}}^{-1}$. Increasing the level $r$ of the SZ-types $\tau$ and $\tau^\vee$ at $p$ if necessary, we assume that the following inequality holds :
\begin{equation} \label{eq:large enough r}
	r \geq 
	\max
	(
		1, 
		\ord_w(\cond(\chi_{w,1})) , 
		\ord_w(\cond(\chi_{w,2}))
	),
\end{equation}
for each $w \in \Sigma_p$. In what follows, we consider $\chi_{w,1}$ and $\chi_{w,2}$ as characters of general linear groups of any rank via composition with the determinant without comment.

Let $\mu'_{w,j} : K_{w,j} \to \CC$ be the matrix coefficient defined as
\[
    \mu'_{w,j}(X) = 
    \begin{cases}
        \langle 
            \phi_{w,j},
            \tau^\vee_{w,j}(X)
            \phi^\vee_{w,j} 
        \rangle_{\sigma_{w,j}}, & 
        \text{if $j=1, \ldots, t_w$}, \\
        \langle 
            \tau_{w,j}(X)
            \phi_{w,j},
            \phi^\vee_{w,j} 
        \rangle_{\sigma_{w,j}}, & 
        \text{if $j=t_w+1, \ldots, s_w$}.
    \end{cases}
\]

\begin{remark} \label{rmk:dependence of matrix coefficients on local vectors}
    We do not make the choice of $\phi_{w,j}$ and $\phi_{w,j}^\vee$ (see \eqref{eq:def phi a w 0 and phi b w 0} and \eqref{eq:def phi a w vee 0 and phi b w vee 0}) explicit in our notation for $\mu_{w,j}'$. See Remark \ref{rmk:psi w locally constant} below for further details.
\end{remark}

The products $\mu'_{a_w} = \bigotimes_{j=1}^{t_w} \mu'_{w,j}$ and $\mu'_{b_w} = \bigotimes_{j=t_w+1}^{s_w} \mu'_{w,j}$ on $K_{a_w}$ and $K_{b_w}$, respectively, are the matrix coefficients
\[
    \mu'_{a_w}(X) = 
    (
        \phi_{a_w}^0, 
        \tau^\vee_{a_w}(X) 
        \phi_{a_w}^{\vee, 0} 
    )_{a_w}
        \ \ \ ; \ \ \
    \mu'_{b_w}(X) = 
    ( 
        \tau_{b_w}(X)
        \phi_{b_w}^0, 
        \phi_{b_w}^{\vee, 0}
    )_{b_w}
\]
of $\tau^\vee_{a_w}$ and $\tau_{b_w}$ respectively. 

We now consider $\mu'_{a_w}$ as a locally constant function on $M_{a_w}(\KK_w)$ supported on $\X_w^{(1)} := \tp{I}_{a_w, r}^0 I_{a_w, r}^0$. More precisely, one readily verifies that given $X \in \X_w^{(1)}$ and any $\tp{\gamma}_1, \gamma_2 \in I_{a_w, r}^0$ such that $X = \gamma_1\gamma_2$, then
\begin{equation} \label{eq:def extn mu aw}
    \mu'_{a_w}(X) := 
    ( 
        \tau_{a_w}(\gamma_1^{-1})
        \phi_{a_w}^0,
        \tau^\vee_{a_w}(\gamma_2)
        \phi_{a_w}^{\vee, 0} 
    )_{a_w}
\end{equation}
is well-defined. Indeed, given $\tp{\gamma}_1', \gamma_2' \in I^0_{a_w, r}$ such that $X = \gamma_1\gamma_2 = \gamma_1' \gamma_2'$, we have
\begin{align*}
    ( 
        \tau_{a_w}(\gamma_1^{-1})
        \phi_{a_w}^0,
        \tau^\vee_{a_w}(\gamma_2)
        \phi_{a_w}^{\vee, 0}
    )_{a_w}
        &=
    ( 
        \tau_{a_w}(\gamma_2 (\gamma_2')^{-1})
        \tau_{a_w}((\gamma_1')^{-1})
        \phi_{a_w}^0,
        \tau^\vee_{a_w}(\gamma_2)
        \phi_{a_w}^{\vee, 0}
    )_{a_w} 
        \\ &=
    (
        \tau_{a_w}((\gamma_1')^{-1})
        \phi_{a_w}^0,
        \tau^\vee_{a_w}(\gamma_2' \gamma_2^{-1})
        \tau^\vee_{a_w}(\gamma_2)
        \phi_{a_w}^{\vee, 0}
    )_{a_w} 
        \\ &=
    (
        \tau_{a_w}((\gamma_1')^{-1})
        \phi_{a_w}^0,
        \tau^\vee_{a_w}(\gamma_2')
        \phi_{a_w}^{\vee, 0} 
    )_{a_w} 
\end{align*}
where the second equality holds as $\gamma_1^{-1} \gamma_1' = \gamma_2 (\gamma_2')^{-1}$ mod $\p_w^r$ lies in $L_{a_w}(\OO_w/\p_w^r\OO_w)$.

Similarly, we extend $\mu'_{b_w}$ to a locally constant function on $M_{b_w}(\KK_w)$ supported on $\X_w^{(4)} := \tp{I}_{b_w, r}^0 I_{b_w, r}^0$ via
\begin{equation} \label{eq:def extn mu bw}
    \mu'_{b_w}(X) := 
    ( 
        \tau_{b_w}(\gamma_2)
        \phi_{b_w}^0,
        \tau^\vee_{b_w}(\gamma_1^{-1})
        \phi_{b_w}^{\vee, 0} 
    )_{b_w},
\end{equation}
where $X \in \X_w^{(4)}$ and $\tp{\gamma}_1, \gamma_2 \in I_{b_w, r}^0$ are any elements such that $X = \gamma_1\gamma_2$.

Let $\mu_{a_w}(A) := \chi_{w,2}^{-1}\mu'_{a_w}$ and $\mu_{b_w} := \chi_{w,1}\mu'_{b_w}$. Let $\X_w \subset M_n(\OO_w)$ be the set of matrices 
$
    \begin{pmatrix}
        A & B \\
        C & D
    \end{pmatrix}
$
such that $A \in \X_w^{(1)}$, $B \in M_{a_w \times b_w}(\OO_w)$, $C \in M_{b_w \times a_w}(\OO_w)$ and $D \in \X_w^{(4)}$. 

We define a locally constant function $\mu_w$ on $M_{n}(\KK_w)$ supported on $\X$ via
\begin{equation} \label{eq:def ext mu w}
    \mu_w\left(
        \begin{pmatrix}
            A & B \\
            C & D
        \end{pmatrix}
    \right)
    = \mu_{a_w}(A)\mu_{b_w}(D) \ ,
\end{equation}
for all 
$
    \begin{pmatrix}
        A & B \\
        C & D
    \end{pmatrix}
    \in \X_w
$.

Observe that the set $\X_w$ contains the group $\GG_w = \GG_w(r) \subset \GL_n(\OO_w)$ consisting of matrices whose terms below the $(n_{w,j} \times n_{w,j})$-blocks along the diagonal are in $\p_w^r$ and such that the upper right $(a_w \times b_w)$-block is also in $\p_w^r$. Let $\GG_{l,w} = \GG_{l,w}(r)$ (resp. $\GG_{u,w} = \GG_{u,w}(r)$) denote the intersection $\GG \cap P_{a_w, b_w}^{u, \opp}$ (resp. $\GG \cap P_{a_w, b_w}^{u}$).

We have a natural Iwahori factorization $\GG_w = \GG_l (I^0_{a_w,r} \times I^0_{b_w,r}) \GG_u$. By abuse of notation, given $B \in \p_w^r M_{a_w \times b_w}(\OO_w)$ or $C \in \p_w^r M_{b_w \times a_w}(\OO_w)$, we sometimes write $B \in \mathfrak{G}_{u,w}$ or $C \in \mathfrak{G}_{l,w}$ when we mean
\[
	\begin{pmatrix}
		1 & B \\
		0 & 1
	\end{pmatrix} \in \mathfrak{G}_{u,w} \ \ \ \ \ \text{or} \ \ \ \ \ 
	\begin{pmatrix}
		1 & 0 \\
		C & 1
	\end{pmatrix} \in \mathfrak{G}_{l,w} \ .
\]

\subsubsection{Choice of Schwartz functions.} \label{subsubsec:Choice of Schwartz functions}
Let $\Phi_{1,w}: M_n(\KK_w) \to \CC$ be the locally constant function supported on $\GG_w$ such that 
\begin{equation} \label{eq:def Phi 1 w}
    \Phi_{1,w}(X) = 
    \mu_w(X)
\end{equation}
for all $X \in \GG_w$. Furthermore, define the locally constant functions
\begin{equation} \label{eq:def nu w and phi nu w}
    \nu_{\bullet}(z) = 
        \chi_{w,1}^{-1} \chi_{w,2} 
        \mu_{\bullet}(z)
    \ \ \ ; \ \ \
    \phi_{\nu_{\bullet}}(z) = 
        \nu_{\bullet}(-z) \ , 
\end{equation}
where $\bullet$ denotes $a_w$, $b_w$ or $w$, and $z$ is in the appropriate domain.

Let $\Phi_{2,w} : M_n(\QQ_p) \to \CC$ be 
\begin{equation} \label{eq:def Phi 2 w}
	\Phi_{2,w}(x) = (\nu_w)^\wedge(x) = \int_{M_n(\KK_w)} \phi_{\nu_w}(y) e_w(\tr(yx)) dy
\end{equation}

\begin{remark} \label{rmk:telescoping product}
    The definition of $\mu_w$ and its twist $\nu_w$ on $\X_w$ allows us to generalize the function denoted $\phi_{\nu_v}$ in \cite[Section 4.3.1]{EHLS}. In \emph{loc. cit.}, the SZ-types are all characters, in which case $\tau_\bullet$ is equal to $\mu'_\bullet$ (and there is no need to talk about types). The ``telescoping product'' in the definition of $\phi_{\nu_v}$ is simply a formula that expresses the extension of these characters to $I_{\bullet}^0$ and $\tp{I}_{\bullet}^0$ simultaneously. Our alternative is to use extensions of (matrix coefficients of) SZ-types such as in Equations \eqref{eq:def extn mu aw},  \eqref{eq:def extn mu bw} and \eqref{eq:def ext mu w}.
\end{remark}

\begin{remark} \label{rmk:Fourier transform conv for Phi 2 w}
	This Fourier transform in the definition of $\Phi_{2,w}$ is slightly different than the one in \cite[Section 2.2.8]{Eis15} and \cite[Section 4.3.1]{EHLS}. It is the same as the one involved in the Godement-Jacquet functional equation \cite{Jac79}.
\end{remark}

\begin{lemma} \label{lma:Phi 2 w support}
    Given 
    $X = 
        \begin{pmatrix} 
            A & B \\ 
            C & D 
        \end{pmatrix}$ 
    with $A \in M_{a_w \times a_w}(\KK_w)$, $B, \tp{C} \in M_{a_w \times b_w}(\KK_w)$ and $D \in M_{b_w \times b_w}(\KK_w)$, one can write
    \[
	\Phi_{2,w}(X) = 
            \Phi_w^{(1)}(A)
            \Phi_w^{(2)}(B)
            \Phi_w^{(3)}(C)
            \Phi_w^{(4)}(D)
    \]
    with
    \begin{align*}
	\Phi_w^{(2)} = 
            \Char_{M_{a_w \times b_w}(\OO_w)},
            &\hspace*{1cm} 
        \Phi_w^{(3)} = 
            \Char_{M_{b_w \times a_w}(\OO_w)}, \\
        \supp(\Phi_w^{(1)}) \subset 
            \p_w^{-r}M_{a_w \times a_w}(\OO_w), 
            &\hspace*{1cm} 
        \supp(\Phi_w^{(4)}) \subset 
            \p_w^{-r}M_{b_w \times b_w}(\OO_w),
    \end{align*}
    where $r$ is as in Inequality \eqref{eq:large enough r}.
\end{lemma}

\begin{proof}
    The definitions of $\phi_{\nu_{a_w}}$, $\phi_{\nu_{b_w}}$ and $\phi_{\nu_w}$ immediately imply
    \begin{align*}
        \Phi_{2,w}(X) 
        &= 
        \int_{\X_w} 
            \phi_{\nu_w}
            \left(
                \begin{pmatrix}
			     \alpha & \beta \\
			     \gamma & \delta
            \end{pmatrix}
            \right)
            e_w(
                \tr(
                    \alpha A + \beta B + \gamma C + \delta D
                )
            )
        d\alpha d\beta d\gamma d\delta \\
        &= 
        \int_{\X_w^{(1)}}
		\phi_{\nu_{a_w}}
            \left(
                \alpha
            \right)
            e_w(\tr(\alpha A))
        d\alpha 
        \int_{\X_w^{(4)}}
            \phi_{\nu_{b_w}}
            (
                \delta
            )
            e_w(\tr(\delta D))
        d\delta \\
        &\times 
        \Char_{M_{a_w \times b_w}(\OO_w)}(B) \Char_{M_{b_w \times a_w}(\OO_w)}(C) \\ 
    \end{align*}
	
    Then, we may conclude as in the proof of \cite[Lemma 4.3.2 (ii)]{EHLS} by observing
    \begin{align*}
	&\Phi_w^{(1)}(A) 
        := 
        \int_{\X_w^{(1)}}
		\phi_{\nu_{a_w}}
            \left(
                \alpha
            \right)
		e_w(\tr(\alpha A))
	d\alpha \\
	&= 
        \vol(\p_w^rM_{a_w}(\OO_w))
	\sum_{
            \alpha \in \X_w^{(1)} \text{ mod } \p_w^r
        }
    	\phi_{\nu_{a_w}}
                \left(
                    \alpha
                \right)
    	e_w(\tr{\alpha A}) 
    	\Char_{\p_w^{-r}M_{a_w}(\OO_w)}(A) \ ,
    \end{align*}
    and
    \begin{align*}
	&\Phi_w^{(4)}(D) 
        := 
        \int_{\X_w^{(4)}}
		\phi_{\nu_{b_w}}
            \left(
                \delta
            \right)
		e_w(\tr(\delta D))
	d\delta \\
	&= 
        \vol(\p_w^r M_{b_w}(\OO_w))
	\sum_{
            \delta \in \X_w^{(4)} \text{ mod } p^r
        }
    	\phi_{\nu_{b_w}}
            \left(
                \delta
            \right)
    	e_w(\tr{\delta D}) 
	   \Char_{\p_w^{-r}M_{b_w}(\OO_w)}(D) \ .
    \end{align*}
\end{proof}

Define the Schwartz function $\Phi_w : M_{n \times 2n}(\QQ_p) \to \CC$ as
\begin{equation} \label{eq:def Schwartz Phi w}
	\Phi_w(X) = \Phi_w(X_1, X_2) = \frac{\dim \tau_w}{\vol(\GG_w)} \Phi_{1,w}(-X_1) \Phi_{2,w}(X_2) \ .
\end{equation}

\begin{remark} \label{rmk:mu tau nu tau and Phi tau}
    In this section, the local type $\tau_w$ is fixed, hence we do not include it in our notation. However, in Section \ref{sec:Pord Eisenstein measure}, the type varies via character twists. We write $\mu_w^{\tau_w}$, $\nu_w^{\tau_w}$, $\Phi_w^{\tau_w}$ and so on if we wish to emphasize the role of $\tau_w$.
\end{remark}

\subsubsection{Construction of $f_{w,s}$ for $w \in \Sigma_p$} \label{subsubsec:construction of f w s for w in Sigma p}
For each $w \in \Sigma_p$, write $V_w = V \otimes_{\KK} \KK_w$ and use similar notation for $V_{d, w}$ and $V^d_w$. Consider the decomposition
\[
    \hom_{\KK_w}(V_w, W_w) = \hom_{\KK_w}(V_w, V_{w,d}) \oplus \hom_{\KK_w}(V_w, V_w^d), \ \ \ X = (X_1, X_2) 
\]
and its subspace
\[
    \mathbf{X} 
        := 
    \{
        X \in \hom_{\KK_w}(V_w, W_w) \mid X(V_w) = V_w^d
    \}
        =
    \{
        (0,X) \mid X : V_w \xrightarrow{\sim} V_w^d
    \}.
\]

In fact, any $X \in \mathbf{X}$ can be viewed as an automorphism of $V_w$ (by composing with the identification of $V^d$ with $V$) and hence, we identify $\mathbf{X}$ with $\GL_{\KK_w}(V_w)$. Let $d^\times X$ be the Haar measure on the latter.

Let $\PP_1 = (\KK, c, \OO, \VV_1, 2\pi\brktdotdot_1, h_1)$ denote the PEL datum associated to the unitary group $G = G_1 = \GU(V)$. We write the factorization of the $\ZZ_p$-lattice $\VV_1 \otimes \ZZ_p$ introduced in Section \ref{subsubsec:comp to gen linear groups} as $\prod_{w \mid p} \VV_{1, w}$.

Recall that we fixed an $\OO_w$-basis of $\VV_{1,w}$ to obtain the identification \eqref{eq:GL(Lw pm) basis}. This provides a $\KK_w$-basis of $V_w = \VV_{w,1} \otimes \QQ$. Naturally, it also induces $\KK_w$-bases for $V_{d, w}$, $V^d_w$ and $W_w = V_{d, w} \oplus V^d_w$ as well.

The above yields identifications 
\begin{align*}
    \isom(V_w^d, V_w) &\xrightarrow{\sim} \isom(V_{w,d}, V_w), \\
    \GL_{\KK_w}(V_w) &\xrightarrow{\sim} \GL_n(\KK_w), \\
    \GL_{\KK_w}(W_w) &\xrightarrow{\sim} \GL_{2n}(\KK_w), \\
    \hom_{\KK_w}(V_w, W_w) &\xrightarrow{\sim} M_{n \times 2n}(\QQ_p),
\end{align*}
and between $P_n(\KK_w)$ and the subgroup of $\GL_{2n}(\KK_w)$ consisting of upper-triangular $n \times n$-block matrices. 

Therefore, we now view the Schwartz function $\Phi_w : M_{n \times 2n}(\QQ_p) \to \CC$ constructed above as a function on $\hom_{\KK_w}(V_w, W_w)$. We define $f_{w,s} = f_{w,s}^{\Phi_w} = f^{\Phi_w}$, an element of $\ind{P_n(\KK_w)}{\GL_{2n}(\KK_w)} \psi_{w,s}$, as
\begin{equation} \label{eq:def f phi w}
    f^{\Phi_w}(g) = 
        \chi_{2,w}(g)
        \absv{\det g}_w^{\frac{n}{2} + s}
        \int_{\mathbf{X}}
            \Phi_w(Xg)
            \chi_{w,1}^{-1}
            \chi_{w,2}(X)
            |\det X|_w^{n+2s}
        d^\times X
    \ ,    
\end{equation}
as in \cite[Equation (55)]{EHLS}. To emphasize the role of $\chi_p$ and $\tau$ in the construction of the local Siegel-Weil section $f_p = f_{p, \chi, s}$ via \eqref{eq:def SW f p} obtained from $f^{\Phi_w}$ in \eqref{eq:def f phi w}, for each $w \in \Sigma_p$, we sometimes denote it by
\begin{equation} \label{eq:def SW f p tau chi p}
    f_p(\bullet) = f_p(\bullet; \tau, \chi_p, s).
\end{equation}

\begin{remark} \label{rmk:conductor tau psi}
    For $\tau$ fixed as above and some finite-order character $\psi$ of $L_P(\ZZ_p)$, the construction above works just as well after replacing $\tau$ by $\tau \otimes \psi$. However, one might have to increase the level $r$ in \eqref{eq:large enough r} depending on the conductor of $\psi$. This does not introduce any complication as the strategy above applies for all smooth irreducible representation of $L_P(\ZZ_p)$ whose conductor is sufficiently large.
\end{remark}

\begin{remark} \label{rmk:psi w locally constant}
    In Section \ref{sec:Pord Eisenstein measure}, we consider the section $f_p(\bullet; \tau \otimes \psi, \chi_p, s)$ as $\tau$ remains fixed and $\psi = \otimes \psi_w$ varies over all finite-order characters of $L_P(\ZZ_p)$. Note that this section is defined with respect to the choice of local vectors for $\tau \otimes \psi$ instead of $\tau$, see \eqref{eq:def phi a w 0 and phi b w 0} and \eqref{eq:def phi a w vee 0 and phi b w vee 0}.
    
    However, we do not include this dependence in our notation because the choice of local vectors $\phi_{w,j} = \phi_{w,j} \otimes 1$ (resp. $\phi_{w,j}^\vee = \phi_{w,j}^\vee \otimes 1$), as $w \in \Sigma_p$ and $1 \leq j \leq s_w$ vary, is independent of the twisting character $\psi$. See Remarks \ref{rmk:SZ types of twists and contragredient} and \ref{rmk:twists of local vectors in local types}. 
\end{remark}

\subsection{Choices at places above $\infty$.} \label{subsec:Local SW section at oo}
First consider $G_4^* = R_{\KK/\QQ} \GU^+(W, \brktdotdot)$, where $\GU^+(W, \brktdotdot_W)$ is the full unitary group associated to the $2n$-dimensional Hermitian vector space $(W, \brktdotdot_W) = (V_4, \brktdotdot_4)$ from Section \ref{subsec:Sgl Eis series}. We have 
\[
    G_4^*(\RR) 
        = 
    \prod_{\sigma \in \Sigma}
        G_\sigma,
\]
where $G_\sigma = \GU^+(W)_{\KK_\sigma} \simeq \GU^+(n,n)$. Here, we implicitly identify $\sigma \in \Sigma$ with its restriction in $\Sigma_{\KK^+} = \hom(\KK^+, \RR)$. Note that $G_4(\RR)$ consists of the subgroup of elements $(g_\sigma)_{\sigma \in \Sigma}$ for which the similitude factors $\nu_4(g_\sigma)$ are independent of $\sigma \in \Sigma$.

We view the map $h = h_4$ introduced in Section \ref{subsec:unitary groups} associated to $G_4$ as a homomorphism
\[
    h_4 
        = 
    \prod_{\sigma \in \Sigma} h_\sigma
        : 
    R_{\CC/\RR}(\Gm_{/\CC}) 
        \to 
    G^*_{4,\RR}
\]
whose image is contained in $G_{4,\RR}$. 

Write $\g_4 = \Lie(G_4(\RR))_\CC = \Lie(G_4^*(\RR))_\CC = \oplus_\sigma \g_\sigma$, where $\g_\sigma = \Lie(G_\sigma)$. Let $U_{4,\infty} = C_4(\RR) \subset G(\RR)$ be the stabilizer of $h_4$ via conjugation, as in Section \ref{subsec:structure of G over C}. For each $\sigma \in \Sigma_{\KK^+}$, let $U_\sigma = U_{4,\infty} \cap G_\sigma$ and let $K_\sigma^\circ \subset U_\sigma$ be its maximal compact subgroup. One readily checks that $K^\circ_\sigma$ is isomorphic to the product of compact unitary groups $\U(n) \times \U(n)$.

The Harish-Chandra decomposition for $\g_\sigma$ is
\[
    \g_\sigma = \p_\sigma^- \oplus \k_\sigma \oplus \p_\sigma^+,
\]
where $\p_{\sigma}^\pm$ is the $(\pm 1)$-eigenspace of $\ad h_\sigma(\sqrt{-1})$ on $\g_\sigma$ and $\k_\sigma$ is the $0$-eigenspace. In particular, $\k_\sigma = \Lie(U_\sigma) = \mathfrak{z}_\sigma \oplus \Lie(K_\sigma^\circ)$, where $\mathfrak{z}_\sigma$ is the $\RR$-split center of $\g_\sigma$.

As in the previous section, by fixing a basis of $\VV_1$, we naturally obtain bases for $V_d$ and $V^d$ (via their identification with $V = \VV_1 \otimes \RR$) and $W = V_d \oplus V^d$. We use these to view $G_\sigma$ as a subgroup of $\GL_{2n}(\CC)$ and write 
$ 
    g_\sigma 
        = 
    \begin{pmatrix}
        a_\sigma & b_\sigma \\
        c_\sigma & d_\sigma
    \end{pmatrix}
$
where $a_\sigma$, $b_\sigma$, $c_\sigma$ and $d_\sigma$ are all $n \times n$-matrices. We always use this convention of symbols without comments. Furthermore, this choice of basis induces an identification between $\p_\sigma^+ = \p_{4, \sigma}^+$ and $M_n(\CC)$.

One readily checks that the $G^*(\RR)$-conjugacy class of $h$ is again equal to the $G(\RR)$-conjugacy class $X$ of $h$. Therefore, $X = \prod_{\sigma \in \Sigma} X_\sigma$, where $X_\sigma$ is the $G_\sigma$-conjugacy class of $h_\sigma$. Let $X_\sigma^+ \subset X_\sigma$ be the connected component containing $h_\sigma$. 

It is well-known that the space $X^+_\sigma$ is holomorphically isomorphic to a tube domain in $\p_\sigma^+ \simeq M_n(\CC)$, see \cite[(5.3.2)]{Har86}, \cite[Section 2.1]{Eis15} or \cite[Section 4.4.2]{EHLS}. Namely, let $\gimel_\sigma \in M_n(\CC)$ be a fixed point of $U_\sigma$. Without loss of generality, we may assume that $\gimel_\sigma$ is a diagonal matrix whose entries are trace-zero elements of $\sigma(\KK)$. Then, $X_\sigma^+$ is naturally identified with
\[
    X_{n,n} 
        := 
    \{
        z \in M_n(\CC)
            \mid
        \gimel_\sigma(\tp{\ol{z}} - z) \text{ is positive-definite}
    \}.
\]

The action of $g_\sigma \in G_\sigma$ on $z \in X_{n,n}$ is given by
\[
    g_\sigma(z) = (a_\sigma z + b_\sigma) \cdot (c_\sigma z + d_\sigma)^{-1}.
\]

\subsubsection{Unitary Hecke characters of type $A_0$.} \label{subsubsec:Unitary Hecke char of type A0}
Let $\chi = \otimes_w \chi_w$ be the unitary Hecke character introduced in Section \ref{subsubsec:Induced representations}. Let $\chi_\infty = \otimes_{\sigma \in \Sigma} \chi_\sigma$. We assume that for each $\sigma \in \Sigma$, there exists integer $k_\sigma \in \ZZ_{\geq 0}$ and $\nu_\sigma \in \ZZ$ such that
\begin{equation} \label{eq:unitary Hecke char of type A0 k nu}
    \chi_\infty(z) 
        =
    \prod_{\sigma \in \Sigma}
        z_\sigma^{-(k_\sigma + 2\nu_\sigma)}
        (z_\sigma \ol{z_\sigma})^{\frac{k_\sigma}{2} + \nu_\sigma}
        =
    \prod_{\sigma \in \Sigma}
        \left(
            \frac{
                \absv{z_\sigma}_\sigma
            }{
                z_\sigma
            }
        \right)^{k_\sigma + 2\nu_\sigma}
    ,
\end{equation}
for all $z = (z_\sigma)_\sigma \in \AA_{\KK, \infty}^\times = \prod_{\sigma \in \Sigma} \CC$.

\begin{remark} \label{rmk:comp m a b k nu with EHLS}
    To compare with the notation with \cite[Section 4.4.2]{EHLS}, consider the Hecke character $\chi_\infty(\bullet)|\bullet|_\infty^{-s-\frac{n}{2}}$. Assume there exists some integer $k$ such that $k = k_\sigma$ for all $\sigma \in \Sigma$. In that case, let $s = \frac{k-n}{2}$ so that
    \begin{equation} \label{eq:relation m k nu}
        |z|_\infty^{-\frac{k}{2}}\chi_\infty(z)
            =
        \prod_{\sigma \in \Sigma}
            z_\sigma^{-(k+\nu_\sigma)}
            (\ol{z_\sigma})^{\nu_\sigma},
    \end{equation}
    for all $z = (z_\sigma)_\sigma \in \AA_{\KK, \infty}^\times$. 
    
    For the expression \eqref{eq:relation m k nu} to be in the same form as the character denoted $|\bullet|^m\chi_0$ from \cite[p.72]{EHLS}, there is a lot of freedom on the integers $m$, $a(\chi_\sigma)$ and $b(\chi_\sigma)$ introduced in \emph{loc.cit}. For instance, we can pick $m$ arbitrarily and let $a(\chi_\sigma) = m + k + \nu_\sigma$ and $b(\chi_\sigma) = m - \nu_\sigma$.    
\end{remark}

\begin{remark} \label{rmk k nu vs m a b}
    The relations of the previous remark are the ones unstated in the explanations of \cite[Section 5.3]{EHLS}. We prefer to work with the notation of $k$, $\nu_\sigma$ and a unitary character $\chi$ as it is easier to compare with the computations of \cite{Eis15} and \cite{EisLiu24} and the work of Shimura more generally. However, for applications towards motivic conjectures, the notation with $m$, $a(\chi_\sigma)$ and $b(\chi_\sigma)$ is often more appropriate. 
\end{remark}

\subsubsection{Canonical automorphy factors for $\GU(n,n)$.} \label{subsubsec:canonical automorphy factors for GU n n}
For $\sigma \in \Sigma$, $z \in X_{n,n}$ and $g_\sigma \in G_\sigma$, let
\[
    J_\sigma(g_\sigma, z) 
        = 
    c_\sigma z + d_\sigma
        \ \ \ \text{and} \ \ \
    j_\sigma(g_\sigma, z) 
        =
    \det(J_\sigma(g_\sigma, z)).
\]

Similarly, for $z = (z_\sigma) \in X = \prod_\sigma X_\sigma$ and $g = (g_\sigma) \in G^*(\RR) = \prod_\sigma G_\sigma$, let
\[
    J(g, z) 
        = 
    \prod_\sigma 
        J_\sigma(g_\sigma, z_\sigma)
        \ \ \ \text{and} \ \ \
    J'(g, z)
        = 
    \prod_\sigma 
        J'_\sigma(g_\sigma, z_\sigma).
\]

The functions
\[
    J_\sigma(g_\sigma) = J_\sigma(g_\sigma, \gimel_\sigma) 
        \ \ \ \text{and} \ \ \
    J'_\sigma(g_\sigma) = J'_\sigma(g_\sigma, \gimel_\sigma) 
\]
are $C^\infty$-functions on $G_\sigma$ valued in $\GL_n(\CC)$, and so the functions
\[
    j_\sigma(g_\sigma) = \det(J_\sigma(g_\sigma)) 
        \ \ \ \text{and} \ \ \
    j'_\sigma(g_\sigma) = \det(J'_\sigma(g_\sigma)) 
\]
are $C^\infty$-functions on $G_\sigma$ valued in $\CC^\times$.

Using the integers $k_\sigma$ and $\nu_\sigma$ from above, let
\[
    j_{\chi_\sigma}(g_\sigma, z)
        :=
    \det(g_\sigma, z)^{-\nu_\sigma}
    j_\sigma(g_\sigma, z)^{-k_\sigma}
\]
and given $s \in \CC$, define $f_\sigma(g_\sigma; \gimel_\sigma, \chi_\sigma, s)$ as
\[
    j_{\chi_\sigma}(g_\sigma, \gimel_\sigma)
        \cdot
    \absv{
        j_\sigma(g_\sigma, \gimel_\sigma)
    }_{\sigma}^{s - \frac{k_\sigma - n}{2}}
        \cdot
    \absv{
        \nu(g_\sigma)
    }_\sigma^{\frac{n}{2}\left(s + \frac{n}{2} \right)}
    ,
\]
a function on $G_\sigma$. 

From this point on, assume $\chi$ satisfies the following hypothesis :

\begin{hypothesis} \label{hyp:hyp integer k}
    There exists some integer $k \geq 0$ such that $k_\sigma = k$ for all $\sigma \in \Sigma$.
\end{hypothesis}

\begin{remark} \label{rmk:prod j chi sigma holomorphic}
    This hypothesis is exactly the necessary condition to ensure that the function 
    $
        \prod_{\sigma \in \Sigma}
            j_{\chi_\sigma}(g_\sigma, z)
                \cdot
            \absv{
                j_\sigma(g_\sigma, z)
            }_{\sigma}^{s - \frac{k_\sigma - n}{2}}
    $
    is holomorphic as a function of $z$ at $s = \frac{k-n}{2}$.
\end{remark}

Let $U(\g_\sigma)$ denote the universal enveloping algebra of $\g_\sigma$. Consider the $U(\g_\sigma)$-submodule $C_{\chi_\sigma}(G_\sigma)$ generated by $f_\sigma(g_\sigma; \gimel_\sigma, \chi_\sigma, \frac{n-k}{2})$ of $C^\infty(G_\sigma)$. It naturally carries the structure of a $(U(\g_\sigma), U_\sigma)$-module and as explained in \cite[Section 4.4.2]{EHLS}, it is isomorphic to the holomorphic $(U(\g_\sigma), U_\sigma)$-module $\DD^2(\chi_\sigma)$ with highest $U_\sigma$-type
\[
    \Lambda(\chi_\sigma)
        :=
    (
        \bullet;
        \nu_\sigma, 
        \ldots, 
        \nu_\sigma;
        k + \nu_\sigma,
        \ldots,
        k+\nu_\sigma
    ),
\]
where $\bullet$ denotes some character of the $\RR$-split center of $U_\sigma$ (whose exact description is irrelevant for our purpose), the next $n$ entries are identical, and the last $n$-entries are also identical.

One readily checks that
\begin{equation} \label{eq:def SW f oo gimel}
    f_\infty(g)
        =
    f_\infty(g; \gimel, \chi_\infty, s)
        :=
    \prod_{\sigma \in \Sigma}
        f_\sigma(g_\sigma; \gimel_\sigma, \chi_\sigma, s)
        \in
    I_\infty(\chi_\infty, s)
        ,
\end{equation}
where $\gimel = (\gimel_\sigma)_\sigma \in X$ and $g = (g_\sigma)_\sigma \in G_4(\RR) \subset G^*(\RR) = \prod_\sigma G_\sigma$.

More generally, replacing $\gimel$ by any $z = (z_\sigma)_\sigma \in X$, we define $f_\sigma(g_\sigma; z_\sigma, \chi_\sigma, s)$ and $f_\infty(g; z, \chi_\infty, s)$ similarly.

\subsection{Choices at places away from $p$ and $\infty$.} \label{subsec:Local SW section away from p and oo}
Our choice of Siegel-Weil section away from $p$ and $\infty$ is
\begin{equation} \label{eq:def SW f away from p oo}
    f^{p, \infty}(\bullet) 
        := 
    \bigotimes_{l \neq p, \infty} f_l
        \in
    \bigotimes_{l \neq p, \infty}
        I_l(\chi_l, s),
\end{equation}
where $f_l \in I_l(\chi_l, s)$ is defined as in the following two sections, for each finite prime $l \neq p$.

\subsubsection{Local Siegel-Weil section at finite unramified places.} \label{subsubsec:Local SW section at finite unramd places}

Fix a prime $l \notin S \cup \{p\}$, where $S$ is the set of bad places introduced in Section \ref{subsubsec:ramified places away from p}. Then, $G_4(\ZZ_l)$ is a hyperspecial maximal compact subgroup of $G_4(\QQ_l)$. Furthermore, $G_4(\QQ_l)$ factors as $\prod_{v \mid l} G_{4,v}$ and so does $I_l(\chi_l, s) = \bigotimes_{v \mid l} I_v(\chi_v, s)$. Our choice of local Siegel-Weil section at $l$ is the unique $G_4(\ZZ_l)$-invariant function 
\begin{equation} \label{eq:def SW f l at unramd places}
    f_l = \bigotimes_{v \mid l} f_v
\end{equation}
such that $f_l(G_4(\ZZ_l)) = 1$.

\subsubsection{Local Siegel-Weil section at finite ramified places.} \label{subsubsec:Local SW section at finite ramd places}
For a prime $l \in S$, we choose the same section $f_l$ as in \cite[Section 4.2.2]{EHLS} and \cite[Section 2.2.9]{Eis15} (with some minor adjustments). We recall the details in this section.

For $1 \leq i \leq 4$, the unitary group $U_i$ of $G_i$ admits a decomposition $U_i(\QQ_l) = \prod_{v \mid l} U_{i,v}$, as $v$ runs over all primes of $\KK^+$ above $l$, see Section \ref{subsec:Sgl Eis series}.

Let $\underline{\pi}_l$ denote any irreducible $U_1(\QQ_l)$-subrepresentation of the $l$-factor $\pi_l$ of $\pi$. Then, there exists irreducible $U_{1,v}$-representation $\ul{\pi}_v$ such that $\ul\pi_l = \otimes_{v \mid l} \ul\pi_{v}$. Let $\varphi_v \in \ul{\pi}_v$ be any nonzero vector. Let $K_v \subset U_{1,v}$ be an open compact subgroup that fixes $\varphi_v$.

Lastly, consider $Q = P_\sgl \cap U_4$. We similarly have a decomposition $Q(\QQ_l) = \prod_{v \mid l} Q_{v}$. Let $N_v$ be the unipotent radical of $Q_{v}$. 

Let $w = \begin{pmatrix} 0 & 1_n \\ -1_n & 0\end{pmatrix}$. It follows from the explanation in \cite[Section 4.2.2]{EHLS} that $A = Q_v \cdot (U_{1, v} \times 1_n) \cap Q_v w Q_v$ is open in $U_{4,v}$. Furthermore,
\[
    Q_v w = Q_v \cdot (-1_n, 1_n) \subset Q_v \cdot U_{3,v}
        \;\;\;\text{and}\;\;\;
    Q_v \cap (U_{1,v} \times 1_n) = (1_n, 1_n) \in U_{3,v},
\]
hence $A$ is an open neighborhood of $w$ in the big cell $Q_v w Q_v$ and can be written as $A = Q_v w \mathfrak{U}$ for some open subgroup $\mathfrak{U}$ of $N_v$.

Fix any lattice $L_v$ sufficiently small so that
\[
    N(L_v)
        :=
    \left\{
        \begin{pmatrix}
            1_n & L_v \\
            0 & 1_n
        \end{pmatrix}
    \right\}
        \subset
    \mathfrak{U},
\]
and
\[
    Q_v w N(L_v)
        \subset
    Q_v \cdot ( (-1 \cdot K_v) \times 1_n ) 
        \subset 
    Q_v \cdot U_{3,v}.
\]

For such $L_v$, we have $Q_v w N(L_v) = Q_v \cdot (\mathcal{U}_v \times 1_n) \subset -1 \cdot K_v$, for some open neighborhood $\mathcal{U}_v$ of $-1_n$. Since $-1 \cdot K_n$ is open in $U_{1,v}$, so is $\mathcal{U}_v$.

Let $I_{U_4, v}(\chi_v, s)$ be the principal series defined as in \eqref{eq:definition I chi s normalized} (and its local version) for $Q_v$ and $U_{4,v}$. Then, there exists some $f_{L_v} \in I_v(\chi_v, s)$ supported on $Q_v w Q_v$ such that
\[
    f_{L_v}(w x) = \delta_{L_v}(x),
\]
for all $x \in N_v$, where $\delta_{L_v}$ is the characteristic function of $N(L_v)$, see \cite[p. 449-450]{HLS}.

Let 
\begin{equation} \label{eq:def SW f l at ramd places}
    f_v = f_{L_v}^-,
\end{equation}
where $f_{L_v}^-(g) = f_{L_v}(g \cdot (-1_n, 1_n))$ for all $g \in U_{4,v}$, and define $f_{U_4} = \otimes f_v$ on $U_4(\QQ_l) = \prod_{v \mid l} U_{4,v}$.

Our choice of local Siegel-Weil section at $l$ is \emph{any} $f_l \in I_l(\chi_l, s)$ whose restriction from $G_4(\QQ_l)$ to $U_4(\QQ_l)$ equals $f_{U_4}$. This section depends on many choices which we do not make explicit in our notation.

\begin{remark}
    One easily checks that any element of $\bigotimes_{v \mid l} I_v(\chi_v, s)$ can be extended to a function in $I_l(\chi_l, s)$. Furthermore, the choice of extension $f_l$ of $f_U$ is irrelevant for our purpose as all of our later calculations of Fourier coefficients only depends on the restriction of $f_l$ to $U_4(\QQ_l)$. In fact, the Siegel-Weil section at $l$ in \cite[Section 4.2.2]{EHLS} is only defined on $U_4(\QQ_l)$ as its full description on $G_4(\QQ_l)$ is unnecessary.
\end{remark}

\subsubsection{Comparison to other choices in the literature.} \label{subsubsec:comp to other choices in the literature}

For each finite place $v$ of $\KK^+$ away from $p$, the local section $f_v$ at $v$ is constructed as in \cite[Section 4.2]{EHLS}. However, it differs slightly from the choice commonly made in \cite[Section 18]{Shi97}, \cite[Section (3.3.1)-(3.3.2)]{HLS}, and \cite[Section 2.2.9]{Eis15}.

Namely, given an ideal $\bb$ of $\OO_{\KK^+}$, let $f_v^\bb = f_v^\bb(\bullet; \chi_v, s)$ be the local Siegel-Weil section in \cite[Section 2.2.9]{Eis15}. Then, one can choose $\bb$ prime to $p$ (depending on the lattice $L_v$ for each ramified $v$) such that
\[
    f_v^\bb
        =
    \begin{cases}
        f_v, & v \text{ is unramified,} \\
        f_{L_v}, & v \text{ is ramified.}
    \end{cases}
\]

Since $f_v^\bb$ is at most a translation of $f_v$, the Fourier coefficients associated to each of them are equal, see Section \ref{subsubsec:Local coeff at places away from p and oo}. For more details, see \cite[Remark 12]{Eis15}.

\subsection{Siegel Eisenstein series as holomorphic modular forms.} \label{subsec:Sgl Eis series as Coo mod forms}
Let $\pi$ be a $P$-ordinary automorphic representation which has $P$-WLT $(\kappa, K_r, \tau)$. Furthermore, fix a unitary Hecke character $\chi$ as in Section \ref{subsubsec:Unitary Hecke char of type A0} that satisfies Hypothesis \ref{hyp:hyp integer k} for some integer $k \geq 0$.

To $K_r$, $\tau$ and $\chi$, we associate the Siegel-Weil section
\begin{equation} \label{eq:def f tau chi}
    f^\tau_\chi 
        = 
    f^\tau_{\chi}(\bullet; s)
        := 
    f_p(\bullet; \tau; \chi_p, s)
        \otimes
    f_\infty(\bullet; i 1_n, \chi_\infty, s)
        \otimes
    f^{p, \infty}(\bullet),
\end{equation}
using notation from \eqref{eq:def SW f p tau chi p}, \eqref{eq:def SW f oo gimel}, and \eqref{eq:def SW f away from p oo}.

Let $\psi$ be any finite order character of $L_P(\ZZ_p)$. When considering $\tau \otimes \psi$ instead of $\tau$ (thinking of $\tau$ as fixed and $\psi$ as varying), we set
\begin{equation} \label{eq:def f tau kappa chi psi}
    f^{\tau}_{\chi, \psi} := f^{\tau \otimes \psi}_\chi.
\end{equation}

Set $E_{f_{\chi, \psi}^\tau} = E_{f_{\chi, \psi}^\tau}(\bullet; \frac{k-n}{2})$ for the Eisenstein series associated to $f_{\chi, \psi}^\tau(\bullet; s)$ at $s = \frac{k-n}{2}$, for $k$ as in Hypothesis \ref{hyp:hyp integer k}. 

Let $\Sh(G_4)$ denote the Shimura variety associated to $G_4$ and $\Sh(G_4)^\tor$ denote its toroidal compactification, as in \cite[Sections 2.3-2.5]{EHLS}. Let $L(\chi)$ be the 1-dimensional vector space on which $U_\infty$ acts via $\Lambda(\chi)$, and $\LL(\chi)$ denote the automorphic line bundle on $\Sh(G_4)$ determined by the dual of $\Lambda(\chi)$. Its fiber at the fixed point $h_4$ of $U_\infty$ is isomorphic to $L(\chi)$. Let $\LL(\chi)^\can$ denote its canonical extension to the toroidal compactification $\Sh(G_4)^\tor$. See \cite[Section 4.4.10]{EHLS} for more details.

Then, $E_{f_{\chi, \psi}^\tau}$ corresponds to an Eisenstein modular form
\begin{equation} \label{eq:def Eis mod form E tau chi psi}
    E_{\chi, \psi}^\tau \in H^0(\Sh(G_4)^\tor, \LL(\chi)^\can)
\end{equation}
via complex uniformization and pullback to functions on $G_4(\AA)$, as in \cite[p.116-117]{Eis15}. It descends to a modular form of some level $K_4 = K_{4,r} = I_{4,r} K_4^p \subset G_4(\AA_f)$, for $r$ as in \eqref{eq:large enough r} and where $K_4^p$ contains the maximal subgroup $G_4(\ZZ_l)$ for each $l \notin S \cup \{p\}$ and depends on $K_v = K_{1,v}$ for each $v \mid l \in S$ (see Section \ref{subsubsec:Local SW section at finite unramd places}). 

\begin{remark} \label{rmk:level K_4}
    The exact definition of $K_4$ (especially at places away from $p$) plays no role in what follows. The only important observation is that, by construction, the level at $p$ of $E_{\chi, \psi}^\tau$ is indeed $P_4$-Iwahoric of level $r$ (see Section \ref{subsec:padic mod forms wrt P} for the definition of $P_4$). Hence the notation $K_4 = I_{4,r}K_4^p$, where $I_{4,r} = I_{P_4,r}$ is as in Definition \ref{def:def of PIwahori of level r} for $P = P_4$, is justified.
\end{remark}


\section{$P$-ordinary Eisenstein measure.} \label{sec:Pord Eisenstein measure}
We now construct an Eisenstein measure, in the sense of \cite[Section 5]{EHLS}. We first compute Fourier coefficients of the Eisenstein series associated to the Siegel-Weil sections chosen in the previous section. Then, incorporating the action of $p$-adic differential operators constructed in \cite{EFMV18}, we $p$-adically interpolate a family of Eisenstein series into a $p$-adic Eisenstein measure.

First, we follow the approach of \cite{Eis15} and in particular use several results of \cite{Shi97}. Therefore, it is convenient to work with a specific choice of basis for the Hermitian vector space associated to $G_4$.

Namely, let $(V, \brktdotdot_V) = (V_1, \brktdotdot_1)$ and $(W, \brktdotdot_W) = (V_4, \brktdotdot_4)$ be the Hermitian vector spaces associated to $G_1$ and $G_4$ respectively. Let $\mathcal{B}_1 := \{e_1, \ldots, e_n\}$ be any orthogonal basis of $V$ and let $\phi$ be the corresponding diagonal matrix for $\brkt{\cdot}{\cdot}_V$. Let $\mathcal{B}_4 := \{(e_1, 0), \ldots, (e_n, 0), (0, e_1), \ldots, (0, e_n)\}$ be the corresponding basis of $W$. Then, we momentarily identify $G_1(\RR)$ with the group of matrices (written with respect to $\mathcal{B}_1$) preserving some form $\phi$ up to scalar, and $G_4(\RR)$ with the group of matrices preserving
\[
    \begin{pmatrix}
        \phi & 0 \\
        0 & -\phi
    \end{pmatrix}.
\]

Let $\alpha \in K$ be any totally imaginary element, define
\[
    S = \begin{pmatrix}
        1_n & -\frac{\alpha}{2}\phi \\
       -1_n & -\frac{\alpha}{2}\phi
    \end{pmatrix}.
\]

Then, we forget $\mathcal{B}_4$ and instead write all our matrices with respect to basis $\mathcal{B}_4' := S\mathcal{B}_4$ of $W$. This identifies $G_4$ with the algebraic group of $(2n \times 2n)$-matrices preserving the Hermitian form on $W$ corresponding to
\[
    \eta := \begin{pmatrix}
        0 & -1_n \\
        1_n & 0
    \end{pmatrix}
\]
with respect to $\mathcal{B}_4'$, up to scalar.

Under this identification, the real unitary group $U_4(\RR) \subset G_4(\RR)$ is equal to the group denoted $G(\eta)$ in \cite{Eis15}. The results of Shimura to compute Fourier coefficients of Eisenstein series are stated with respect to this $G(\eta)$, motivating our change in notation. Our choices of local Siegel-Weil sections in Section \ref{subsec:Local SW section at p}, \ref{subsec:Local SW section at oo}, and \ref{subsec:Local SW section away from p and oo} make no mention of an explicit basis for $V = V_1$ or $W = V_4$, hence this does not introduce any unintentional technicalities.

Observe that $U_4$ is the restriction of scalar to $\QQ$ of an algebraic group $U := U_{\KK^+}$ on $\KK^+$. In particular, we have $U_4(\AA_{\QQ}) = U(\AA_{\KK^+})$. 

Fix a unitary Hecke character $\chi$ that satisfies Hypothesis \ref{hyp:hyp integer k} for some integer $k \geq 0$. Let $\pi$ be a $P$-ordinary automorphic representation on $G_1$ with $P$-weight-level-type $(\kappa, K_r, \tau)$ as in the introduction of Section \ref{sec:explicit local SW sections}. Write $\tau = \bigotimes_{w \in \Sigma_p} \tau_w$ according to the factorization $L_P(\ZZ_p) = \prod_{w \in \Sigma_p} L_w$ induced by \eqref{eq:prod G over Zp}. Let $\psi = \bigotimes_{w \in \Sigma_p} \psi_w$ be a finite-order character of $L_P(\ZZ_p)$. Let $f = f_{\chi, \psi}^\tau \in I(\chi, s)$ be the associated Siegel-Weil section in \eqref{eq:def f tau kappa chi psi}. 

\begin{remark}
    Using the notation of Section \ref{subsubsec:Locally constant matrix coeff}, we have $L_w = L_{a_w} \times L_{b_w}$. This yields a factorization $\psi_w = \psi_{a_w} \otimes \psi_{b_w}$. In later calculation, we consider the representations $(\tau \psi)_{a_w} = \tau_{a_w} \otimes \psi_{a_w}$ and $(\tau \psi)_{b_w} = \tau_{b_w} \otimes \psi_{b_w}$ of $L_{a_w}$ and $L_{b_w}$ respectively.
\end{remark}

By construction, its restriction $f_U$ to $U$ factors as
\[
    f_U = \bigotimes_v f_v
\]
where the tensor product runs over all the places $v$ of $\KK^+$.

Let $P_{U, \sgl} \subset U_4$ be the maximal $\QQ$-parabolic subgroup that stabilizes $V^d$, i.e. $P_{U, \sgl} = P_\sgl \cap U$. Its Levi subgroup $M_U$ is identified with $\GL_\KK(V)$ via $\Delta$ or equivalently, with $\GL_n(\KK)$ using the basis $\mathcal{B}_1$. Its unipotent radical $N_U$ is identified with the group of matrices $
    \begin{pmatrix}
        1 & m \\
        0 & 1
    \end{pmatrix}
$, where $m \in \Her_n(\KK)$.

With this notation, we can adapt the content of Section \ref{subsec:Sgl Eis series} by replacing $G_4$ with $U_4$. Let $E_{f, U}$ be the Eisenstein series associated to $f_U$ on $U_4$ or equivalently, the restriction of $E_f$ from $G_4(\AA)$ to $U_4(\AA) = U(\AA_{\KK^+})$.

\subsection{Fourier coefficients of Eisenstein series.} \label{subsec:Fourier coefficients of Eisenstein series}

The Siegel-Weil section $f_U$ satisfies Conditions 4 and 5 of \cite[Section 2.2.3]{Eis15}. Therefore by \cite[Proposition 18.3]{Shi97}, $E_{f, U}$ admits a Fourier expansion: For all $m \in \Her_n(\AA_\KK)$, $h \in \GL_n(\AA_\KK)$, we have
\begin{equation}
    E_{f, U}\left(
        \begin{pmatrix}
            1 & m \\
            0 & 1
        \end{pmatrix}
        \begin{pmatrix}
            \tp{\ol{h}}^{-1} & 0 \\
            0 & h
        \end{pmatrix}
    \right)
        =
    \sum_{\beta \in \Her_n(\KK)}
        c(\beta, h; f_U)
        e_{\AA_{\KK^+}}(\tr \beta m),
\end{equation}
for some complex numbers $c(\beta, h; f_U)$.

Furthermore, by \cite[Sections 18.9, 18.10]{Shi97}, for each non-degenerate matrix $\beta$, the Fourier coefficient $c(\beta, h; f)$ factors over the places $v$ of $\KK^+$. More precisely, write $\beta = (\beta_v)_v$ and $h = (h_v)_v$ as $v$ runs overs the places $v$ of $\KK^+$, and define $c(\beta_v, h_v; f_v)$ as
\[
    \int_{\Her(\KK \otimes_{\KK^+} \KK^+_v)}
        f_v
        \left(
            \begin{pmatrix}
               0 & -1 \\
               1 & 0
            \end{pmatrix} 
            \begin{pmatrix}
               1 & N_v \\
               0 & 1
            \end{pmatrix} 
            \begin{pmatrix}
                \tp{\ol{h}}_v^{-1} & 0 \\
                0 & h_v
            \end{pmatrix} 
        \right)
        e_v(-\tr \beta_v N_v)
    d N_v.
\]

Then, we have
\[
    c(\beta, h; f) = C(n, \KK) \prod_v c(\beta_v, h_v; f_v) ,
\]
where 
\begin{equation} \label{eq:def C n K}
    C(n, \KK)
        =
    2^{n(n-1)[\KK^+:\QQ]/2}
    \absv{D_{\KK^+}}^{-n/2}
    \absv{D_{\KK}}^{-n(n-1)/4},
\end{equation}
$D_\KK$ (resp. $D_{\KK^+}$) is the discriminant of $\KK$ (resp. $\KK^+$) and $dN_v$ denotes the Haar measure on $\Her(\KK \otimes_{\KK^+} \KK^+_v)$ such that
\[
    \int_{\Her_n(\OO_{\KK} \otimes_{\OO_{\KK^+}} \OO_{\KK^+_v})}
        dN_v 
    = 1, \text{ for each finite place $v$},
\]
and
\[
    dN_v 
        :=
    \absv{
        \bigwedge_{j=1}^n
            dN_{jj}
        \bigwedge_{j < k}
            2^{-1}
            dN_{jk}
                \wedge
            d\ol{N}_{kj}
    }, \text{ for each archimedean place $v$},
\]
where $N_{jk}$ is the $(j,k)$-th entry of the matrix $N_v$.

In the following sections, we generalize the approach of \cite{Eis15} to compute the local Fourier coefficients at $p$ corresponding to the local Siegel-Weil sections associated to types constructed in Section \ref{subsec:Local SW section at p}. Then, we rely on \cite{Shi97, Eis15} for the local coefficients at places away from $p$. We later combine these results to $p$-adically interpolate (an algebraic normalization of) the Eisenstein series $E_{f, U}$.

\subsection{Calculations of local Fourier coefficients} \label{subsec:Calculation of local Fourier coef}
In this section, for each place $v$ of $\KK^+$, we compute $c(\beta_v, h_v; f_v)$. It suffices to compute these coefficients for $h_v = 1$. One can use \cite[Lemma 9]{Eis15} to relate $c(\beta, h; f_U)$ to $c(\beta, 1; f_U)$ for arbitrary $h \in \GL_n(\AA_{\KK})$.

\subsubsection{Local coefficients at $p$.} \label{subsubsec:Local coeff at p}
Assume $v \mid p$ and identify $v$ with the unique place $w \mid v$ in $\Sigma_p$. Let $f_v = f_w = f^{\Phi_w}$ be as in \eqref{eq:def f phi w}, for $\Phi_w = \Phi_w^{\tau_w \otimes \psi_w}$, see Remark \ref{rmk:mu tau nu tau and Phi tau}. Then, the local coefficient for $\beta_v = \beta_w$ is
\begin{align*}
    c(\beta_w, 1; f_w) 
        &= 
    \int_{M_n(\KK_w)}
        f_w\left(
            \begin{pmatrix}
                0 & -1 \\
                1 & 0
            \end{pmatrix}
            \begin{pmatrix}
                1 & N \\
                0 & 1
            \end{pmatrix}
        \right)
        e_p(-\tr \beta_w N)
    dN
        \\ &=
    \int_{\GL_n(\KK_w)}
        \chi_{w,1}^{-1}\chi_{w,2}(X)
        \absv{\det X}_w^{n+2s} 
        \\ &\hspace*{0.5cm} \times
        \int_{M_n(\KK_w)}
            \Phi_w
            \left(
                (0, X)
                \begin{pmatrix}
                    0 & -1 \\
                    1 & N
                \end{pmatrix}
            \right)
            e_p(-\tr \beta_w N)
        dN
    d^\times X
\end{align*}

From \eqref{eq:def Schwartz Phi w}, we have
\[
    \Phi_w
    \left(
        (0, X)
        \begin{pmatrix}
            0 & -1 \\
            1 & N
        \end{pmatrix}
    \right)
        =
    \frac{\dim \tau_w}{\vol(\GG_w)}
    \Phi_{1,w}(X)
    \Phi_{2,w}(XN)
\]
which is nonzero if and only if $X \in \GG_w$. It follows that $c(\beta_w, 1; f_w)$ is equal to
\begin{align*}
    &\frac{\dim \tau_w}{\vol(\GG_w)}
    \int_{\GG_w}
        \chi_{w,1}^{-1}\chi_{w,2}(X)
        \Phi_{1,w}(X)
        \int_{M_n(\KK_w)}
            \Phi_{2,w}(XN)
            e_p(-\tr \beta_w N)
        dN
    d^\times X \\
        &=
    \frac{\dim \tau_w}{\vol(\GG_w)}
    \int_{\GG_w}
        \chi_{w,1}^{-1}\chi_{w,2}(X)
        \Phi_{1,w}(X)
        \int_{M_n(\KK_w)}
            \Phi_{2,w}(N)
            e_p(\tr (-\beta_w X^{-1} N))
        dN
    d^\times X \\
        &=
    \frac{\dim \tau_w}{\vol(\GG_w)}
    \int_{\GG_w}
        \chi_{w,1}^{-1}\chi_{w,2}(X)
        \Phi_{1,w}(X)
        (\Phi_{2,w})^\wedge(-\beta_w X^{-1})
    d^\times X \\
        &=
    \frac{\dim \tau_w}{\vol(\GG_w)}
    \int_{\GG_w}
        \chi_{w,1}^{-1}\chi_{w,2}(X)
        \Phi_{1,w}(X)
        \nu_w^{\tau_w \otimes \psi_w}(-\beta_w X^{-1})
    d^\times X,
\end{align*}
using \eqref{eq:def Phi 2 w} in the last line and notation as in Remark \ref{rmk:mu tau nu tau and Phi tau} for $\nu_w = \nu_w^{\tau_w \otimes \psi_w}$. The integral in $X$ above can be viewed over the set
\begin{equation*}
    \left\{ 
	\begin{pmatrix}
		1 & 0 \\ 
            X_3 & 1
	\end{pmatrix}
	\begin{pmatrix}
		X_1 & 0 \\ 
            0 & X_4
	\end{pmatrix}
	\begin{pmatrix}
		1 & X_2 \\ 
            0 & 1
	\end{pmatrix} 
        \Bigg|\
    \begin{aligned}
            &X_2, \tp{X}_3 \in 
                M_{a_w \times b_w}(\KK_w), \\
            &X_1 \in 
                \GL_{a_w}(\KK_w), 
            X_4 \in 
                \GL_{b_w}(\KK_w) 
    \end{aligned}
    \right\},
\end{equation*}
with the measure
\[
    d^\times X
        =
    \absv{ 
        \det X_1^{b_w} 
        \det X_4^{-a_w}
    }_w 
    dX_3 
    d^\times X_1 
    d^\times X_4 
    dX_2.
\]

Now, write
\[
    X = 
    \begin{pmatrix}
        A & B \\
        C & D
    \end{pmatrix}
\]
for some $B, \tp{C} \in M_{a_w \times b_w}(\ZZ_p)$, $A \in I_{a_w, r}^0$ and $D \in I_{b_w, r}^0$, so that
\begin{align*}
    c(\beta_w, 1; f_w)
        =
    \frac{\dim \tau_w}{\vol(\GG_w)}
    \int_{\GG_w}
        \chi_{w,1}^{-1}\chi_{w,2}(X)
        \mu_{a_w}(A) \mu_{b_w}(D)
        \nu_w(-\beta_w X^{-1})
    d^\times X,
\end{align*}
using \eqref{eq:def ext mu w} and \eqref{eq:def Phi 1 w}.

In particular, the above is zero unless $-\beta_w X^{-1} \in \X_w$. Thus, $\beta_w \in M_n(\OO_w)$ and we can write
\[
    \beta_w =
    \begin{pmatrix}
        \beta_1 & \beta_2 \\
        \beta_3 & \beta_4
    \end{pmatrix}
\]
with $\beta_1 \in M_{a_w}(\OO_w)$, $\beta_2, \tp{\beta}_3 \in M_{a_w \times b_w}(\OO_w)$, and $\beta_4 \in M_{b_w}(\OO_w)$. 

In particular,
\[
    -\beta_w X^{-1} 
        \equiv
    \begin{pmatrix}
        -\beta_1 A^{-1} & * \\
        * & -\beta_4 D^{-1}
    \end{pmatrix}
\]
modulo $\p_w^r$, where the precise description of the bottom-left and upper-right corners is irrelevant in what follows.

Using \eqref{eq:def nu w and phi nu w} and the definitions of both $\mu_{a_w}$ and $\mu_{b_w}$ several times, we obtain
\begin{align*}
    c(\beta_w, 1; f_w)
        &= 
    \frac{\dim \tau_w}{\vol(\GG_w)} 
    \chi_{w,1}^{-1}\chi_{w,2}(-\beta_w)  \\
        &\times
    \int_{\GG_w}
        \chi_{w,1}(A)\chi_{w,2}^{-1}(D)
        \mu'_{a_w}(A) \mu'_{b_w}(D)
        \mu_{a_w}(-\beta_1 A^{-1})
        \mu_{b_w}(-\beta_4 D^{-1})
    d^\times X \\
        &= 
    \frac{\dim \tau_w}{\vol(\GG_w)} 
    \chi_{w,1}^{-1}\chi_{w,2}(-\beta_w) 
    \chi_{w,2}^{-1}(-\beta_1)
    \chi_{w,1}(-\beta_4) \\
        &\times
    \int_{\GG_w}
        \mu'_{a_w}(A) \mu'_{b_w}(D)
        \mu'_{a_w}(-\beta_1 A^{-1})
        \mu'_{b_w}(-\beta_4 D^{-1})
    d^\times X.
\end{align*}

Now, we use the definitions of $\mu'_{a_w}$ (resp. $\mu'_{b_w}$) with respect to $(\tau \psi)_{a_w} = \tau_{a_w} \otimes \psi_{a_w}$ (resp. $(\tau \psi)_{b_w} = \tau_{b_w} \otimes \psi_{b_w}$). The orthogonality relations for matrix coefficients yield
\begin{align*}
    &\int_{\GG_w}
        \mu'_{a_w}(A) \mu'_{b_w}(D)
        \mu'_{a_w}(-\beta_1 A^{-1})
        \mu'_{b_w}(-\beta_4 D^{-1})
    d^\times X. \\
        &=
    \vol(\GG_{u,w})\vol(\GG_{l,w}) \\
        &\times
    \int_{I_{a_w, r}^0}
        \left(\phi^0_{a_w}, (\tau \psi)_{a_w}^\vee(A) \phi_{a_w}^{\vee, 0} \right)_{a_w}
        \left((\tau \psi)_{a_w}(A) (\tau \psi)_{a_w}(-\beta_1^{-1}) \phi^0_{a_w}, \phi_{a_w}^{\vee, 0} \right)_{a_w}
    d^\times A. \\
        &\times
    \int_{I_{b_w, r}^0}
        \left((\tau \psi)_{b_w}(D) \phi^0_{b_w}, \phi_{b_w}^{\vee, 0} \right)_{b_w}
        \left(\phi^0_{b_w}, (\tau \psi)^\vee_{b_w}(D) (\tau \psi)^\vee_{b_w}(-\beta_4) \phi_{b_w}^{\vee, 0} \right)_{b_w}
    d^\times D. \\
        &=
    \vol(\GG_{u,w})\vol(\GG_{l,w}) \\
        &\times
    \frac{\vol(I_{a_w, r}^0)}{\dim(\tau_{a_w})}
    \left(\phi^0_{a_w}, (\tau \psi)^\vee_{a_w}(-\beta_1) \phi_{a_w}^{\vee, 0} \right)_{a_w}
    \frac{\vol(I_{b_w, r}^0)}{\dim(\tau_{b_w})}
    \left((\tau \psi)^\vee_{b_w}(-\beta_4) \phi^0_{b_w}, \phi_{b_w}^{\vee, 0} \right) _{b_w}\\
        &=
    \frac{\vol(\GG_w)}{\dim(\tau_w)}\mu'_{a_w}(-\beta_1)\mu'_{b_w}(-\beta_4).
\end{align*}

In conclusion, we found that
\begin{align*}
    c(\beta_w, 1; f_w)
        &= 
    \chi_{w,1}^{-1}\chi_{w,2}(-\beta_w) \cdot 
    \chi_{w,2}^{-1}(-\beta_1)
    \mu'_{a_w}(-\beta_1) \cdot
    \chi_{w,1}(-\beta_4)
    \mu'_{b_w}(-\beta_4).
\end{align*}
and using \eqref{eq:def nu w and phi nu w} once more, we ultimately obtain
\begin{align*}
    c(\beta_w, 1; f_w)
        &=
    \nu_w(-\beta_w) = \nu_w^{\tau_w \otimes \psi_w}(-\beta_w),
\end{align*}
where we recall that $f_w = (f_{\chi, \psi}^\tau)_{U,w}$ is the factor at the place $w \in \Sigma_p$ of the restriction to $U$ of $f_{\chi, \psi}^\tau$.

\subsubsection{Local coefficients at $\infty$.} \label{subsubsec:Local coeff at oo}

Assume Hypothesis \ref{hyp:hyp integer k} and consider the Siegel-Weil section $f_{\infty, \gimel} = f_{\infty}(\bullet; \gimel, \chi_\infty, s)$ defined at the end of Section \ref{subsubsec:canonical automorphy factors for GU n n}. 

Let $g_0 \in U_4(\RR)$ be any element such that $g_0 \gimel = i 1_n$. Then, we have
\begin{equation}
    f_{\infty}(g; \gimel, \chi_\infty, s)
        =
    f_{\infty}(gg_0^{-1}; i1_n, \chi_\infty, s)
    f_{\infty}(g_0^{-1}; i1_n, \chi_\infty, s)^{-1},
\end{equation}
where $f_{\infty, i1_n} = f_{\infty}(\bullet; i 1_n, \chi_\infty, s)$ is defined by replacing $\gimel$ with $i 1_n$ in \eqref{eq:def SW f oo gimel}. In particular, $f_{\infty, \gimel}$ and $f_{\infty, i1_n}$ only differ by nonzero constant.

\begin{remark}
    In what follows, we use $f_{\infty}(\bullet; i1_n, \chi_\infty, s)$ instead of $f_{\infty}(\bullet; \gimel, \chi_\infty, s)$ to state the results of Shimura directly. However, the Eisenstein series appearing in the previous section is still the one associated to $f_{\infty}(\bullet; \gimel, \chi_\infty, s)$. 
    
    As we are currently trying to $p$-adically interpolate its Fourier coefficients, this change is not an issue as the two sections are related the Fourier coefficients of each are related by a nonzero constant.
\end{remark}

Let $f_{\infty, U} = \prod_{\sigma \in \Sigma} f_\sigma$ be the restriction of $f_{\infty, i1_n}$ to $U_4(\RR) = \prod_{\sigma \in \Sigma} U(\RR)$. It follows from \cite[Equation (7.12)]{Shi83} (see \cite[Section 2.2.6]{Eis15} as well) that at $s = \frac{k-n}{2}$, the archimedean Fourier coefficients at $\beta = \beta_\sigma$ is
\[
    c(\beta_\sigma, 1; f_\sigma)
        =
    \left(
        2^{(n-1)n}
        (2\pi i)^{n k} 
        \pi^{\frac{n(n-1)}{2}}
        \prod \limits_{j=0}^{n-1}
            \Gamma(k - j)
    \right)^{-1}
    \sigma(\det \beta)^{k-n}
    e^{i \tr(\sigma(\beta))}.
\]

Let $\beta_\infty = (\beta_\sigma)_{\sigma \in \Sigma}$. The product $c(\beta_\infty, 1; f_{\infty, U}) = \prod_{\sigma \in \Sigma} c(\beta_\sigma, 1; f_\sigma)$ is equal to
\begin{equation} \label{eq:archimedean fourier coeff expression}
    \left(
        2^{(n-1)n}
        (-2\pi i)^{-n k} 
        \pi^{\frac{n(n-1)}{2}}
        \prod \limits_{j=0}^{n-1}
            \Gamma(k - j)
    \right)^{-[\KK^+ : \QQ]}
    \prod_{\sigma}
        \det(\beta_\sigma)^{k-n}
        e^{i \tr(\beta_\sigma)}
    .
\end{equation}

Using \cite[Lemma 9]{Eis15}, we see that given any $h_\infty = (h_\sigma)_{\sigma \in \Sigma} \in \GL_n(\AA_{\KK, \infty})$, if $k > n$, then $c(\beta_\infty, h_\infty, f_\infty) \neq 0$ if and only if $\det \beta_\infty \neq 0$. In particular, the Fourier coefficients are nonzero only if $\beta$ is non-degenerate.

\subsubsection{Local coefficients at places away from $p$ and $\infty$.} \label{subsubsec:Local coeff at places away from p and oo}
Assume $v$ is a finite place of $\KK^+$ away from $p$. Let $f_v$ be the local Siegel-Weil section at $v$ constructed in Section \ref{subsubsec:Local SW section at finite unramd places} and \ref{subsubsec:Local SW section at finite ramd places}, for $v$ unramified and ramified respectively. As explained in Section \ref{subsubsec:comp to other choices in the literature}, see \cite[Section 4.2.2]{EHLS} as well, we have
\[
    c(\beta_v, 1; f_v) = c(\beta_v, 1; f_v^\bb),
\]
for some ideal $\bb$ of $\OO_{\KK^+}$ prime to $p$.

It follows from \cite[Proposition 19.2]{Shi97} that

\begin{equation} \label{eq:formula Fourier coeff at bad primes}
\begin{aligned}
    \prod_{v \nmid p \infty}
        c(\beta_v, 1; f_v^\bb)
            &=
    \nm^{\KK^+}_{\QQ}(\bb)^{-n^2}
    \prod_{i=0}^{n-1}
        L^p(
            2s + n - i, (\chi^+)^{-1} \eta^i
        )^{-1}
        \\ &\times
    \prod_{v \nmid p \infty}
        P_{\beta_v, \bb}(
            \chi^+(\varpi_v)^{-1}
            |\varpi_v|^{2s + n}
        ), 
\end{aligned}
\end{equation}
where
\begin{enumerate}
    \item $\chi^+$ is the restriction of the unitary Hecke character $\chi$ from $\AA_\KK$ to $\AA_{\KK^+}$;
    \item $\eta = \eta_{\KK / \KK^+}$ is the quadratic character of $\AA_{\KK^+}$ associated to the extension $\KK / \KK^+$;
    \item $\varpi_v$ is a uniformizer of $\OO_{\KK^+, v}$, viewed as an element of $\KK^\times$ prime to $p$. In what follows, we identify $\varpi_v$ with its image in $(\OO_\KK \otimes \ZZ_p)^\times$; 
    \item $P_{\beta_v, \bb}$ is a polynomial, depending on $\beta_v$ and $\bb$, with $\ZZ$-coefficients and constant term 1, which is identically 1 for all but finitely many $v$; and
    \item $L^p(r, \chi^+ \eta^r) = \prod_{v \nmid p \infty \mathrm{cond} \eta} d_v(s + \frac{1}{2}, \chi)$, where 
    \begin{equation} \label{eq:def d v s chi}
        d_v(s, \chi)
            =
        \prod_{r=1}^{n}
            L_v(
                2s + n - r,
                \chi^+
                \eta^r
            ).
    \end{equation}
\end{enumerate}

Furthermore, note that only 
\[
    \alpha(\beta; \chi, s)
        =
    \alpha_{\bb}(\beta; \chi, s)
        :=
    \prod_{v \nmid p \infty}
        P_{\beta_v, \bb}(
            \chi^+(\varpi_v)^{-1}
            |\varpi_v|^{2s + n}
        )
\]
depends on $(\beta_v)_{v \nmid p\infty}$ on the right-hand side of \eqref{eq:formula Fourier coeff at bad primes}. When $s = \frac{k-n}{2}$, for $k$ as in Hypothesis \ref{hyp:hyp integer k}, we write $\alpha(\beta; \chi) = \alpha_{\bb}(\beta; \chi) := \alpha(\beta; \chi, \frac{k-n}{2})$.

Observe that $\alpha(\beta; \chi)$ is a $\ZZ$-linear combination of terms of the form 
\[
    \prod_{v \nmid p \infty}
        \chi_v(\varpi)^{-1}
        |\varpi|_v^k,
\]
as $\varpi$ varies over a finite set of $p$-integral elements $\varpi$ in the integer ring of $\KK^+$ and $\chi_v = \prod_{w \mid v} \chi_w$, see \cite[Section 2.2.10]{Eis15}. Furthermore, using \eqref{eq:relation m k nu} and the fact that $\chi(\bullet)|\bullet|_{\KK^+}$ is trivial on $\KK^+$, we have
\begin{equation}
    \prod_{v \nmid p \infty}
        \chi_v(\varpi)^{-1}
        |\varpi|_v^k
            =
    \left(
        \prod_{w \mid p} \chi_w(\varpi)
    \right)
    \chi_\infty(\varpi)
        |\varpi|_{\KK, \infty}^{-k/2}
            =
    \chi_p(\varpi) 
    \prod_{\sigma \in \Sigma} 
        \sigma(\varpi)^{-k},
\end{equation}
where $\chi_p = \otimes_{w \mid p} \chi_w$, as $w$ varies over place of $\KK$ above $p$. We can thus rewrite $\alpha(\beta; \chi)$ as
\begin{equation} \label{eq:alpha beta chi in terms of chi p nm}
    \alpha(\beta; \chi)
            =
    \prod_{v \nmid p\infty}
        P_{\beta_v, \bb}
        (
            \chi_p(\varpi_v) 
            \nm^{\KK^+}_{\QQ}(\varpi_v)^{-k}
        )
\end{equation}

\subsubsection{Global Fourier coefficients.} \label{subsubsec:Global Fourier coeff}
Assume Hypothesis \ref{hyp:hyp integer k}. Using the same notation as in the previous sections, let
\begin{align*}
    D(n, \KK, \bb, p, k)
        &=
    C(n, \KK) \nm^{\KK^+}_{\QQ}(\bb)
        \\ &\times
    \prod_{\sigma \in \Sigma}
    \left(
        2^{(n-1)n}
        (-2\pi i)^{- n k} 
        \pi^{\frac{n(n-1)}{2}}
        \prod \limits_{j=0}^{n-1}
            \Gamma(k - j)
    \right)^{[\KK^+:\QQ]}
        \\ &\times
    \prod_{i=0}^{n-1}
        L^p(
            k - i, (\chi^+)^{-1} \eta^i
        )^{-1}.
\end{align*}

\begin{proposition} \label{prop:global Fourier coeff formula}
    Assume $k > n$ and let $f_{\chi, \psi}^\tau = f_{\chi, \psi}^\tau(\bullet; \frac{k-n}{2})$ be the Siegel-Weil section in \eqref{eq:def f tau kappa chi psi}. For $\beta \in \Her_n(\KK)$, all the nonzero Fourier coefficients $c(\beta, 1; f_{\chi, \psi}^\tau)$ are given by
    \begin{equation} \label{eq:Fourier coeff of E tau chi psi}
        D(n, \KK, \bb, p, k)
        \alpha(\beta, \chi)
        \nu_p(-\beta_p; \tau, \psi)
        \prod_{\sigma \in \Sigma}
            (\det \beta_\sigma)^{k-n}
        e^{i \tr^{\KK^+}_{\QQ}(\beta)},
    \end{equation}
    where 
    \[
        \nu_p(-\beta_p; \tau, \psi)
            :=
        \prod_{w \in \Sigma_p}
            \nu_w(-\beta_w; \tau_w, \psi_w).
    \]

    Here
    \[
        \nu_w(\bullet; \tau_w, \psi_w) 
            :=
        \nu_w^{\tau_w \otimes \psi_w}(\bullet) 
            :=
        \chi_{w,1}^{-1}\chi_{w,2}\mu_w(\bullet; \tau_w, \psi_w)
    \]
     is as in \eqref{eq:def nu w and phi nu w}, and $\mu_w(\bullet; \tau_w, \psi_w) = \mu_w^{\tau_w \otimes \psi_w}(\bullet)$ is the product of matrix coefficients constructed in \eqref{eq:def ext mu w} with respect to $\tau_w \otimes \psi_w$.
\end{proposition}

Let $E^\tau_{\chi, \psi}$ be the Eisenstein modular form in \eqref{eq:def Eis mod form E tau chi psi}. It follows from Proposition \ref{prop:global Fourier coeff formula} that the $q$-expansion of
\begin{equation} \label{eq:def G tau chi psi}
    G^\tau_{\chi, \psi} 
        := 
    D(n, \KK, \bb, p, k)^{-1} E^\tau_{\chi, \psi}
\end{equation}
at a cusp $\mathcal{C}$ is
\begin{equation} \label{eq:fourier coeff of G tau chi psi q}
    G^\tau_{\chi, \psi}(q)
        =
    \sum_{\beta \in \mathcal{C}}
    \left(
        \alpha(\beta, \chi)
        \nu_p(-\beta_p; \tau, \psi)
        \prod_{\sigma \in \Sigma}
            \det(\beta_\sigma)^{k-n}
    \right) q^\beta,
\end{equation}
for $k > n$. In particular, the coefficients are algebraic.

\begin{remark} \label{rmk:Fourier coeff for psi locally constant}
    Here, $\psi$ is a finite-order character of $L_P(\ZZ_p)$ (which factors through the block-determinant map). However, note that all of the above, especially the content of Section \ref{subsubsec:Local coeff at p}, remains valid if $\psi$ is only a locally constant function on $L(\ZZ_p)$ (which factors through the block-determinant map).
\end{remark}

\subsubsection{$p$-adic shifts of Hecke characters.} \label{subsubsec:padic shifts of Hecke char}
In this section, we recall the notion of the ``$p$-adic shift'' of $\chi$, following the approach of \cite[Section 2.2.13]{Eis15} and \cite[Section 8.2]{EHLS}.

Assume the conductor of $\chi$ divides $p^m N_0$ for some $m \geq 0$ and integer $N_0$ prime to $p$. Let
\[
    U_{m, N_0}
        =
    (1 + N_0\OO \otimes \wh{\ZZ}^p)^\times
        \times
    (1 + p^m\OO \otimes \ZZ_p)
        \subset
    (\KK \otimes \wh{\ZZ})^\times,
\]
where $\OO = \OO_\KK$, and consider
\[
    X_p = X_{p, N_0}
        :=
    \varprojlim_m
        \KK^\times \backslash (\KK \otimes \wh{\ZZ})^\times / U_{m, N_0},
\]
the ray class group of $\KK$ of conductor $p^\infty N_0$. We often decompose a character $\alpha$ of $X_p$ as $\alpha = \bigotimes \limits_{w \nmid \infty} \alpha_w$, where the tensor product runs over all the finite places of $\KK$.

Once more, assume that $\chi$ satisfies Hypothesis \ref{hyp:hyp integer k} for some integer $k \geq 0$. Let $\chi_k = \chi|\cdot|^{-k/2}_{\AA_\KK}$ and write $\chi_k = \prod_{w} \chi_{k,w}$, as the product runs over all the places of $\KK$. For any place $v$ of $\QQ$, let $\chi_{k,v} = \prod_{w \mid v} \chi_{k,w}$.

In particular, from \eqref{eq:relation m k nu}, we have
\[
    \chi_{k, \infty}(a)
        =
    \prod_{\sigma \in \Sigma}
        \sigma(a)^{-k - \nu_\sigma}
        \ol{\sigma}(a)^{\nu_\sigma},
\]
for all $a \in \KK^\times$ (the sequence of integers $\nu = (\nu_\sigma)_\sigma$ should not be confused with the locally constant function $\nu_p(\bullet; \tau, \psi)$). We say that the $\infty$-type $\chi_k$ is
\[
    \Psi_{k, \nu}
        =
    \prod_{\sigma \in \Sigma}
        \sigma^{-k}
        \left(
            \frac{\ol{\sigma}}{\sigma}
        \right)^{\nu_\sigma},
\]
viewed as a function of $(\OO_\KK \otimes \ZZ_p)^\times$. For all $\varpi \in \OO_{\KK^+}^\times$, we have
\begin{equation} \label{eq:Psi k nu on O KK +}
    \Psi_{k, \nu}(\varpi)
        =
    \nm^{\KK^+}_\QQ(\varpi)^{-k}.
\end{equation}

Let $\wt{\chi}_{k, \infty} : (\KK \otimes \ZZ_p)^\times \to \bQQ_p^\times$ be the unique $p$-adically continuous character such that
\[
    \wt{\chi}_{k, \infty}(a)
        =
    \incl_p \circ \chi_{k, \infty}(a),
\]
for all $a \in \KK^\times$. In particular, $\wt{\chi}_{0, \infty}(a) \in \OO_{\CC_p}^\times$ for all $a \in (\OO_\KK \otimes \ZZ_p)^\times$.

The \emph{$p$-adic shift} of $\chi$ is defined as the $p$-adic character $\wt{\chi}_k : X_p \to \OO_{\CC_p}^\times$ whose value at $a = (a_w)_{w \nmid \infty} \in X_p$ is given by
\begin{equation} \label{eq:def of padic shift of chi}
    \wt{\chi}_k(a)
        =
    \wt{\chi}_{k, \infty}((a_w)_{w \mid p})
    \prod_{w \nmid \infty}
        \chi_{k,w}(a_w).
\end{equation}

We now express the Fourier coefficients of $G^\tau_{\chi, \psi}$ in terms of $\wt{\chi}_0$. In the process, we also use the definition of $\nu_w(\bullet; \tau, \psi)$ in \eqref{eq:def nu w and phi nu w} to express these coefficients in terms of
\[
    \mu_p(\bullet; \tau, \psi)
        :=
    \prod_{w \in \Sigma_p}
        \mu_w(\bullet; \tau_w, \psi_w),
\]
where $\mu_w(\bullet; \tau_w, \psi_w) = \mu_w^{\tau_w \otimes \psi_w}$ is as in the statement of Proposition \ref{prop:global Fourier coeff formula}.

Firstly, observe that using \eqref{eq:alpha beta chi in terms of chi p nm} and \eqref{eq:Psi k nu on O KK +}, we have
\[
    \alpha(\beta, \chi)
        =
    \prod_{v \nmid p\infty}
        P_{\beta_v, \bb}
        (\wt{\chi}_{k, p}(\varpi_v)),
\]
where
\[
    \wt{\chi}_{k, p}   
        := 
    \prod_{w \mid p}
        \wt{\chi}_{k, w}.
\]

Similarly, we have
\begin{align*}
    \nu_p(-\beta; \tau, \psi)
    \nm(\det \beta)^k
        &=
    \chi_p(-\beta^{-1})
    \mu_p(-\beta; \tau, \psi)
    \nm(\det \beta)^k \\
        &=
    \chi_p(\beta^{-1})
    \nm(\det \beta)^k
    \mu'_p(\beta; \tau, \psi) \\
        &=
    \wt{\chi}_{k,p}(\beta^{-1})
    \mu'_p(\beta; \tau, \psi),
\end{align*}
where $\mu'_p = \chi_p\mu_p = \prod_{w \in \Sigma_p} \mu'_{a_w} \mu'_{b_w}$, using the notation of Section \ref{subsubsec:Locally constant matrix coeff}.

Therefore, the $\beta$-th coefficient of the $q$-expansion of $G^{\tau}_{\chi, \psi}$ at a cusp $\mathcal{C}$ can be rewritten as a finite $\ZZ$-linear combinations of terms of the form
\begin{equation} \label{eq:Fourier coeff in terms of wt chi and mu}
    \wt{\chi}_{k,p}(\varpi)
    \wt{\chi}_{k,p}(\beta^{-1})
    \mu'_p(\beta; \tau, \psi)
    \nm(\det \beta)^{-n},
\end{equation}
where the linear combination is over a finite set (which depends on $\beta$ and $\mathcal{C}$) of $p$-adic units $\varpi \in \KK^\times$.

Note that if $\psi$ and $\psi'$ are two finite-order characters of $L(\ZZ_p)$ such that $\psi \equiv \psi'$ modulo $p^r$, then the $\mu'_p(\bullet; \tau, \psi) \equiv \mu'_p(\bullet; \tau, \psi')$ modulo $p^r$.

\begin{remark}
    The terms in \eqref{eq:Fourier coeff in terms of wt chi and mu} can be compared to the ones of the Eisenstein series in \cite[Theorem 2]{Eis14} and in \cite[Equation (33)]{Eis15}. The main difference is that the level subgroup at $p$ of the Eisenstein series considered above are $P$-Iwahoric.
\end{remark}

\subsection{$p$-adic modular forms with respect to $P$} \label{subsec:padic mod forms wrt P}
This section introduces notions to discuss $p$-adic modular forms on $G$ with respect to a parabolic $P$ as in Section \ref{subsubsec:para subgp of G over Zp}. This is to fill in some small gaps between our setting and the one of \cite{EFMV18} and allow us to use the $p$-adic differential operators of \emph{loc. cit.} in the next section. To the best of the author's knowledge, this theory has not yet been discussed in depth in the literature but is studied further in \cite{Mar26a}. For the current purposes, we focus on the case $G = G_4$.

In particular, we work with a parabolic $P_4 \subset G_4(\QQ_p)$ closely related to $P \subset G_1(\QQ_p)$. More precisely, recall that $P$ is defined from partitions
\[
    \d_w = (n_{w,1}, \ldots, n_{w, t_w})
\]
of $a_w$, for $w \in \Sigma_p$, using notation of Section \ref{subsubsec:para subgp of G over Zp}. We now consider the partition
\[
    (n_{w, 1}, \ldots, n_{w, t_w}, n_{\ol{w}, 1}, \ldots, n_{\ol{w}, t_{\ol{w}}})
\]
of $n$ (the signature of $G_4$ at $w$ is $(n,n)$). Let $P_{H,4} \subset H_4 = \GL_{\OO \otimes \ZZ_p}(\VV_4^+)$ and $P_4 \subset G_4(\QQ_p)$ be the corresponding parabolic, following the approach of Section \ref{subsubsec:para subgp of G over Zp} for $G_4$ instead of $G_1$. Here, using the conventions set in Section \ref{subsec:Sgl Eis series}, we have $\VV_4 = \VV_1 \oplus \VV_1$.

In what follows, we work exclusively with $G = G_4$ and write $P$ (resp. $P_H$) instead of $P_4$ (resp. $P_{H,4}$).

\subsubsection{Igusa tower} \label{subsec:Igusa tower}
Given $n \geq m$, let $\Ig_{m, n}$ denote the level $n$ Igusa cover over $\ZZ_p/p^m\ZZ_p$ of tame level $K^p \subset G(\AA_f^p)$ over the ordinary locus $\Sord_m$ of the Shimura variety $\Sh(G)$ of $G$, as in \cite[Section 2.8]{EHLS} or \cite[Section 4.2.1]{Mar26a}. The Galois group of $\Ig_{m, n}$ over $\Sord_m$ is canonically isomorphic to $H(\ZZ_p/p^n\ZZ_p)$. 

\begin{remark}
    Our main intention is to use the following for $K^p = K_4^p$ as in Remark \ref{rmk:level K_4} but the following works for any open subgroup of $G_4(\AA_f^p)$.
\end{remark}

In this section, we introduce a slightly unconventional definition of scalar-valued $p$-adic modular forms, generalizing the usual notion (see \cite[Section 2.9]{EHLS}). The key idea is to replace the role of the unipotent radical of some standard Borel subgroup with the unipotent radical of the fixed parabolic $P$, see \eqref{eq:def of scalar valued padic mod forms} below. We recover the usual notion when $P = B$ as in Remark \ref{rmk:trivial partition}.

Fix a $p$-adic ring $\RRcal$, i.e. $\RRcal \simeq \varprojlim_m \RRcal/ p^m \RRcal$. Assume that $\RRcal$ contains the ring $\OO'$ introduced in Section \ref{subsubsec:padic weights}.

Let
\[
    V_{m,n}(\RRcal) 
        = 
    H^0(\Ig_{m,n_{/\RRcal}}, \OO_{\Ig_{m,n\,{/\RRcal}}}),
\]
and define the spaces of $p$-adic modular forms (for $G$) of level $K^p$ over $R$ as
\begin{equation} \label{eq:def of scalar valued padic mod forms}
    V(K^p; R)
        =
    \varprojlim_m
    \varinjlim_n
        V_{m,n}(R)^{P_H^u(\ZZ_p)},
\end{equation}
where $P_H^u(\ZZ_p)$ is the unipotent radical of the parabolic $P_H(\ZZ_p)$. This space of $p$-adic modular forms and its $P$-ordinary subspace is studied in \cite{Mar26a} to establish $P$-ordinary theory on $G$.

\subsubsection{Classical to $p$-adic modular forms} \label{subsubsec:classical to padic}
Let $\tilde\kappa$ be any dominant weight of $T_{H_0}$ (again, adapting Section \ref{subsubsec:alg weights} for $G = G_4$). Let $M_{\tilde\kappa}(K_r; R)$ denote the usual space of modular forms over $\Sh(G)$ of weight $\tilde\kappa$, level $K_r$ and coefficients $\RRcal$. See \cite[Section 2.6.5]{EHLS} for exact details, requiring minor modifications due to the fact that the level at $p$ is $P$-Iwahoric here instead of $B$-Iwahoric.

The ``$p$-adification'' map of classical modular forms
\begin{equation} \label{eq:def p adification map of scalar valued forms}
    \Omega_{\tilde\kappa, r}
        : 
    M_{\tilde\kappa}(K_r; \RRcal)
        \to 
    V(K^p; \RRcal).
\end{equation}
of \cite[Section 2.9.4]{EHLS} extends to our setting of $P$-Iwahoric levels without any modification.

Considering all dominant weights of $T_{H_0}$, we define 
$
    \Omega_{r} 
        :=
    \bigoplus_{\tilde\kappa} \Omega_{\tilde\kappa, r}
$.

\begin{conjecture} \label{conj:density conj scalar padic forms}
    The space
    \[
        \left(
            \varinjlim_r
            \Omega_r\left(
                \bigoplus_{\tilde\kappa}
                    M_{\tilde\kappa}(K_r; \RRcal)
            \right)
        \right)[1/p]
            \cap
        V(K^p; \RRcal)
    \]
    is $p$-adically dense in $V(K^p; \RRcal)$.
\end{conjecture}

\begin{remark}
    When $P = B$, this density conjecture holds true, see \cite[Proposition 8.2, Theorem 8.3]{Hid04} or \cite[Theorem 2.6.1]{EFMV18}. 
\end{remark}

\subsection{$p$-adic differential operators} \label{subsec:padic diff operators}
For $\tau$ fixed as above, we now assume that the $p$-adic ring $\RRcal$ is large enough to contain the Fourier coefficients of $G^\tau_{\chi, \psi}$, for any finite-order character $\psi$ of $L_P(\ZZ_p)$. In particular, $\RRcal$ contains all $p^{r-1}(p-1)$-th roots of unity, $r \geq 1$. See Remark \ref{rmk:conductor tau psi}.

Let $\kappa = (\kappa_0, (\kappa_\sigma)_{\sigma \in \Sigma_\KK})$ be an $\RRcal$-valued dominant weight for $G_1$, as in Section \ref{subsubsec:alg weights}. Let
\[
    \kappa^\flat := (\kappa_0, (\kappa_{\sigma c})_{\sigma \in \Sigma_\KK}),
\]
so that $\wt{\kappa} = (\kappa, \kappa^\flat)$ is a dominant weight of $G_4$. 

The $p$-adic differential operator
    \[
        \Theta(\tilde\kappa)
            :
        V(G_4, K_4^p; \RRcal) \to V(G_4, K_4^p; \RRcal),
    \]
from \cite[Theorem 5.1.3]{EFMV18} extend to our setting, assuming Conjecture \ref{conj:density conj scalar padic forms}. Indeed, they are first defined on classical modular forms and then extended to all $p$-adic modular forms (with respect to $P = B$) and then extend continuously using density of such classical forms. Their argument works verbatim for a general $P$ assuming Conjecture \ref{conj:density conj scalar padic forms} (which replaces their use of \cite[Theorem 2.6.1]{EFMV18}). 

We define
\[
    G^{\tau, \kappa}_{\chi, \psi}
        :=
    \Theta(\tilde\kappa)(G^\tau_{\chi, \psi}).
\]

Similarly, the action of $\Theta(\tilde\kappa)$ on $p$-adic $q$-expansion is described in \cite{EFMV18} (see Corollary 5.2.10 and the proof of Theorem 7.2.4), extending the results of \cite[Theorem 9.2]{Eis12}. Again, their work considers $p$-adic modular forms with respect to $P = B$. However, their computations hold for all $f \in V(G_4, K^p; \RRcal)$ assuming Conjecture \ref{conj:density conj scalar padic forms}.

Namely, there exists a polynomial $\phi_\kappa$ (on $n\times n$-matrices) such that for each $\beta \in \mathcal{C}$, the $\beta$-th coefficient of $G^{\tau, \kappa}_{\chi, \psi}$ is equal to $\phi_\kappa(\beta)$ times the $\beta$-th coefficient of $G^\tau_{\chi, \psi}$, see \cite[Theorem 5.1.3 (1)]{EFMV18} and \cite[Section 5.2.2]{EFMV18}. 

\begin{remark}
    With the notation of \cite[Corollary 5.2.10]{EFMV18}, the polynomial above should be written $\phi_{\wt{\kappa}}$. We emphasize their dependence on $\kappa$ for our purposes.
\end{remark}

Our Eisenstein measure allows $\kappa$ to vary in $P$-parallel directions. In other words, let $\theta$ be any $P$-parallel weight and $\tilde\theta$ be the corresponding ($P_4$-parallel) weight of $G_4$. Then, we set
\[
    G^{\tau, \kappa}_{\chi, \psi, \theta}
        :=
    G^{\tau, \kappa + \theta}_{\chi, \psi} 
        =
    \Theta(\tilde\kappa + \tilde\theta) G^\tau_{\chi, \psi}.
\]

As above, considering $\kappa$ as fixed and considering any $\kappa' = \kappa + \theta$ in the $P$-parallel lattice $[\kappa]$, we set $\phi^\kappa_\theta := \phi^{\kappa + \theta}$.

\subsection{$P$-ordinary Eisenstein measure} \label{subsec:Eis measure}
Our Eisenstein measure is a $p$-adic measure on $X_p \times Z(L_P)$, where $Z(L_P)$ is the center of $L_P$, valued in $V(G_4, K^p; \RRcal)$. In other words, let $C(X_p \times Z(L_P), \RRcal)$ be the space of functions $X_P \times Z(L_P) \to \RRcal$ that are continuous with respect to the $p$-adic topology on $R$. Then, we construct the Eisenstein measure as a continuous $\RRcal$-linear map $C(X_p \times Z(L_P), \RRcal) \to V(G_4, K^p; \RRcal)$.

Fix a smooth irreducible representation $\tau$ of $L_P(\ZZ_p)$ and a dominant weight $\kappa$ of $G = G_1$. Choose any two characters of $X_p \times Z(L_P)$ of the form $(\wt \chi^{(1)}_k, \psi^{(1)}\theta^{(1)}_p)$ and $(\wt \chi^{(2)}_k, \psi^{(2)}\theta^{(2)}_p)$, where $\wt \chi^{(i)}_k$ is the $p$-adic shift of a Hecke character $\chi^{(i)}$ as in \eqref{eq:def of padic shift of chi}, $\psi^{(i)}$ is a finite-order character of $L_P(\ZZ_p)$ and $\theta^{(i)}_p$ is the $p$-adic character associated to a $P$-parallel algebraic weight $\theta^{(i)}$ of $G_1$. 

\begin{remark}
    As explained in Remarks \ref{rmk:center vs cocenter} and \ref{rmk:identification of P parallel weights}, a $P$-parallel weight $\theta$ factors as $\theta = \hat{\theta} \circ \det$, where $\det$ is the ``block-by-block'' determinant map of $L_P(\ZZ_p)$ and $\hat{\theta}$ is some character of the center $Z(L_P)$ of $L_P(\ZZ_p)$. In what follows, we replace $\theta$ for $\hat{\theta}$ and think of $\theta$ as both a character of $L_P(\ZZ_p)$ and $Z(L_P)$ without comment.

    Similarly, there exists a finite-order character $\hat\psi$ of $Z(L_P)$ such that $\psi = \hat{\psi} \circ \det$ and we view $\psi$ as equivalent to $\hat\psi$ in what follows.

    Note that any character of $Z(L_P)$ that factors as a product of finite-order character and an algebraic character is often referred to as an \emph{arithmetic} character.
\end{remark}

It follows from \cite[Remark 5.2.11]{EFMV18} that if $\theta^{(1)} \equiv \theta^{(2)}$ modulo $p^{s-1}(p-1)$, then $\phi^\kappa_{\theta} \equiv \phi^\kappa_{\theta'}$ modulo $p^s$. Therefore, using this and \eqref{eq:Fourier coeff in terms of wt chi and mu}, we see that if $\wt \chi^{(1)}_k \equiv \wt \chi^{(2)}_k$ modulo $p^s$ and $\psi^{(1)} \equiv \psi^{(2)}$ modulo $p^s$ as well, then the $\beta$-th coefficients of $G^{\tau, \kappa}_{\chi^{(1)}, \psi^{(1)}, \theta^{(1)}}$ and $G^{\tau, \kappa}_{\chi^{(2)}, \psi^{(2)}, \theta^{(2)}}$ are congruent modulo $p^s$. 

In other words, as $(\wt{\chi}_k, \psi \theta_p)$ varies, the $q$-expansion of $G^{\tau, \kappa}_{\chi, \psi, \theta}$ satisfies the Kummer congruences of \cite[(4.0.8)]{Kat78}, see \cite[Lemma 5.1.3]{EHLS}.

As a consequence of \cite[Proposition (4.1.2)]{Kat78} and using the same logic as in the construction of the analogous Eisenstein measures of \cite{Kat78, Eis15, EFMV18}, it follows that the rule
\[
    (\wt{\chi}_k, \psi \theta_p) \mapsto G^{\tau, \kappa}_{\chi, \psi, \theta}
\]
extends to an $\RRcal$-linear map $\dEis^{\tau, \kappa} : C(X_p \times Z(L_P), \RRcal) \to V(G_4, K_4^p; \RRcal)$ which we denote $(\alpha, \beta) \mapsto \int_{X_p \times Z(L_P)} (\alpha, \beta) \dEis^{\tau, \kappa}$. In conclusion, we obtain the following theorem.

\begin{theorem} \label{thm:existence of Eis measure on V3}
    Assume Conjecture \ref{conj:density conj scalar padic forms}. Using the same notation as above, there is a $V(G_4, K_4^p; R)$-valued measure $\dEis^{\tau, \kappa}$ on $X_p \times Z(L_P)$ such that
    \begin{equation} \label{eq:functional equation of d Eis kappa tau}
        \int_{X_p \times Z(L_P)}
            (
                \wt{\chi}_k, 
                \psi \theta_p
            )
        \dEis^{\tau, \kappa}
            =
        G^{\tau, \kappa}_{\chi, \psi, \theta},
    \end{equation}
    for any $p$-adic shift $\wt{\chi}_k$ of a Hecke character $\chi$, as in Section \ref{subsubsec:padic shifts of Hecke char}, and any arithmetic characters on $Z(L_P)$ whose finite-order part is $\psi$ and algebraic part is $\theta_p$.
\end{theorem}

\begin{remark}
    When $P=B$ as in Remark \ref{rmk:trivial partition}, the above agrees with the Eisenstein measure in \cite[Theorem 8.2.2]{EHLS}.
\end{remark}

\bibliography{references.bib}
\bibliographystyle{amsalpha}

\end{document}